\documentclass[11pt,letterpaper,reqno]{amsart}

\usepackage[utf8]{inputenc}
\usepackage[T1]{fontenc}
\usepackage[margin=1in]{geometry}

\usepackage{amsmath}
\usepackage{amssymb}
\usepackage{amsthm}
\usepackage{array}
\usepackage{calc}
\usepackage{comment}
\usepackage{dirtytalk}
\usepackage[shortlabels]{enumitem}
\usepackage{mathrsfs}
\usepackage{xcolor}

\usepackage[colorlinks=true,linkcolor=blue!60!black,citecolor=blue!60!black,urlcolor=blue!60!black]{hyperref}
\usepackage{aliascnt}
\usepackage[capitalise,noabbrev]{cleveref}

\newcommand{\R}{\mathbb{R}}
\newcommand{\C}{\mathbb{C}}
\newcommand{\Z}{\mathbb{Z}}
\newcommand{\N}{\mathbb{N}}

\newcommand{\rk}{\operatorname{rank}}
\newcommand{\tr}{\operatorname{Tr}}
\newcommand{\spec}{\operatorname{spec}}

\newcommand{\re}{\operatorname{Re}}

\newcommand{\dd}{\,\mathrm{d}}

\newcommand{\e}{\varepsilon}

\newcommand{\wsto}{\overset{\star}{\rightharpoonup}}

\newcommand{\Hil}{\mathcal{H}}
\newcommand{\dom}{\mathcal{D}}            
\newcommand{\fdom}{\mathcal{Q}}           

\newcommand{\Hz}{H_0}                     
\newcommand{\fdz}{{\fdom(\Hz)}}           
\newcommand{\qz}{q_{H_0}}                 
\newcommand{\ps}{p_\star}                 
\newcommand{\Cz}{C_S}                     
\newcommand{\hrho}{h_{\rho}}              

\newcommand{\EE}{\mathcal{E}}
\newcommand{\Eext}{\EE_{\mathrm{ext}}}
\newcommand{\EH}{\EE_{\mathrm{H}}}
\newcommand{\Exc}{\EE_{\mathrm{xc}}}
\newcommand{\Tk}{\mathcal{T}}             
\newcommand{\Dc}{\mathcal{C}}             
\newcommand{\gxc}{g_{\mathrm{xc}}}
\newcommand{\Gxc}{G_{\mathrm{xc}}}

\newcommand{\Cxc}{C_{\mathrm{xc}}}
\newcommand{\Cu}{C_{I}}
\newcommand{\Cr}{C_{\rho}}

\newcommand{\XH}{X_{\mathrm{H}}}                    
\newcommand{\Xxc}[1][\rho]{X_{\mathrm{xc}}^{#1}}    

\newcommand{\sS}{\mathcal{S}}
\newcommand{\orb}{\mathcal{O}}
\newcommand{\hull}{\mathcal{K}}
\newcommand{\Ihull}{\widetilde I}
\newcommand{\Ihulleq}{{\Ihull}^{=}}      
\newcommand{\maj}{\prec}
\newcommand{\wmaj}{\prec_{w}}

\newcommand{\Ent}{\mathsf{S}}           
\newcommand{\FT}{\mathcal{G}_T}          
\newcommand{\Adm}{\mathcal{A}_N}         
\newcommand{\fFD}{f_{\mathrm{FD}}}       

\theoremstyle{definition}

\newtheorem{definition}{Definition}[section]

\newaliascnt{example}{definition}
\newtheorem{example}[example]{Example}
\aliascntresetthe{example}

\theoremstyle{remark}

\newaliascnt{remark}{definition}
\newtheorem{remark}[remark]{Remark}
\aliascntresetthe{remark}

\theoremstyle{plain}

\newaliascnt{theorem}{definition}
\newtheorem{theorem}[theorem]{Theorem}
\aliascntresetthe{theorem}

\newaliascnt{proposition}{definition}
\newtheorem{proposition}[proposition]{Proposition}
\aliascntresetthe{proposition}

\newaliascnt{lemma}{definition}
\newtheorem{lemma}[lemma]{Lemma}
\aliascntresetthe{lemma}

\newaliascnt{corollary}{definition}
\newtheorem{corollary}[corollary]{Corollary}
\aliascntresetthe{corollary}

\newtheorem{introtheorem}{Theorem}

\crefname{introtheorem}{Theorem}{Theorems}
\Crefname{introtheorem}{Theorem}{Theorems}

\crefname{equation}{}{}

\numberwithin{equation}{section}

\crefname{subsection}{subsection}{subsections}
\Crefname{subsection}{Subsection}{Subsections}

\crefname{enumi}{item}{items}
\Crefname{enumi}{Item}{Items}

\title[Kohn-Sham ground states with prescribed occupations]{Ground states of the Kohn-Sham energy\\ with prescribed occupation numbers}
\author{Federico Manganello}
\address{Department of Mathematics, University of Toronto, Toronto, ON, Canada}
\email{manganel@math.toronto.edu}
\date{\today}

\allowdisplaybreaks

\begin{document}

\begin{abstract}
We study the Kohn-Sham energy of an orthonormal family of orbitals with prescribed occupation numbers, possibly infinitely many of them nonzero, for a kinetic operator satisfying a Sobolev inequality and with compact resolvent, under general assumptions on the external, interaction and exchange-correlation terms. We prove the existence of ground states, which solve the stationary Kohn-Sham equations, and an Aufbau estimate: each orbital energy exceeds the corresponding min-max value of the mean-field operator by at most an explicit error, proportional to the occupation number of the orbital. For a convex relaxation of the problem, defined by majorization of the occupation numbers, we show that the Aufbau principle holds exactly. Finally, we consider the Fermi-Dirac problem at positive temperature. We prove the existence of minimizers, the self-consistent Fermi-Dirac equation, uniqueness under convexity, and the zero-temperature limit. Moreover, we show that Fermi-Dirac states are ground states for their own occupation numbers.
\end{abstract}

\maketitle

\medskip

\tableofcontents

\bigskip

\section{Introduction}\label{sec:intro}

The quantum mechanical description of $N$ electrons subject to the attraction of the nuclei and to their mutual repulsion is a linear Schr\"odinger equation in $3N$ variables, which cannot be handled in practice for large $N$. Mean-field models such as Hartree-Fock theory and the Gross-Pitaevskii equation trade linearity for tractability. Density functional theory goes back to the works of P.~Hohenberg and W.~Kohn \cite{HohenbergKohn1964} and of W.~Kohn and L.J.~Sham \cite{KohnSham1965}. It has since become one of the most widely used tools to compute the electronic structure of atoms, molecules and solids, and W.~Kohn was awarded the 1998 Nobel Prize in Chemistry \say{for his development of the density-functional theory}. We refer to the seminal work of E.H.~Lieb \cite{Lieb1983b} for the mathematical foundations of density functional theory.

In the approach of Kohn and Sham, the $N$-body wave function is replaced by a family of one-particle \emph{orbitals} $\phi_j$ with \emph{occupation numbers} $\gamma_j$. On an open set $\Omega\subset\R^3$, the \emph{Kohn-Sham energy} of a \emph{state}, that is, an orthonormal family $\Phi=(\phi_j)_{j\geq1}$ in $L^2(\Omega)$, is
\begin{equation}\label{eq:energy-intro}
\EE(\Phi):=\sum_{j\geq1}\gamma_j\left(\int_\Omega|\nabla\phi_j|^2+\int_\Omega v|\phi_j|^2\right)+\frac12\int_\Omega\int_\Omega\rho_\Phi(x)\,w(x-y)\,\rho_\Phi(y)\dd x\dd y+\int_\Omega\Gxc(\rho_\Phi),
\end{equation}
where $\rho_\Phi:=\sum_{j\geq1}\gamma_j|\phi_j|^2$ is the \emph{density} of $\Phi$. The first two summands in \eqref{eq:energy-intro} are respectively the kinetic energy and the potential energy created by the nuclei; these terms are linear in the density matrix $\sum_{j\geq1}\gamma_j|\phi_j\rangle\langle\phi_j|$. On the other hand, the remaining terms are nonlinear. The third summand is the Hartree energy, which represents the classical electrostatic energy of $\rho_\Phi$. The last term is the exchange-correlation energy and accounts for all the remaining quantum effects of the interaction. The exact exchange-correlation term is not known, and the choice of an approximation suited to a given application is the subject of intense research and vast literature in computational chemistry. Arguably the most important example is the so-called \emph{Local Density Approximation} (LDA), where the exchange-correlation energy contains the Dirac term $-C_D\int\rho^{4/3}$ \cite{Dirac1930,KohnSham1965}.

The goal of this paper is to establish existence of minimizers of \eqref{eq:energy-intro} subject to a non-convex constraint set, as well as to glean some quantitative information on the structure of such minimizers.

\subsection{Setting}\label{ssec:intro-setting}

In this paper only the orbitals vary while the occupation numbers are \emph{prescribed}: $\gamma_1\geq\gamma_2\geq\dots\geq0$ is an assigned sequence such that $N:=\sum_{j\geq1}\gamma_j<\infty$ and with possibly infinitely many nonzero terms.

The underlying reason for fixing the occupation numbers comes from the dynamics. The time-dependent Kohn-Sham equations read
\begin{equation}\label{eq:TDKS-intro}
i\partial_t\psi_j=h_{\rho(t)}\psi_j,\qquad h_\rho:=-\Delta+v+w*\rho+\gxc(\rho),\qquad\rho(t)=\sum_{j\geq1}\gamma_j|\psi_j(t)|^2, \end{equation}
where $\gxc=\Gxc'$.
All the orbitals evolve under the \emph{same} self-adjoint operator $h_{\rho(t)}$. Hence, formally,
\[
\frac{\dd}{\dd t}\langle\psi_i(t),\psi_j(t)\rangle=i\left\langle h_{\rho(t)}\psi_i(t),\psi_j(t)\right\rangle-i\left\langle\psi_i(t),h_{\rho(t)}\psi_j(t)\right\rangle=0,\qquad\text{for all }i,j\geq1.
\]
Therefore, orthonormality of the orbitals is preserved by the flow, and with it the occupation numbers, as they are the eigenvalues of the density matrix $\sum_{j\geq1}\gamma_j|\psi_j(t)\rangle\langle\psi_j(t)|$. 

Since the energy \eqref{eq:energy-intro} is formally conserved as well, the natural ground-state problem for the dynamics is the minimization of $\EE$ among orthonormal families with prescribed occupation numbers.

The critical points of this problem solve the stationary Kohn-Sham equations
\begin{equation}\label{eq:sKS-intro}
h_\rho\phi_j=\kappa_j\phi_j\quad\text{for every }j\text{ with }\gamma_j>0,\qquad\rho=\sum_{j\geq1}\gamma_j|\phi_j|^2,
\end{equation}
a nonlinear eigenvalue problem for the orbitals and the \emph{orbital energies} $\kappa_j\in\R$. Its solutions give the standing waves $\psi_j(t)=e^{-i\kappa_jt}\phi_j$ of \eqref{eq:TDKS-intro}.

This formulation of the Kohn-Sham system, with prescribed occupation numbers, in both its time-dependent and stationary forms, is due to I.M.~Sigal \cite{Sigal2024}.
For the dynamics, S.~Breteaux, M.~Fantechi and J.~Faupin \cite{BFF2026} recently proved the existence of weak solutions of \eqref{eq:TDKS-intro}, with the kinetic operator $(1-\Delta)^s$, $s\in(0,\frac32)$, which includes $-\Delta$ up to a phase factor, for arbitrary summable occupations, possibly infinitely many of them nonzero, together with the conservation of the $L^2$ norm of each orbital (in their convention, the occupation numbers are absorbed in the norms).

Furthermore, we note that the orthonormality assumption for the orbitals is what prevents the problem from reducing to a scalar one. Indeed, if such an assumption were removed, given a state $\Phi=(\phi_j)_{j\geq1}$ one could consider the family of identical orbitals $\tilde{\phi}_j=\sqrt{\rho_\Phi/N}$, which by the Hoffmann-Ostenhof inequality \cite{HoffmannOstenhof1977} has no larger kinetic energy, but has the same density as $\Phi$ and so the same potential, Hartree and exchange-correlation energies. Therefore the minimization would collapse to a problem for the single function $\sqrt{\rho_\Phi}$ (see \cref{rem:why-ortho} for the details).

\medskip

The only properties of the Laplacian that enter the problem are the Sobolev inequality and the compactness of the embedding of its form domain $H^1_0(\Omega)$ into $L^2(\Omega)$. We therefore replace $-\Delta$ with a nonnegative self-adjoint operator $\Hz$ on $L^2(\Omega)$, with quadratic form $\qz$ and form domain $\fdz$, such that:
\begin{itemize}
  \item[\ref{H:sob}] There exists $\ps\in(1,\infty)$ such that $\|f\|_{2\ps}^2\leq\Cz\left(\qz(f)+\|f\|_2^2\right)$ for all $f\in\fdz$;
  \item[\ref{H:cpt}] $\Hz$ has compact resolvent.
\end{itemize}
Accordingly, the first term of \eqref{eq:energy-intro} becomes the \emph{kinetic energy}
\[
\Tk(\Phi):=\sum_{j\geq1}\gamma_j\,\qz(\phi_j).
\]
This setting encompasses the Dirichlet Laplacian of a bounded open set and $-\Delta+V$ on $\R^3$ with a confining potential $V$, both with $\ps=3$, as well as the semirelativistic kinetic energy $\sqrt{-\Delta+m^2}-m$ on a bounded open set, with $\ps=\frac32$, for which the Coulomb singularities and the Dirac exchange term become critical (see below and \cref{sec:examples}).

Assumption \ref{H:sob} and Minkowski's inequality give
\[
\|\rho_\Phi\|_{\ps}\leq\sum_{j\geq1}\gamma_j\|\phi_j\|_{2\ps}^2\leq\Cz\left(N+\Tk(\Phi)\right),
\]
so that $\rho_\Phi\in L^1\cap L^{\ps}$. As a consequence, the exponent $\ps$ is what determines the admissible potentials and exchange-correlation terms such that the energy \eqref{eq:energy-intro} is well defined. This is encoded by assumptions \ref{A:v}, \ref{A:w}, \ref{A:g} of \cref{ssec:energy}.
Informally, they can be summarized as follows.
\begin{itemize}
  \item[\ref{A:v}] $v\in L^{\ps'}+L^\infty$.
  \item[\ref{A:w}] $w$ is even, of positive type, and satisfies a bilinear bound on $L^1\cap L^r$ for some $r<\ps$, as the Coulomb and Riesz kernels do.
    \item[\ref{A:g}] $|\gxc(s)|\leq\Cxc(s^{\beta_-}+s^{\beta_+})$ and $0<\beta_-\leq\beta_+\leq\ps-1$.
        Moreover, either $\gxc\geq0$ (\emph{defocusing case}), or $\beta_+<1-\frac1{\ps}$ (\emph{focusing case}).
\end{itemize}
For $\ps=3$ this includes the Coulomb potentials $v=|x|^{-1}$, $w=|x|^{-1}$ and the Dirac and LDA exchange-correlation terms, for which $\beta=\frac13<\frac23$. The threshold $1-\frac1{\ps}$ is sharp: under dilations, $\int_\Omega\rho^{\beta+1}$ scales like the kinetic energy exactly when $\beta=1-\frac1{\ps}$. Whence, if $\Hz=-\Delta$ and $\gxc(s)=cs^{2/3}$ with $c<0$ and $|c|$ sufficiently large, then the energy is unbounded below. For the semirelativistic kinetic energy, $\ps=\frac32$ and the threshold becomes $\frac13$, so that the Dirac term is critical.

\medskip

The energy of a state $\Phi$ depends on $\Phi$ only through its density matrix $D_\Phi:=\sum_{j\geq1}\gamma_j|\phi_j\rangle\langle\phi_j|$, a nonnegative trace-class operator with $\tr D_\Phi=N$. Hence it is convenient to recast the problem in terms of density matrices. To this aim, we define a suitable \emph{energy space} $\Hil$, contained in the space $\sS_1$ of trace-class operators on $L^2(\Omega)$:
\[
\Hil:=\left\{R\,T\,R:\ T\in\sS_1,\ T=T^*\right\},\qquad R:=(1+\Hz)^{-1/2},\qquad\|RTR\|_\Hil:=\|T\|_{\sS_1}.
\]
Formally, $A\in\Hil$ if and only if $(1+\Hz)^{1/2}A(1+\Hz)^{1/2}$ is trace class. The space $\Hil$ is isometric to the self-adjoint part of $\sS_1$, so it inherits a weak-$\star$ topology for which bounded sets are sequentially precompact. On its positive cone $\Hil_+$, the norm is simply $\|D\|_\Hil=\tr D+\tr(\Hz D)$, where $\tr(\Hz D_\Phi)=\Tk(\Phi)$ is the kinetic energy. In other words, $\Hil_+$ is the set of density matrices with finite kinetic energy, and our assumptions guarantee that the energy $\EE$ is well defined on $\Hil_+$, sequentially weak-$\star$ lower semicontinuous and bounded below on $\|\cdot\|_{\sS_1}$-bounded subsets of $\Hil_+$ (see \cref{sec:assumptions,sec:setting}).

The density matrices of states with occupation numbers $\gamma$ are exactly the elements of the \emph{orbit}
\[
\orb_\gamma:=\left\{D\in\Hil_+:\ \spec D=\gamma\right\},
\]
where $\spec D$ is the sequence of the eigenvalues of $D$, arranged in nonincreasing order and repeated with multiplicity. All in all, the ground-state problem reads
\[
I(\gamma):=\inf_{D\in\orb_\gamma}\EE(D),
\]
and we call \emph{ground state} for $\gamma$ a minimizer of $I(\gamma)$. This variational formulation with the orbit is new. We stress that $\orb_\gamma$ is not a convex set. For instance, if $\gamma=(1,0,0,\dots)$ and $\phi\perp\psi$ are normalized, then $|\phi\rangle\langle\phi|$ and $|\psi\rangle\langle\psi|$ belong to $\orb_\gamma$, while their average has eigenvalues $\frac12,\frac12$. This non-convexity shapes the whole analysis. For instance, the Euler-Lagrange equations cannot be derived from affine perturbations of a ground state, as in general such perturbations may leave the orbit. Moreover, the minimization over a convex set containing $\orb_\gamma$ turns out to be a different problem, and whether it has the same minimizers is a nontrivial question, addressed in \cref{thm:intro-hull} below.

\subsection{Main results}\label{ssec:intro-results}

We give here slightly informal statements of our results, leaving the precise formulations to \cref{sec:results}.

\medskip

For a self-adjoint operator $H$ bounded below, with quadratic form $q_H$ and form domain $\fdom(H)$, we write
\[
\lambda_k(H):=\sup_{\substack{V\subset L^2(\Omega)\\ \dim V=k-1}}\ \inf\left\{q_H(f):\ f\in\fdom(H),\ f\perp V,\ \|f\|_2=1\right\}\qquad(k\geq1)
\]
for its min-max values (see \cref{eq:minmax-values}). When $H$ has compact resolvent, $\lambda_1(H)\leq\lambda_2(H)\leq\dots$ are its eigenvalues, counted with multiplicity.

\medskip

\begin{introtheorem}[Existence of ground states]\label{thm:intro-existence}
Assume \ref{H:sob}, \ref{H:cpt} and \ref{A:v}, \ref{A:w}, \ref{A:g}. Then $\orb_\gamma\neq\emptyset$ if and only if $\sum_{j\geq1}\gamma_j\lambda_j(\Hz)<\infty$. In this case $I(\gamma)$ is attained, every minimizing sequence is precompact in $\Hil$, and every ground state is of the form $D_\Phi$, where $\Phi$ solves the stationary Kohn-Sham equations
\begin{equation}\label{eq:KS-intro}
\hrho\phi_j=\kappa_j\phi_j\quad\text{for every }j\text{ with }\gamma_j>0,
\end{equation}
where $\hrho=\Hz+v+w*\rho+\gxc(\rho)$ and $\rho=\sum_{j\geq1}\gamma_j|\phi_j|^2$.
\end{introtheorem}

This is the content of \cref{thm:bounded,prop:EL}. The proof is the direct method of the calculus of variations, and \ref{H:cpt} provides all the compactness needed: along bounded sequences no particles are lost (\cref{lem:rellich}).

For a density matrix $D\in\Hil_+$ with density $\rho=\rho_D$, the operator $\hrho=\Hz+v+w*\rho+\gxc(\rho)$ is the \emph{mean-field operator} of $D$, defined rigorously through its quadratic form (\cref{lem:hrho}). It is the derivative of the energy at $D$ (\cref{lem:first-variation}): along any differentiable curve $\theta\mapsto D(\theta)$ in $\Hil_+$ with $D(0)=D$ and $D'(0)=B$,
\[
\EE(D(\theta))=\EE(D)+\theta\,\tr(\hrho B)+o(\theta)\qquad(\theta\to0).
\]
The stationary Kohn-Sham equations \eqref{eq:KS-intro} express the first-order optimality of $D$ along the curves that stay in $\orb_\gamma$, and hold for every minimizer, under \ref{H:sob} alone.

Without \ref{H:cpt}, for instance for $\Hz=-\Delta$ on $\R^3$, particles may escape to infinity along minimizing sequences, and weak limits of elements of $\orb_\gamma$ may have smaller trace. This corresponds to ionization, and it is the reason why the existence of minimizers on $\R^3$ requires conditions on the charge, as in the landmark work of A.~Anantharaman and E.~Canc\`es \cite{AnantharamanCances2009}, based on the concentration-compactness principle \cite{LionsCC1984a}.

\medskip

The main content of this paper is in the structure of the ground states, rather than their mere existence. The \emph{Aufbau principle} of chemistry says that \emph{the occupied orbitals fill the lowest levels of the mean-field operator}, in formulas $\kappa_j=\lambda_j(\hrho)$, where the $\lambda_j(\hrho)$ are the min-max values of $\hrho$; under \ref{H:cpt}, these are its eigenvalues. For the linear problem, without Hartree and exchange-correlation terms, this is a consequence of the min-max principle. The next result quantifies how far it can fail in the presence of the nonlinear terms. Since its proof is a second-variation argument, it involves the derivative of $\gxc$, and requires supplementing \ref{A:g} with a slightly stronger assumption:
\begin{itemize}
  \item[\ref{A:g1}] $\gxc\in C^1((0,\infty))$ and $s|\gxc'(s)|\leq\Cxc(s^{\beta_-}+s^{\beta_+})$.
\end{itemize}
This allows $\gxc'$ to be singular at $s=0$, and holds for the pure powers $\gxc(s)=cs^\beta$, including the Dirac term.

\begin{introtheorem}[Aufbau estimate for the orbit]\label{thm:intro-aufbau}
Assume \ref{H:sob} and \ref{A:v}, \ref{A:w}, \ref{A:g}, \ref{A:g1}. Let $D$ be a ground state with $\rho=\rho_D$. Let $\Phi$ be a state such that $D=D_\Phi$ and that solves \eqref{eq:KS-intro}, with the orbitals having equal occupation numbers labelled with nondecreasing orbital energies. Then for every $j$ with $\gamma_j>0$,
\[
\kappa_j\leq\lambda_j(\hrho)+\delta_j,\qquad\delta_j:=\gamma_j\max\left\{0,\ \sup_{\psi}\left[\XH(\phi_j,\psi)+\Xxc(\phi_j,\psi)\right]\right\},
\]
the supremum being over $\psi\in\fdz$ that are normalized and orthogonal to $\phi_1,\dots,\phi_{j-1}$; and where
\[
\XH(\phi,\psi)=\int_\Omega\int_\Omega\phi(x)\overline{\psi(x)}\,w(x-y)\,\overline{\phi(y)}\psi(y)\dd x\dd y,\qquad\Xxc(\phi,\psi)=\int_{\{\rho>0\}}\gxc'(\rho)\,|\phi|^2|\psi|^2 .
\]
\end{introtheorem}

This is \cref{thm:aufbau}. In words: in a ground state, the $j$-th orbital energy $\kappa_j$ exceeds the $j$-th min-max value $\lambda_j(\hrho)$ of the mean-field operator by at most an error $\delta_j$, which is proportional to the occupation $\gamma_j$ of the orbital itself. The two summands in the correction are the \emph{transition} Hartree and exchange-correlation energies $\XH$ and $\Xxc$ (\cref{def:transition,def:transition-xc}). They are the second derivatives of the Hartree energy and of the exchange-correlation energy in the direction of the \emph{transition density} $\bar\phi_j\psi$. For $\psi=\phi_j$, $\XH(\phi_j,\phi_j)$ is the so-called \emph{self-interaction} of $\phi_j$.

In general, $\delta_j$ need not be finite; however, we show in \cref{ssec:explicit-aufbau-estimate} that with Coulomb interaction and an exchange-correlation term such as the Dirac term, the error is explicit and finite.

In the Hartree-Fock theory, the presence of an exchange term annuls the self-interaction, and V.~Bach, E.H.~Lieb, M.~Loss and J.P.~Solovej~\cite{BachLiebLossSolovej1994} proved that Hartree-Fock minimizers have no unfilled shells. That is, the orbitals with non-zero occupation numbers are eigenfunctions of the mean-field operator for its $N$ lowest eigenvalues, and the last occupied eigenvalue lies strictly below the first unoccupied one.

No such cancellation is available in Kohn-Sham theory, and we are not aware of comparable quantitative statements for it in the mathematical literature. What is new here is a quantitative error $\delta_j$, valid for arbitrary fractional occupation numbers, possibly infinitely many of them nonzero, together with a rigorous ordering of the orbital energies according to the occupations: if $\gamma_i>\gamma_j>0$, then $\kappa_i\leq\kappa_j+(\gamma_i-\gamma_j)\left[\XH(\phi_i,\phi_j)+\Xxc(\phi_i,\phi_j)\right]$, so that more occupied orbitals sit lower, up to an error of the same form as $\delta_j$ (\cref{cor:order}).

Since $\orb_\gamma$ is not convex, affine perturbations of a ground state leave the orbit. The proof is therefore a second-variation argument along rotations in the plane spanned by a pair of orbitals and that stay in the orbit. Such rotations are the standard tool of the stability analysis of the so-called self-consistent field methods in quantum chemistry, that is, of checking that a solution of the Kohn-Sham or Hartree-Fock equations is a local minimizer \cite{Thouless1960,SzaboOstlund1996}. As for the Euler-Lagrange equations, \cref{thm:intro-aufbau} uses no compactness, and applies to every ground state.

\medskip

The non-convexity of $\orb_\gamma$ motivates the interest in considering a convex relaxation, the \emph{equal-trace hull}
\[
\hull^=_\gamma:=\left\{D\in\Hil_+:\ \sum_{i=1}^k\nu_i(D)\leq\sum_{i=1}^k\gamma_i\ \text{for all }k\geq1,\ \tr D=N\right\},
\]
where $\nu_1(D)\geq\nu_2(D)\geq\dots$ are the eigenvalues of $D$, and the corresponding problem
\[
\Ihulleq(\gamma):=\inf_{D\in\hull^=_\gamma}\EE(D)\leq I(\gamma).
\]
For such a problem, the Aufbau principle holds exactly, i.e. in the form known from chemistry.

\begin{introtheorem}[Aufbau principle for the relaxation]\label{thm:intro-hull}
Assume \ref{H:sob}, \ref{H:cpt} and \ref{A:v}, \ref{A:w}, \ref{A:g}, and $\sum_{j\geq1}\gamma_j\lambda_j(\Hz)<\infty$. Then $\Ihulleq(\gamma)$ is attained. Let $\widetilde D$ be a minimizer and $\tilde h:=h_{\rho_{\widetilde D}}$ its mean-field operator. For every eigenvalue $\mu$ of $\tilde h$, $\widetilde D$ commutes with the orthogonal projection $\Pi_\mu$ onto $\ker(\tilde h-\mu)$, and
\[
\tr\left(\Pi_\mu\widetilde D\right)=\sum_{j:\ \lambda_j(\tilde h)=\mu}\gamma_j .
\]
If $\gamma$ is constant on each set $\{j:\ \lambda_j(\tilde h)=\mu\}$, for instance if all the eigenvalues of $\tilde h$ are simple, then $\widetilde D\in\orb_\gamma$ is a ground state, and $I(\gamma)=\Ihulleq(\gamma)$.
\end{introtheorem}

This is \cref{thm:hull-bounded}, together with \cref{thm:bounded}. In words: the $j$-th largest occupation number is attached to the $j$-th lowest eigenvalue of $\tilde h$, and the only freedom left is how the total occupation of a degenerate eigenvalue is distributed inside its eigenspace. When no degenerate eigenvalue carries different occupation numbers, the convex relaxation is exact.

In the light of \cref{thm:intro-hull}, the equal-trace hull appears to be the natural convex relaxation of the orbit: it is large enough to be convex (\cref{lem:hull-basic}), but small enough that its minimizers keep the Aufbau structure of the occupation numbers $(\gamma_j)_{j\geq1}$.

In Hartree-Fock theory, the celebrated \emph{Lieb variational principle} \cite{Lieb1981} asserts that a relaxation from orthogonal projections to density matrices $0\leq D\leq1$ does not lower the energy. No such mechanism is available in Kohn-Sham models, so there is no a priori reason for the convex relaxation to be exact; however, \cref{thm:intro-hull} provides a simple sufficient condition for it.

\medskip

Prescribing the occupation numbers turns out to allow also a simple approach to Kohn-Sham theory at positive temperature. The extension of density functional theory to systems in thermal equilibrium traces back to N.D.~Mermin \cite{Mermin1965}.

For $T>0$ and $N>0$ fixed, the Fermi-Dirac problem is the minimization of the \emph{free energy}
\[
\FT(D):=\EE(D)-T\,\Ent(D),\qquad\Ent(D):=-\sum_{k\geq1}\Big(\nu_k\log\nu_k+(1-\nu_k)\log(1-\nu_k)\Big),\quad\nu_k=\nu_k(D),
\]
on the set $\Adm:=\{D\in\Hil_+:\ 0\leq D\leq1,\ \tr D=N\}$. Here the constraint $0\leq D\leq1$ represents the Pauli principle for electrons without spin; the case with spin corresponds to $0\leq D\leq2$ and is analogous (\cref{rem:FD-variants}).

The admissible set is indeed an equal-trace hull:
\[
\Adm=\hull^=_{\gamma^N},\qquad\text{where}\qquad\gamma^N:=(1,\dots,1,N-\lfloor N\rfloor,0,\dots)\quad(\text{with }\lfloor N\rfloor\text{ ones}).
\]
We write $\fFD(t)=(1+e^t)^{-1}$ for the Fermi-Dirac function, and we replace \ref{H:cpt} by the stronger assumption
\begin{itemize}
  \item[\ref{H:heat}] $\sum_{k\geq1}e^{-\e\lambda_k(\Hz)}<\infty$ for every $\e>0$,
\end{itemize}
which holds in the examples of \cref{sec:examples}.

\begin{introtheorem}[Fermi-Dirac states]\label{thm:intro-FD}
Assume \ref{H:sob}, \ref{H:heat} and \ref{A:v}, \ref{A:w}, \ref{A:g}, and let $N>0$ and $T>0$.
\begin{enumerate}[(i)]
  \item The free energy $\FT$ has a minimizer on $\Adm$.
  \item Every minimizer $D$ solves the \emph{self-consistent Fermi-Dirac equation}:
  \[
  D=\fFD\left(\frac{\hrho-\mu_F}{T}\right),\qquad\rho=\rho_D,
  \]
  for a unique Fermi level $\mu_F\in\R$. In particular $0<D<1$, and $D$ has infinite rank.
  \item Every minimizer is a ground state for its own occupation numbers $\spec D$, and for these the Aufbau principle holds exactly: $\kappa_k=\lambda_k(\hrho)$ for every $k$.
  \item If $\Gxc$ is convex and $w$ is of strictly positive type then the minimizer is unique.
  \item As $T\to0$, the minimal free energy converges to $\Ihulleq(\gamma^N)$, and up to subsequences the minimizers converge to minimizers of this relaxed problem. The latter minimizers fill the eigenspaces of their mean-field operator in increasing order of the eigenvalues, and only the eigenspace of the $\lceil N\rceil$-th eigenvalue may be partially filled.
\end{enumerate}
\end{introtheorem}

This is \cref{thm:FD}. The fixed-point form of the Fermi-Dirac equation, $\rho=\rho_{\fFD((\hrho-\mu_\rho)/T)}$, with the Fermi level $\mu_\rho$ determined by the condition $\tr D=N$, is derived in \cite{Sigal2024}, where a contraction argument for a weak nonlinearity is proposed. \Cref{thm:intro-FD} requires no smallness, and allows exchange-correlation terms of either sign, including the Dirac term when $\ps=3$.

The third item of the statement connects the Fermi-Dirac problem with the previous results: positive temperature selects occupation numbers for which the Fermi-Dirac state is a ground state satisfying the Aufbau principle exactly.

\medskip

Some of the results presented here are close to those of C.~Le Bris \cite{LeBris1993} and of A.~Anantharaman and E.~Canc\`es \cite{AnantharamanCances2009}. C.~Le Bris proved the existence of minimizers for the standard (i.e. with exactly $N\in\N$ orthonormal orbitals with occupation number equal to $1$ and all the other occupation numbers equal to $0$) Kohn-Sham LDA model on $\R^3$.  A.~Anantharaman and E.~Canc\`es showed the existence of minimizers for the so-called extended Kohn-Sham LDA model for neutral and positively charged systems. Such standard and extended models correspond, up to spin, to $I(\gamma^N)$ and $\Ihulleq(\gamma^N)$ respectively, and the minimizers in \cite{AnantharamanCances2009} satisfy the same filling structure as described in \cref{thm:intro-hull} and \cref{thm:intro-FD}: the eigenspaces of the mean-field operator below the Fermi level are filled, and only the one at the Fermi level may be partially filled. Both settings are non-compact; here instead we consider compact problems, and the results above extend this picture from $\gamma^N$ to arbitrary prescribed occupation numbers. We also add the Aufbau estimate on the orbit, a sufficient condition for the relaxation to be exact, and the positive-temperature problem.

The problem on $\R^3$, where the loss of compactness is indeed the main difficulty, will be the subject of \cite{ManganelloII}.

\subsection{Structure of the paper}

The statements in this introduction are slightly informal, so as not to hide the results behind technicalities; the precise statements are in \cref{sec:results}.

\Cref{sec:assumptions,sec:setting} give the rigorous setting: the kinetic operator, states and density matrices, the energy space, orbits and hulls, and the Kohn-Sham energy with its basic properties. These two sections are written in somewhat greater detail and generality than needed here, and in particular use \ref{H:sob} alone whenever possible, since the same framework will be used in \cite{ManganelloII} for the problem on $\R^3$.

\Cref{sec:results} contains the variational problems, the mean-field operator, the Euler-Lagrange equations and the main theorems.

\Cref{sec:examples} discusses examples of kinetic operators, potentials and exchange-correlation terms, the sharpness of the assumptions, and explicit bounds for the correction in the Aufbau estimate. Moreover, \cref{tab:model-case} summarizes which results apply to the model case of Coulomb potentials and power-law exchange-correlation terms.

The proofs are in \cref{sec:EL,sec:bounded,sec:aufbau,sec:hull-aufbau,sec:fermi-dirac}.

Appendix \ref{sec:appendix} collects the tools from functional analysis and operator theory used in the paper.

\subsection{Notations and Conventions}

Throughout, the following notations and conventions are used.
\begin{itemize}
  \item $\N=\{n\in\Z:n>0\}$.
  \item $\Omega$ denotes an open subset of $\R^3$, possibly $\R^3$ itself. All the operators act on $L^2(\Omega)$.
  \item Sums are written $\sum_{j\geq1}$ when they run over all (countably many) indices; when only part of the indices is involved the range is written explicitly.
  \item The letter $C$ (without any subscript or superscript) denotes a constant whose value may change from line to line.
  \item We use the convention $\inf\emptyset=+\infty$.
  \item All functions are complex valued, unless differently specified.
  \item Functions on $\Omega$ are extended by zero to $\R^3$ whenever a convolution is taken or an inequality on $\R^3$ is applied.
  \item We write $\|\cdot\|_p$ for the $L^p(\Omega)$ norm, and define $\|f\|_{L^1\cap L^r}:=\|f\|_1+\|f\|_r$.
  \item For an exponent $p\in(1,+\infty)$ we write $p^\prime=\tfrac{p}{p-1}$ for its dual exponent.
  \item We write $\langle f,g\rangle=\int_\Omega\bar fg$ for the $L^2$ inner product, antilinear in the first argument.
  \item We write $H^1_0(\Omega)$ for the Sobolev space with homogeneous Dirichlet boundary condition, in particular  $H^1_0(\R^3)=H^1(\R^3)$, with norm convention $\|f\|_{H^1}^2=\|f\|_2^2+\|\nabla f\|_2^2$; this only appears in the examples.
  \item We normalize the Fourier transform as $\hat f(\xi)=(\mathcal Ff)(\xi)=(2\pi)^{-3/2}\int_{\R^3}e^{-ix\cdot\xi}f(x)\dd x$, so that $\mathcal F$ is unitary on $L^2(\R^3)$.
  \item We write $\sS_1$ for the trace class operators on $L^2(\Omega)$ (see \cref{ssec:trace_class_ops} for an overview).
  \item For a self-adjoint operator $H$ bounded below we denote by $\fdom(H)$ its form domain, by $q_H$ its quadratic form, and by $\lambda_k(H)$ its min-max values. For $D\in\sS_1$ with $D\geq0$, the quantity $\tr(HD)$ is always well defined, with values in $(-\infty,+\infty]$. An overview of the relevant definitions is provided in \cref{ssec:A_forms,ssec:A_kyfan}.
  \item For a compact operator $A\geq0$ we write $\nu_1(A)\geq\nu_2(A)\geq\dots$ for its nonzero eigenvalues, repeated with multiplicity, followed by infinitely many zeros if there are only finitely many of them, and $\spec A$ or $\spec(A)$ for the sequence $(\nu_k(A))_{k\geq1}$.
\end{itemize}

\section{States and energy space}\label{sec:assumptions}

\subsection{The kinetic operator}\label{ssec:H0}

We introduce the following assumptions for the \emph{kinetic operator} $\Hz$:
\begin{enumerate}[label=(H\arabic*)]
\item\label{H:sob} $\Hz\geq0$, and $\Hz$ satisfies a \emph{Sobolev inequality}: there exist $\ps\in(1,\infty)$ and $\Cz>0$ such that
\begin{equation}\label{eq:H-sobolev}
\|f\|_{2\ps}^2\leq\Cz\left(\qz(f)+\|f\|_2^2\right)\qquad\text{for all }f\in\fdz .
\end{equation}
\item\label{H:cpt} $\Hz$ has compact resolvent.
\item\label{H:heat} $\sum_{k\geq1}e^{-\e\lambda_k(\Hz)}<\infty$ for every $\e>0$.
\end{enumerate}

We write
\begin{equation}\label{eq:q-Laplacian}
  \|f\|_{\fdz}^2:=\|f\|_2^2+\qz(f)=\big\|(1+\Hz)^{1/2}f\big\|_2^2\qquad (f\in\fdz)
\end{equation}
for the norm of the form domain $\fdz$. In this paper, unless differently specified, $\|\cdot\|_{\fdz}$ will always be assumed for $\fdz$. With this notation, \eqref{eq:H-sobolev} reads
\[
\|f\|_{2\ps}^2\leq\Cz\|f\|_{\fdz}^2.
\]

We can make some comments on the above assumptions.

\begin{itemize}
  \item Examples of kinetic operators are discussed in \cref{ssec:ex-kinetic}. The model case for $\Hz$ is the Dirichlet Laplacian $\Hz=-\Delta$ of a bounded open set. In this case $\fdz=H^1_0(\Omega)$, and $\qz(f)=\|\nabla f\|^2_2$, $\|f\|_\fdz=\|f\|_{H^1(\Omega)}$. Moreover, \eqref{eq:H-sobolev} is the standard Sobolev inequality with $\ps=3$, \ref{H:cpt} follows from the Rellich-Kondrachov theorem, and \ref{H:heat} follows from Weyl's law (see \cref{ex:dirichlet}). However, we stress that \ref{H:sob} uses neither the locality of $\Hz$ nor a boundary condition.
  \item The condition $\Hz\geq 0$ in \ref{H:sob} is merely a choice of normalization, and we will see in \cref{ssec:energy} that we might simply assume $\Hz$ bounded below.
  \item Under \ref{H:sob}, each of the following is equivalent to \ref{H:cpt} (see \cref{thm:A_compact-resolvent}):
      \begin{enumerate}[(i)]
        \item the min-max values $\mu_k:=\lambda_k(\Hz)$ are the eigenvalues of $\Hz$, counted with multiplicity, $0\leq\mu_1\leq\mu_2\leq\dots\to+\infty$, and there is an orthonormal basis $(e_k)_{k\geq1}$ of $L^2(\Omega)$ with $e_k\in\dom(\Hz)$ and $\Hz e_k=\mu_ke_k$;
        \item the embedding $\fdz\to L^2(\Omega)$ is compact.
      \end{enumerate}
  \item On the other hand, assumption \ref{H:cpt} is not implied by \ref{H:sob}. For instance, $\Hz=-\Delta$ on $\Omega=\mathbb{R}^3$, with form domain $H^1(\mathbb{R}^3)$, satisfies \eqref{eq:H-sobolev}, however, its spectrum is $[0,\infty)$ and purely absolutely continuous, so it has not compact resolvent.
  \item We note that by \cref{thm:A_compact-resolvent}, assumption \ref{H:heat} implies \ref{H:cpt}, since it forces $\mu_k\to\infty$. At any rate, \ref{H:heat} is only used for the Fermi-Dirac problem.
\end{itemize}

\subsection{Occupation sequences, states, orbitals, density}\label{ssec:orbitals}

In this subsection we will assume that $\Hz$ satisfies assumption \ref{H:sob} only.

\begin{definition}[Occupation sequences]\label{def:occupation}
An \emph{occupation sequence} is a sequence of non-negative real numbers $\gamma=(\gamma_j)_{j\geq1}$ with
\[
\gamma_1\geq\gamma_2\geq\dots\geq0,\qquad\mbox{and}\qquad N:=\sum_{j\geq1}\gamma_j<+\infty .
\]
The set of occupation sequences is denoted by $\ell^1_+$, and $N$ is the \emph{number of particles} of $\gamma$. The \emph{rank} of $\gamma$ is $\rk(\gamma):=\sup\{j\geq1:\gamma_j>0\}\in\N\cup\{\infty\}$.
\end{definition}

We note that the ordering is only a choice of normalization: the problems below are invariant under permutations of the indices.

\begin{definition}[States, orbitals, density]\label{def:state}
Let $\gamma\in\ell^1_+$. A \emph{state with occupation sequence $\gamma$} is an orthonormal family $\Phi=(\phi_j)_{j\geq1}$ in $L^2(\Omega)$ such that $\phi_j\in\fdz$ for every $j$ with $\gamma_j>0$, and whose \emph{weighted kinetic energy}
\[
\Tk(\Phi):=\sum_{j\geq1}\gamma_j\,\qz(\phi_j)
\]
is finite. The functions $\phi_j$ are the \emph{orbitals} of $\Phi$, and the \emph{density} of $\Phi$ is
\[
\rho_\Phi(x):=\sum_{j\geq1}\gamma_j|\phi_j(x)|^2 .
\]
\end{definition}

An orbital $\phi_j$ with $\gamma_j>0$ is called \emph{occupied}, and $\gamma_j$ is its \emph{occupation}; the orbitals with $\gamma_j=0$ are called \emph{unoccupied}. Only the occupied orbitals enter $D_\Phi$ and $\rho_\Phi$: when $m=\rk(\gamma)$ is finite, the orbitals $\phi_j$ with $j>m$ may be chosen arbitrarily, subject to orthonormality.

We note the following elementary facts about $\Phi$ and $\rho_\Phi$, they are used several times throughout the paper.
\begin{enumerate}[(i)]
  \item The assumptions on $\Phi$ imply that
        \begin{equation}\label{eq:rhoL1}
        \sum_{j\geq1}\gamma_j\|\phi_j\|^2_{\fdz}=\sum_{j\geq 1}\gamma_j+\sum_{j\geq 1}\gamma_j\,\qz(\phi_j)=N+\Tk(\Phi)<+\infty.
        \end{equation}
  \item The density $\rho_\Phi$ is well defined, almost-everywhere finite and $\rho_\Phi\in L^1\cap L^{\ps}$. Indeed, by monotone convergence,
        \begin{equation}\label{eq:rhoL1-true}
        \int_\Omega\rho_\Phi=\sum_{j\geq1}\gamma_j\|\phi_j\|_2^2=N;
        \end{equation}
        moreover, by Minkowski's inequality in $L^{\ps}$ and the Sobolev inequality \eqref{eq:H-sobolev},
        \begin{equation}\label{eq:rhoL3}
        \|\rho_\Phi\|_{\ps}\leq\sum_{j\geq1}\gamma_j\big\||\phi_j|^2\big\|_{\ps}=\sum_{j\geq1}\gamma_j\|\phi_j\|_{2\ps}^2\leq \Cz\left(N+\Tk(\Phi)\right).
        \end{equation}
  \item Using the Hölder inequality to interpolate between the \eqref{eq:rhoL1-true} and \eqref{eq:rhoL3} bounds, we obtain
        \begin{equation}\label{eq:interp}
        \int_\Omega\rho_\Phi^{q}\leq\|\rho_\Phi\|_1^{\frac{\ps-q}{\ps-1}}\|\rho_\Phi\|_{\ps}^{\frac{\ps(q-1)}{\ps-1}}\leq N^{\frac{\ps-q}{\ps-1}}\left(\Cz(N+\Tk(\Phi))\right)^{\frac{\ps(q-1)}{\ps-1}},\qquad 1\leq q\leq\ps .
        \end{equation}
\end{enumerate}

\subsection{Density matrices}\label{ssec:dm}

We denote by $\sS_1$ the two-sided ideal of trace-class operators on $L^2(\Omega)$, with norm $\|A\|_{\sS_1}:=\tr|A|$. For $\varphi\in L^2(\Omega)$, we denote
\[
P_\varphi u:=\langle \varphi,u\rangle \varphi\qquad(u\in L^2(\Omega))
\]
the associated rank-one operator. An overview of the trace class operators, as well as the facts about them used in this paper, is collected for convenience in \cref{ssec:trace_class_ops}.

\begin{definition}[Density matrix of a state]\label{def:dm}
The \emph{density matrix} of a state $\Phi$ with occupation sequence $\gamma$ is the operator
\[
D_\Phi:=\sum_{j\geq1}\gamma_jP_{\phi_j} ,
\qquad\text{i.e.}\qquad D_\Phi f=\sum_{j\geq1}\gamma_j\langle\phi_j,f\rangle\phi_j\quad (f\in L^2(\Omega)).
\]
\end{definition}

Since $\sum_{j\geq1}\gamma_j\|P_{\phi_j}\|_{\sS_1}=\sum_{j\geq1}\gamma_j\|\phi_j\|_2^2=N<\infty$, the series converges absolutely in $\sS_1$, moreover $D_\Phi\geq0$, and
\[
\|D_\Phi\|_{\sS_1}=\tr D_\Phi=N .
\]
By orthonormality, $D_\Phi\phi_j=\gamma_j\phi_j$ for every $j$. Since  $\langle\phi_j,D_\Phi f\rangle=\gamma_j\langle\phi_j,f\rangle$, we have that $D_\Phi f=0$ if and only if $\langle\phi_j,f\rangle=0$ for all $j$ such that $\gamma_j>0$ hence
\[
\ker D_\Phi=\{\phi_j:\gamma_j>0\}^{\perp}.
\]

In other words, $\ker D_\Phi$ is the orthogonal complement of the occupied orbitals; we call its elements \emph{unoccupied directions}. Note that an unoccupied direction need not be an unoccupied orbital of $\Phi$: when $\rk(\gamma)=\infty$, there may be no unoccupied orbitals at all, while $\ker D_\Phi$ may still be
nontrivial.

Therefore, the nonzero eigenvalues of $D_\Phi$ are exactly the $\gamma_j>0$, with eigenvectors $\phi_j$, and the multiplicity of each is the number of elements of $\{i:\gamma_i=\gamma_j\}$, which is finite because $\sum_{i\geq1}\gamma_i<\infty$. All in all, $\spec (D_\Phi)=\gamma$.

As for the eigenvalue $0$ there are two cases.
\begin{enumerate}[(i)]
  \item If $\{\phi_j:\gamma_j>0\}$ is not a complete orthonormal system of $L^2(\Omega)$, which is always the case when $\rk(\gamma)<\infty$, then $\ker D_\Phi\neq\{0\}$ and $0$ is an eigenvalue, of multiplicity $\dim\ker D_\Phi$.
      \begin{itemize}
        \item When $\rk(\gamma)<\infty$ the range of $D_\Phi$ has finite dimension and so the multiplicity of the eigenvalue $0$ is infinite.
        \item When $\rk(\gamma)=\infty$ the multiplicity of the eigenvalue $0$ can be any value in $\N\cup\{\infty\}$; for instance it is $1$ if the $\phi_j$s are obtained by removing a single vector from an orthonormal basis.
      \end{itemize}
  \item If $\rk(\gamma)=\infty$ and $\Phi$ is an orthonormal basis of $L^2(\Omega)$, then $D_\Phi$ is injective and $0$ is not an eigenvalue. However, since $\gamma_j\to0$ and the spectrum is closed, $0$ belongs to the spectrum of $D_\Phi$ anyway.
\end{enumerate}

The state $\Phi$ is determined by its density matrix $D_\Phi$ only up to a unitary change of basis in each eigenspace. For each eigenvalue $\eta>0$ of $D_\Phi$, the sum $\sum_{j:\gamma_j=\eta}P_{\phi_j}$ is the orthogonal projection onto the eigenspace $\ker(D_\Phi-\eta)$, and it does not depend on the orthonormal basis of that eigenspace. For instance, if $\gamma_i=\gamma_j$ and $|a|^2+|b|^2=1$, then
\[
P_{a\phi_i+b\phi_j}+P_{-\bar b\phi_i+\bar a\phi_j}=P_{\phi_i}+P_{\phi_j},
\]
so replacing $(\phi_i,\phi_j)$ by $(a\phi_i+b\phi_j,\,-\bar b\phi_i+\bar a\phi_j)$ leaves $D_\Phi$ unchanged. Moreover the orbitals with $\gamma_j=0$ do not enter $D_\Phi$ at all.

On the other hand, the density $\rho_\Phi$ of the state $\Phi$, does not see this ambiguity. Indeed, by \cref{lem:density}, $\rho_\Phi=\sum_{j\geq1}\gamma_j|\phi_j|^2$ is precisely the density $\rho_{D_\Phi}$ of the trace-class operator $D_\Phi$, i.e.
\[
\int_\Omega V\rho_{\Phi}=\tr(VD_\Phi)\qquad\text{for every }V\in L^\infty(\Omega).
\]
Therefore $\rho_\Phi$ depends on $\Phi$ only through $D_\Phi$.

\subsection{The energy space}\label{ssec:energy-space}

Let $\Hz$ be as in \ref{H:sob}. By the multiplication operator form of the spectral theorem \cite[Theorem~VIII.4]{ReedSimon1}, there exist a finite measure space $(M,\mu)$, a measurable function $h\colon M\to[0,\infty)$ and a unitary operator $U\colon L^2(\Omega)\to L^2(M,\mu)$ such that $U\Hz U^{-1}$ is the operator of multiplication by $h$. Functions of $\Hz$ are defined by conjugation with $U$ as functions of $h$. We set
\[
R:=(1+\Hz)^{-1/2},\qquad S:=\Hz^{1/2}\,(1+\Hz)^{-1/2},
\]
that is, $URU^{-1}$ and $USU^{-1}$ are the operators of multiplication by $(1+h)^{-1/2}$ and $h^{1/2}(1+h)^{-1/2}$, respectively.

We will use the properties of $R$ and $S$ several times, so we summarize them in the following statement.

\begin{lemma}\label{lem:R-S}
The operators $R$ and $S$ are bounded, self-adjoint, nonnegative, of norm at most $1$, and they commute. Moreover, $R$ is injective, its range is $\dom\big((1+\Hz)^{1/2}\big)=\dom(\Hz^{1/2})=\fdz$, which is dense in $L^2(\Omega)$, and
\[
\Hz^{1/2}Ru=Su\quad\text{for }u\in L^2(\Omega),\qquad R\,\Hz^{1/2}u=Su\quad\text{for }u\in\fdz.
\]
Similarly,
\[
(1+\Hz)^{1/2}Ru=u\quad\text{for }u\in L^2(\Omega),\qquad R\,(1+\Hz)^{1/2}u=u\quad\text{for }u\in\fdz.
\]
Finally, $R$ is a unitary map from $L^2(\Omega)$ onto $\fdz$.
\end{lemma}

\begin{proof}
Conjugating by $U$, every statement reduces to a statement about multiplication operators on $L^2(M,\mu)$. The functions $(1+h)^{-1/2}$ and $h^{1/2}(1+h)^{-1/2}$ take values in $[0,1]$, which gives boundedness, self-adjointness, nonnegativity, the bound on the norm and commutativity. Moreover, since $(1+h)^{-1/2}>0$ everywhere, $R$ is injective.

For $g\in L^2(M,\mu)$, the function $f=(1+h)^{-1/2}g\in L^2(M,\mu)$ satisfies $(1+h)^{1/2}f=g\in L^2(M,\mu)$.  Hence $\operatorname{Ran}R\subset\dom\big((1+\Hz)^{1/2}\big)$. Conversely, if $(1+h)^{1/2}f\in L^2(M,\mu)$, then $f=(1+h)^{-1/2}\big[(1+h)^{1/2}f\big]$ lies in the range of $R$. All in all, $\operatorname{Ran}R=\dom\big((1+\Hz)^{1/2}\big)$. The same two computations show that $(1+\Hz)^{1/2}Ru=u$ for every $u\in L^2(\Omega)$ and $R(1+\Hz)^{1/2}u=u$ for every $u\in\dom\big((1+\Hz)^{1/2}\big)$.

For $f\in L^2(M,\mu)$ we have $\int(1+h)|f|^2\,d\mu<\infty$ if and only if $\int h|f|^2\,d\mu<\infty$, therefore $\dom\big((1+\Hz)^{1/2}\big)=\dom(\Hz^{1/2})=\fdz$.

The range of $R$ is dense because $R$ is self-adjoint and injective, so that $\overline{\operatorname{Ran}R}=(\ker R)^\perp=L^2(\Omega)$.

Let $g\in L^2(M,\mu)$. By the previous paragraph, $Rg\in\dom(\Hz^{1/2})$, and $\Hz^{1/2}Rg$ is the function $h^{1/2}(1+h)^{-1/2}g=Sg$; hence $\Hz^{1/2}R=S$ on all of $L^2(\Omega)$. Similarly, if $u\in\fdz$, then $\Hz^{1/2}u\in L^2(\Omega)$, and therefore $R\,\Hz^{1/2}u=U^{-1}(1+h)^{-1/2}h^{1/2}Uu=U^{-1}h^{1/2}(1+h)^{-1/2}Uu=Su$.

Finally, for $g\in L^2(\Omega)$ we have $\|Rg\|_{\fdz}=\big\|(1+\Hz)^{1/2}Rg\big\|_2=\|g\|_2$, and $R$ maps onto $\fdz$, so $R$ is unitary from $L^2(\Omega)$ onto $\fdz$.
\end{proof}

We are ready to define the energy space for this paper.
\begin{definition}[Energy space]\label{def:energy-space}
The \emph{energy space} is
\begin{align*}
\Hil&:=\left\{A\in\sS_1:\ \exists T\in\sS_1\text{ s.t. }T=T^*,A=RTR\right\}.
\end{align*}
For $A\in\Hil$ we define $\|A\|_\Hil:=\|T\|_{\sS_1}$. We denote
$\Hil_+:=\{A\in\Hil:\ A\geq0\}$ the positive cone of $\Hil$.
\end{definition}

Some useful comments are in order.
\begin{itemize}
  \item The operator $T$ such that $A=RTR$ is unique. Indeed, if $R(T_1-T_2)R=0$, then $(T_1-T_2)R=0$ by injectivity of $R$, and $T_1-T_2=0$ because the range of $R$ is dense. As a consequence the above is a good definition for $\|\cdot\|_{\Hil}$. Moreover the map $\Hil\ni A\to T\in\sS_1$ is well-defined and linear.
  \item One can easily check that indeed $\Hil$ is a real vector subspace of $\sS_1$ and that in virtue of the properties of $R$, $\|\cdot\|_{\Hil}$ satisfies the axioms of norm.
  \item Since $R$ is self-adjoint, if $A\in\Hil$, then $A=A^*$.
  \item Since $\sS_1$ is a two-sided ideal, \eqref{eq:S1-ideal} gives
        \[
        \|A\|_{\sS_1}\leq\|R\|^2\,\|T\|_{\sS_1}\leq\|A\|_\Hil .
        \]
  \item Every $A\in\Hil$ maps $L^2(\Omega)$ into the range of $R$, that is, into $\fdz=\dom(\Hz^{1/2})$. Hence $\Hz^{1/2}A\Hz^{1/2}$ is defined on $\fdz$, where it coincides with $STS$, and we denote by
        \begin{equation}\label{eq:Hz-A-sandwich}
          \Hz^{1/2}A\Hz^{1/2}:=STS\in\sS_1
        \end{equation}
        its unique bounded extension to $L^2(\Omega)$. Furthermore, this definition, implies
        \begin{equation}\label{eq:Hz-sandwich-estimate}
        \big|\tr\big(\Hz^{1/2}A\Hz^{1/2}\big)\big|\leq\|S\|^2\|T\|_{\sS_1}\leq\|A\|_\Hil.
        \end{equation}
  \item If $A=RTR\in\Hil_+$, then $T\geq0$. Indeed, for $x\in L^2(\Omega)$ we have $\langle Rx,TRx\rangle=\langle x,Ax\rangle\geq0$, and the range of $R$ is dense in $L^2(\Omega)$. Conversely, if $T\in\sS_1$ and $T\geq0$, then $A=RTR\in\Hil_+$.
\end{itemize}

Let $A\in\sS_1$ with $A\geq0$, and let $A=\sum_{j\geq1}\nu_jP_{\psi_j}$ be a spectral decomposition, with $\nu_j\geq0$ and $(\psi_j)_{j\geq1}$ orthonormal. The \emph{kinetic energy} of $A$ is
\begin{equation}\label{eq:trDelta}
\tr(\Hz A)=\sum_{j\geq1}\nu_j\,\qz(\psi_j)\in[0,+\infty],
\end{equation}
with the conventions $\qz(\psi)=+\infty$ if $\psi\notin\fdz$ and $0\cdot\infty=0$. As discussed in \cref{lem:form-trace}, this quantity is well-defined (possibly infinite) and it does not depend on the choice of eigenbasis, and it can be computed with any rank-one decomposition of $A$. In the same way, applying the definition of \cref{lem:form-trace} to the nonnegative operator $1+\Hz$, we have
\begin{equation}\label{eq:trH1}
    \tr\big((1+\Hz)A\big):=\sum_{j\geq1}\nu_j q_{1+\Hz}(\psi_j)=\sum_{j\geq1}\nu_j(\|\psi_j\|_2^2+\qz(\psi_j))=\tr A+\tr(\Hz A).
\end{equation}

We have the following characterization of the energy space.

\begin{lemma}\label{lem:H+char}
Let $A\in\sS_1$ with $A\geq0$. Then $A\in\Hil_+$ if and only if $\tr(\Hz A)<\infty$. Moreover, if $A\in\Hil_+$, we have
\begin{align}
\|A\|_\Hil&=\tr A+\tr(\Hz A),\label{eq:normH+}\\
\tr\big(\Hz^{1/2}A\Hz^{1/2}\big)&=\tr(\Hz A).\label{eq:trDelta-sandwich}
\end{align}
\end{lemma}

\begin{proof}
Let $A\in\sS_1$ with $A\geq0$ and assume that $\tr(\Hz A)<\infty$, and let $A=\sum_{j\geq1}\nu_jP_{\psi_j}$ be a spectral decomposition. Then by \eqref{eq:trDelta} every $\psi_j$ with $\nu_j>0$ lies in $\fdz$, and for such $j$ we set $g_j:=(1+\Hz)^{1/2}\psi_j$, so that $\|g_j\|^2_2=\|\psi_j\|^2_{\fdz}=(\|\psi_j\|_2^2+\qz(\psi_j))$ by \eqref{eq:q-Laplacian}. Then \eqref{eq:trH1} gives $\sum_{j:\nu_j>0}\nu_j\|g_j\|_2^2=\tr A+\tr(\Hz A)<\infty$. Whence $T:=\sum_{j:\nu_j>0}\nu_jP_{g_j}$ is a rank-one decomposition for a nonnegative operator $T\in\sS_1$. By \eqref{eq:BPB} and the fact that $T\mapsto RTR$ is continuous on $\sS_1$, we have $RTR=\sum_{j:\nu_j>0}\nu_jP_{Rg_j}=\sum_{j:\nu_j>0}\nu_jP_{\psi_j}=A$, hence $A\in\Hil_+$.

Conversely, let $A=RTR\in\Hil_+$. Let $T=\sum_{i\geq1}\tau_iP_{\chi_i}$ be a spectral decomposition, with $\tau_i\geq0$, so that $\|A\|_\Hil=\|T\|_{\sS_1}=\sum_{i\geq1}\tau_i$. Again, \eqref{eq:BPB} and the fact that $T\mapsto RTR$ and $T\mapsto STS$ are continuous on $\sS_1$, we have $A=RTR=\sum_{i\geq1}\tau_iP_{R\chi_i}$ and $STS=\sum_{i\geq1}\tau_iP_{S\chi_i}$. These are rank-one decompositions, since $\|R\chi_i\|_2,\|S\chi_i\|_2\leq1$. Moreover $\|R\chi_i\|_{\fdz}=\|\chi_i\|_2=1$ by \eqref{eq:q-Laplacian}, and  $\qz(R\chi_i)=\|\Hz^{1/2}R\chi_i\|_2^2=\|S\chi_i\|_2^2$ by definition of $\qz$. Therefore \eqref{eq:trH1} gives
\begin{equation*}
    \tr A+\tr(\Hz A)=\sum_{i\geq 1}\tau_i(\|R\chi_i\|_2^2+\qz(R\chi_i))=\sum_{i\geq1}\tau_i\|R\chi_i\|_{\fdz}^2=\sum_{i\geq1}\tau_i=\|A\|_\Hil.
\end{equation*}
This proves that $\tr(\Hz A)<\infty$ and \eqref{eq:normH+}, as both $\tr A$ and $\|A\|_\Hil$ are finite.  On the other hand, by \cref{lem:form-trace} and \eqref{eq:trDelta} we have
\begin{equation*}
  \tr(\Hz A) =\sum_{i\geq1}\tau_iq_{\Hz}(R\chi_i)=\sum_{i\geq1}\tau_i\|S\chi_i\|_2^2=\tr(STS)=\tr(\Hz^{1/2}A\Hz^{1/2}),
\end{equation*}
that is \eqref{eq:trDelta-sandwich}.
\end{proof}

In view of \cref{lem:H+char}, we extend the notation $\tr(\Hz\,\cdot\,)$ to the whole energy space.

\begin{definition}[Kinetic energy on $\Hil$]\label{def:trH0}
For $A=RTR\in\Hil$ we set
\begin{equation}\label{eq:trH0-linear}
\tr(\Hz A):=\tr\big(\Hz^{1/2}A\Hz^{1/2}\big)=\tr(STS).
\end{equation}
\end{definition}

We make the following comments.
\begin{itemize}
  \item By \eqref{eq:trDelta-sandwich}, \eqref{eq:trH0-linear} agrees with \eqref{eq:trDelta} on $\Hil_+$, so the notation is unambiguous. Moreover, by \cref{lem:H+char}, $\tr(\Hz D)=+\infty$ for every $D\in\sS_1$ with $D\geq0$ and $D\notin\Hil$.
  \item By \eqref{eq:Hz-sandwich-estimate}, $A\mapsto\tr(\Hz A)$ is a continuous linear functional on $\Hil$, with
  \[
  |\tr(\Hz A)|\leq\|A\|_\Hil\qquad(A\in\Hil).
  \]
  In particular, the kinetic energy on $\Hil_+$ is the restriction of a continuous linear functional on $\Hil$.
\end{itemize}

We recall that $T_n\wsto T$ in $\sS_1$ if and only if
\[
\tr(T_nK)\longrightarrow\tr(TK)\qquad\text{for every compact operator }K\text{ on }L^2(\Omega).
\]
(see \cref{it:S1-dual} in \cref{ssec:trace_class_ops}).
By definition of $\Hil$ and uniqueness of $T$, the map $T\mapsto RTR$ is a linear isometry from the self-adjoint part of $\sS_1$ onto $\Hil$. Hence we can use this isometry to lift to $\Hil$ the weak-$\star$ topology of $\sS_1$.

\begin{definition}\label{def:Hil-wstar}
  Let $A\in\Hil$. We say that a sequence $(A_n)_{n\geq1}$ in $\Hil$ converges weakly-$\star$ to $A$ and we write $A_n\wsto A$ in $\Hil$  if $T_n\wsto T$ in $\sS_1$, where $A_n=RT_nR$ for every $n\geq1$ and $A=RTR$.
\end{definition}

In the next lemma we give a characterization of this convergence, expressing it in terms of $A_n$.

\begin{lemma}\label{lem:Hil-wstar}\hfil
\begin{enumerate}[(i)]
  \item\label{it:Hil-to-S1} If $A_n\wsto A$ in $\Hil$, then $A_n\wsto A$ in $\sS_1$.
  \item\label{it:Hil-to-S1-kinetic} If $A_n\wsto A$ in $\Hil$, then $\Hz^{1/2}A_n\Hz^{1/2} \wsto \Hz^{1/2}A\Hz^{1/2}$ in $\sS_1$.
  \item\label{it:Hplus-closed} $\Hil_+$ is weakly-$\star$ sequentially closed in $\Hil$.
  \item\label{it:Hil-compact} Bounded sets of $\Hil$ are weakly-$\star$ sequentially precompact: every sequence $(A_n)_{n\geq 1}$ such that $\sup_n\|A_n\|_\Hil<\infty$ has a subsequence converging weakly-$\star$ in $\Hil$ to some $A\in\Hil$.
  \item\label{it:Hil-wstar-char} Let $A\in\Hil$. Then $A_n\wsto A$ in $\Hil$ if and only if $\sup_n\|A_n\|_\Hil<\infty$ and $A_n\wsto A$ in $\sS_1$.
\end{enumerate}
\end{lemma}

In other words, \cref{it:Hil-wstar-char} shows that on bounded sequences the weak-$\star$ convergence in $\Hil$ is just the  weak-$\star$ convergence in $\sS_1$. Moreover, by \cref{it:Hil-to-S1-kinetic}, it automatically entails the weak-$\star$ convergence of the \say{kinetic terms} $\Hz^{1/2}A_n\Hz^{1/2}$.

\begin{proof} Throughout, $A_n=RT_nR$ and $A=RTR$. By \eqref{eq:Hz-A-sandwich}, this gives $\Hz^{1/2}A_n\Hz^{1/2}=ST_nS$.
\begin{enumerate}[label=(\roman*),
                  labelwidth=\widthof{(i) and (ii)},
                  leftmargin=!]
  \item[(i) and (ii)] If $K$ is compact, so are $RKR$ and $SKS$, and by the cyclic
        property of trace \eqref{eq:trace-cyclic}
        \begin{equation}\label{eq:Hil-pairing}
        \tr(A_nK)=\tr(T_n\,RKR),\qquad\tr\big(\Hz^{1/2}A_n\Hz^{1/2}\,K\big)=\tr(T_n\,SKS),
        \end{equation}
        and similarly for $A$ and $T$. The sought claims follow immediately from the definition of weak-$\star$ convergence on $\Hil$ and $\sS_1$.
  \setcounter{enumi}{2}
  \item Let $D_n=RT_nR\in\Hil_+$ with $D_n\wsto D=RTR$ in $\Hil$. Since $D_n\geq0$, by one of the comments after \cref{def:energy-space}, $T_n\geq 0$, too. Therefore $T\geq 0$ by \cref{it:S1-closed} in \cref{ssec:trace_class_ops} and since $R$ is self-adjoint, $D=RTR\geq0$, as well.
  \item Since $\|T_n\|_{\sS_1}=\|A_n\|_\Hil$ is bounded, by \cref{it:S1-dual} in \cref{ssec:trace_class_ops} there are a subsequence $(T_{n_k})$ and an operator $T\in\sS_1$ with $T_{n_k}\wsto T$ in $\sS_1$. By \cref{it:S1-closed} in \cref{ssec:trace_class_ops} $T$ is self-adjoint. Hence $A:=RTR\in\Hil$ and $A_{n_k}\wsto A$ in $\Hil$.
  \item If $A_n\wsto A$ in $\Hil$, then $T_n\wsto T$ in $\sS_1$ and $\sup_n\|A_n\|_\Hil=\sup_n\|T_n\|_{\sS_1}<\infty$ by \cref{it:S1-dual} in \cref{ssec:trace_class_ops}, and the convergence part of the statement is given by \cref{it:Hil-to-S1}.

      Conversely, assume that $(A_n)_{n\geq1}$ is bounded in $\Hil$ and that $\tr(A_nK)\to\tr(AK)$ for every compact $K$. We have to show that $T_n\wsto T$ in $\sS_1$. To this aim, consider a subsequence of $(T_n)_{n\geq1}$. As in the proof of \cref{it:Hil-compact}, there is a further subsequence $T_{n_k}\wsto T'$ in $\sS_1$, with $T'$ self-adjoint, so that $A_{n_k}\wsto RT'R$ in $\Hil$. By \cref{it:Hil-to-S1}, $\tr(A_{n_k}K)\to\tr(RT'RK)$ for every compact $K$, while by assumption $\tr(A_{n_k}K)\to\tr(AK)$. Hence $RT'R$ and $A=RTR$ have the same pairing with all compact operators. By \cref{it:S1-closed} in \cref{ssec:trace_class_ops}, this gives $RT'R=A=RTR$, and therefore $T'=T$ by the uniqueness of $T$. Since the subsequence was arbitrary, we have that $T_n\wsto T$ in $\sS_1$.
\end{enumerate}
\end{proof}

By construction, every $A\in\Hil$ is a self-adjoint trace-class operator, so it has a density $\rho_A\in L^1(\Omega)$ (\cref{lem:density}). However, belonging to $\Hil$ results in more integrable densities.

\begin{lemma}\label{lem:rhoA}
Let $A\in\Hil$. Then $\rho_A\in L^1\cap L^{\ps}$, and with $\Cu:=\max\{1,\Cz\}$,
\begin{equation}\label{eq:rhoA}
\|\rho_A\|_1\leq\|A\|_{\sS_1}\leq\|A\|_\Hil,\qquad\|\rho_A\|_{\ps}\leq \Cz\|A\|_\Hil,\qquad\|\rho_A\|_q\leq\Cu\|A\|_\Hil,\quad(1\leq q\leq \ps).
\end{equation}
\end{lemma}

\begin{proof}
Write $A=RTR$ and let $T=\sum_{i\geq1}\tau_iP_{\chi_i}$ be a spectral decomposition, so that
\[
\|A\|_\Hil=\|T\|_{\sS_1}=\sum_{i\geq1}|\tau_i|.
\]
Set $f_i:=R\chi_i\in\fdz$. By \eqref{eq:BPB} we have $RP_{\chi_i}R=P_{R\chi_i}=P_{f_i}$ and continuity on $\sS_1$ of the map $T\mapsto RTR$ gives $A=\sum_{i\geq1}\tau_iP_{f_i}$. This is a rank-one decomposition, since $\|f_i\|_2\leq\|R\|\,\|\chi_i\|_2\leq1$ and hence $\sum_{i\geq1}|\tau_i|\,\|f_i\|_2^2\leq\sum_{i\geq1}|\tau_i|=\|A\|_\Hil<\infty$. Therefore $\rho_A=\sum_{i\geq1}\tau_i|f_i|^2\in L^1(\Omega)$ by \cref{lem:density}.

The Sobolev inequality \eqref{eq:H-sobolev} and \eqref{eq:q-Laplacian} give
\[
\||f_i|^2\|_{\ps}=\|f_i\|_{2\ps}^2\leq\Cz\|f_i\|^2_{\fdz}=\Cz\|\chi_i\|^2_2=\Cz
\]
Hence the series defining $\rho_A$ converges absolutely in $L^{\ps}(\Omega)$, and necessarily to a function that is equal almost-everywhere to $\rho_A$. Moreover, the display above implies $\|\rho_A\|_{\ps}\leq\Cz\sum_{i\geq1}|\tau_i|=\Cz\|A\|_\Hil$.

So far we have proven the first two formulas of \eqref{eq:rhoA}. The cases $q=1$ and $q=\ps$ of the third formula follow immediately, while the case $1<q<\ps$ is obtained from the first two by interpolation with the Hölder inequality.
\end{proof}

We conclude this subsection with the following statement, which bridges between states and their density matrices, as defined in \cref{ssec:orbitals,ssec:dm} respectively, and trace class operators and the positive cone of the energy space of \cref{def:energy-space}.

\begin{proposition}[States in the energy space]\label{cor:states-energy}\hfil
\begin{enumerate}[(i)]
  \item\label{it:state-to-H} If $\Phi$ is a state with occupation sequence $\gamma$, then $D_\Phi\in\Hil_+$,
  \[
  \tr(D_\Phi)=N,\qquad\tr(\Hz D_\Phi)=\Tk(\Phi),\qquad\|D_\Phi\|_\Hil=N+\Tk(\Phi).
  \]
  \item\label{it:H-to-state} Conversely, if $D\in\Hil_+$ and $(\psi_j)_{j\geq1}$ is an orthonormal family with $D\psi_j=\nu_j(D)\psi_j$ for every $j\geq1$, then $\Psi=(\psi_j)_{j\geq1}$ is a state with occupation sequence $\spec D$, and $D_\Psi=D$. In particular, $\Phi\mapsto D_\Phi$ maps the set of states with occupation sequence $\gamma$ onto $\{D\in\Hil_+:\ \spec D=\gamma\}$.
\end{enumerate}
\end{proposition}

\begin{proof} We prove each statement separately.
\begin{enumerate}[(i)]
  \item By definition of state, $D_\Phi=\sum_{j\geq1}\gamma_jP_{\phi_j}$ is a rank-one decomposition with $\phi_j\in\fdz$ whenever $\gamma_j>0$, so $\tr(\Hz D_\Phi)=\sum_{j\geq1}\gamma_j\,\qz(\phi_j)=\Tk(\Phi)<\infty$ by \eqref{eq:trDelta}. The rest follows from \cref{lem:H+char} and $\tr D_\Phi=N$.
  \item For every eigenvalue $\eta>0$ of $D$, the eigenspace $\ker(D-\eta)$ has dimension $\#\{j:\nu_j(D)=\eta\}<\infty$, and the vectors $\psi_j$ with $\nu_j(D)=\eta$ are that many orthonormal elements of it, hence an orthonormal basis of it. Therefore $D=\sum_{j\geq1}\nu_j(D)P_{\psi_j}$ is a spectral decomposition of $D$ in the sense of \eqref{eq:spectral-dec}. By \cref{lem:H+char}, $\sum_{j\geq1}\nu_j(D)\,\qz(\psi_j)=\tr(\Hz D)<\infty$, so every $\psi_j$ with $\nu_j(D)>0$ lies in $\fdz$ and $\Psi$ is a state with finite weighted kinetic energy. By construction, $D_\Psi=\sum_{j\geq1}\nu_j(D)P_{\psi_j}=D$.
\end{enumerate}
\end{proof}

We conclude this subsection with some comments.
\begin{itemize}
  \item For $D\in\Hil_+$ an orthonormal family as in \cref{it:H-to-state} of \cref{cor:states-energy} always exists, indeed, since $D\geq0$ and $D\in\sS_1$, $D$ admits a spectral decomposition (see \cref{prop:A_spectral-dec}).
  \item For every $D\in\Hil_+$, $\rho_D\in L^1\cap L^{\ps}$, and $\Cu$ as in \cref{lem:rhoA}
      \begin{equation}\label{eq:rhoD}
        \|\rho_D\|_1=\tr D,\qquad\|\rho_D\|_{\ps}\leq\Cz\|D\|_\Hil,\qquad\|\rho_D\|_q\leq\Cu\|D\|_\Hil,\quad(1\leq q\leq \ps).
      \end{equation}
      This is nothing but \cref{lem:rhoA}, applied to $D\in\Hil_+$. Moreover, it corresponds to \eqref{eq:rhoL1-true} and \eqref{eq:rhoL3} in terms of $D\in\Hil_+$ instead of states.
  \item The interpolation estimate \eqref{eq:interp} holds for $D\in\Hil_+$, with $\rho_\Phi$, $N$ and $\Tk(\Phi)$ replaced by $\rho_D$, $\tr(D)$ and $\tr(\Hz D)$ respectively:
      \begin{equation}\label{eq:H-interp}
            \int_\Omega\rho_D^{q}
            \leq \left( \tr D \right)^{\frac{\ps-q}{\ps-1}} \left( \Cz(\tr(D)+\tr(\Hz D)) \right)^{\frac{\ps(q-1)}{\ps-1}},\qquad (1\leq q\leq\ps).
      \end{equation}
      Indeed, taking $\Psi$ as in \cref{it:H-to-state} of \cref{cor:states-energy}, i.e. $D=D_\Psi$, we have a rank-one decomposition of $D$: $\sum_{j\geq1}\nu_j(D)P_{\psi_j}$. Then $\rho_D=\rho_\Psi$ by \cref{lem:density}, $\tr D=\sum_{j\geq1}\nu_j(D)$ and $\Tk(\Psi)=\tr(\Hz D)$ by \cref{it:state-to-H} of \cref{cor:states-energy}, so \eqref{eq:H-interp} is just \eqref{eq:interp} for the state $\Psi$, together with \eqref{eq:normH+}.
  \item Both the density and the weighted kinetic energy, i.e. the two basic quantities attached to a state and relevant to this paper, are only functions of the density matrix of the state.
  \item In the light of \cref{cor:states-energy}, we will call the elements of $\Hil_+$ density matrices.
\end{itemize}

Finally, we stress that nothing in this subsection uses more than the spectral theorem for $\Hz$ and the Sobolev inequality \eqref{eq:H-sobolev}; in particular \ref{H:cpt} is not used.

\subsection{Hulls and orbits}\label{ssec:orbit-hull}

\begin{definition}\label{def:majorization}
  Let $\gamma,\nu\in\ell^1_+$. We write
  \[
  \nu\wmaj\gamma\qquad\mbox{if and only if}\qquad\sum_{i=1}^k\nu_i\leq\sum_{i=1}^k\gamma_i\ \ \text{for all }k\geq1 .
  \]
  The relation $\nu\wmaj\gamma$ is called \emph{weak majorization}\footnote{This notation follows \cite[Ch.~1, \S A]{MarshallOlkinArnold2011}, where $\nu\wmaj\gamma$ is called \emph{weak submajorization}. Majorization goes back to \cite{HardyLittlewoodPolya1952}; weak majorization was introduced independently by Tomi\'c \cite{Tomic1949} and Weyl \cite{Weyl1949}. For sequences in $\ell^1_+$ the definitions are the same as in the finite-dimensional case, with $\nu$ and $\gamma$ arranged in non-increasing order.}. If in addition $\sum_{i\geq1}\nu_i=\sum_{i\geq1}\gamma_i$, we write $\nu\maj\gamma$, this relation is called \emph{majorization}.
\end{definition}

\begin{definition}[Hull, equal-trace hull, orbit]\label{def:orbit-hull}
Let $\gamma\in\ell^1_+$ with $N=\sum_{j\geq 1}\gamma_j$.
\begin{enumerate}[(a)]
  \item The \emph{hull} of $\gamma$ is
  \[
  \hull_\gamma:=\left\{D\in\Hil_+:\ \spec D\wmaj\gamma\right\}.
  \]
  \item The \emph{equal-trace hull} is
  \[
  \hull^=_\gamma:=\left\{D\in\Hil_+:\ \spec D\maj\gamma\right\}=\{D\in\hull_\gamma:\tr D=N\}.
  \]
  \item The \emph{orbit} of $\gamma$ is
  \[
  \orb_\gamma:=\left\{D\in\Hil_+:\ \spec D=\gamma\right\}=\left\{D_\Phi:\ \Phi\ \text{a state with occupations}\ \gamma\right\}.
  \]
\end{enumerate}
\end{definition}

We can make the following comments.
\begin{itemize}
  \item The equality of the two descriptions of $\orb_\gamma$ is given by \cref{cor:states-energy}.
  \item Clearly $\orb_\gamma\subset\hull^=_\gamma\subset\hull_\gamma$, indeed, if we write $\nu:=\spec D$, the first set is defined by $\nu=\gamma$, the second by $\nu\maj\gamma$, and the third by $\nu\wmaj\gamma$.
  \item In other words, $\orb_\gamma$ is the set of density matrices with \emph{prescribed occupation numbers}, i.e. with prescribed eigenvalues.
  \item The name \emph{orbit} refers to the fact that, if $\rk(\gamma)<\infty$, then for every $D\in\orb_\gamma$ we have $\orb_\gamma=\{UDU^*:\ U\text{ is unitary}\}\cap\Hil_+$. If $\rk(\gamma)=\infty$ this can fail, since elements of $\orb_\gamma$ may have kernels of different dimensions.
  \item The orbit $\orb_\gamma$ is not convex: the average of two density matrices with the same eigenvalues has, in general, different eigenvalues. For instance $\tfrac12(P_{\psi_1}+P_{\psi_2})$, with $\psi_1,\psi_2$ orthonormal, has eigenvalues $(\tfrac12,\tfrac12)$, while each $P_{\psi_i}$ has eigenvalues $(1,0)$.
  \item The hull $\hull_\gamma$ and the equal-trace hull $\hull^=_\gamma$ are convex, as shown in \cref{lem:hull-basic}, they are somehow natural convex relaxations of the orbit.
\end{itemize}

Two basic properties of the hull are collected in the next lemma; the first is what makes the hull interesting, and the second is the bridge back to the orbit, which applies equally to the weak closure.

\begin{lemma}\label{lem:hull-basic}
Let $\gamma\in\ell^1_+$ and $N:=\sum_{k\geq1}\gamma_k$.
\begin{enumerate}[(i)]
\item\label{it:hull-closed} $\hull_\gamma$ is convex and sequentially closed for the weak-$\star$ topology of $\Hil$.
\item\label{it:hull-equal-convec} $\hull^=_\gamma$ is convex.
\item\label{it:hull-return} Let $D\in\Hil_+$ and $(D_n)_{n\geq1}$ be a sequence in $\Hil_+$ such that $\spec D_n\to\gamma$ in $\ell^1$, and $D_n\wsto D$ in $\Hil$. If $\tr D=N$, then $D_n\to D$ in $\sS_1$ and $D\in\orb_\gamma$.
\end{enumerate}
\end{lemma}

We note that the assumption $\spec D_n\to\gamma$ in $\ell^1$ is trivially satisfied if $D_n\in\orb_\gamma$.

Before proving this lemma, it is convenient to recall the \emph{Ky Fan maximum principle}: let $D\geq0$ be a compact operator on $L^2(\Omega)$, and write $(\nu_j(D))_{j\geq1}$ for $\spec D$. Then, for every $k\geq1$,
\begin{equation}\label{eq:kyfan}
\sum_{i=1}^k\nu_i(D)=\max\left\{\tr(PD):\ P\ \text{an orthogonal projection of rank }k\right\}.
\end{equation}
References and details are provided in \cref{ssec:trace_class_ops}.

\begin{proof}[Proof of \cref{lem:hull-basic}.]
\hfil
\begin{enumerate}[(i)]
  \item Fix $k\geq1$. For $E\in\Hil_+$, let $P_E$ be the orthogonal projection onto $\operatorname{span}\{\psi_1,\dots,\psi_k\}$, where $(\psi_i)_{i\geq 1}$ is an orthonormal family of eigenvectors $E\psi_i=\nu_i(E)\psi_i$. Then $\tr(P_E E)=\sum_{i=1}^k\nu_i(E)$, while \eqref{eq:kyfan} gives $\tr(P_ED)\leq\sum_{i=1}^k\nu_i(D)$ for every $D\in\Hil_+$.

        Let $D,D'\in\hull_\gamma$, $t\in[0,1]$ and $E:=tD+(1-t)D'$, which belongs to $\Hil_+$ since $\Hil_+$ is convex. Then by linearity of the trace
        \begin{align*}
            \sum_{i=1}^k\nu_i(E)=\tr(P_E E)&=t\tr(P_ED)+(1-t)\tr(P_ED')\\
            &\leq t\sum_{i=1}^k\nu_i(D)+(1-t)\sum_{i=1}^k\nu_i(D')\\
            &\leq t\sum_{i=1}^k\gamma_i+(1-t)\sum_{i=1}^k\gamma_i=\sum_{i=1}^k\gamma_i.
        \end{align*}
        Since $k$ is arbitrary, $E\in\hull_\gamma$.

        Let $D_n\in\hull_\gamma$ with $D_n\wsto D$ in $\Hil$. By \cref{lem:Hil-wstar}, $D\in\Hil_+$ and $D_n\wsto D$ in $\sS_1$. Fix $k\geq1$ and define $P_D$ as above. Since $P_D$ has finite rank, it is compact, so by \cref{it:S1-dual} in \cref{ssec:trace_class_ops},\eqref{eq:kyfan} applied to $D_n$, and the fact that $D_n\in\hull_\gamma$ we have
        \[
        \sum_{i=1}^k\nu_i(D)=\tr(P_DD)=\lim_{n\to\infty}\tr(P_DD_n)\leq\liminf_{n\to\infty}\sum_{i=1}^k\nu_i(D_n)\leq\sum_{i=1}^k\gamma_i.
        \]
        Since $k$ is arbitrary, $D\in\hull_\gamma$.
  \item Since $\hull^=_\gamma=\hull_\gamma\cap\{D\in\sS_1:\tr(D)=N\}$ and the latter set is affine, $\hull^=_\gamma$ is convex.
  \item By \cref{lem:Hil-wstar}, $D_n\wsto D$ in $\sS_1$ and $D\in\Hil_+$. Moreover,
        \[
        \tr D_n=\sum_{k\geq1}\nu_k(D_n)\longrightarrow\sum_{k\geq1}\gamma_k=N=\tr D .
        \]
        By \cref{it:S1-scheffe} in \cref{ssec:trace_class_ops}, $D_n\to D$ in $\sS_1$. By the Lidskii-Mirsky inequality, i.e. \cref{it:lidskii} in \cref{ssec:trace_class_ops}, $\spec D=\lim_n\spec D_n=\gamma$ in $\ell^1$. Hence $D\in\orb_\gamma$.
\end{enumerate}
\end{proof}

\subsection{Compactness}\label{ssec:compactness}

The compactness assumption \ref{H:cpt} enters this paper through the next proposition: it upgrades weak-$\star$ convergence in $\Hil$ to norm convergence in $\sS_1$, so that no particles are lost. It can be seen as a version of the Rellich-Kondrachov theorem for $\Hil$ and $\sS_1$.

\begin{proposition}[No loss of particles]\label{lem:rellich}
Assume \ref{H:cpt}. Let $D\in\Hil_+$ and $(D_n)_{n\geq1}$ be a sequence in $\Hil_+$ such that $D_n\wsto D$ in $\Hil$. Then
\[
\tr D_n\to\tr D,\qquad\text{and}\qquad D_n\to D\quad\text{in }\sS_1.
\]
In particular $\spec D_n\to\spec D$ in $\ell^1$, and $\rho_{D_n}\to\rho_D$ in $L^1(\Omega)$.
\end{proposition}

\begin{proof}
Write $D_n=RT_nR$ and $D=RTR$, as in \cref{ssec:energy-space}. By \ref{H:cpt}, the operator $R^2=(1+\Hz)^{-1}$ is compact. Hence, by the cyclic property of the trace \eqref{eq:trace-cyclic} and the definition of weak-$\star$ convergence in $\Hil$,
\[
\tr D_n=\tr\left(T_nR^2\right)\longrightarrow\tr\left(TR^2\right)=\tr D .
\]
By \cref{lem:Hil-wstar}\ref{it:Hil-to-S1}, $D_n\wsto D$ in $\sS_1$, and since $D_n\geq0$, \cref{it:S1-scheffe} in \cref{ssec:trace_class_ops} gives $D_n\to D$ in $\sS_1$. The claim on the spectra is the Lidskii-Mirsky inequality, i.e. \cref{it:lidskii} in \cref{ssec:trace_class_ops}, and the one on the densities is \cref{lem:density}\ref{it:density-lin}.
\end{proof}

To conclude, we make the following comments.

\begin{itemize}
  \item Comparing \cref{lem:rellich} with \cref{lem:hull-basic}\ref{it:hull-return} we can appreciate the effect of \ref{H:cpt}. If $D_n\wsto D$ in $\Hil_+$, $D_n\in\orb_\gamma$ then the proposition gives $\tr(D)=N$, so \cref{lem:hull-basic}\ref{it:hull-return} applies.
  \item Without \ref{H:cpt}, for instance for $\Hz=-\Delta$ on $\R^3$ this is no longer the case. Let $D_n\in\orb_\gamma$ with $D_n\wsto D$ in $\Hil$. By \cref{lem:hull-basic}\ref{it:hull-closed}, $D\in\hull_\gamma$, so $\tr D\leq N$. By \cref{lem:hull-basic}\ref{it:hull-return}, if $\tr D=N$, then $D_n\to D$ in $\sS_1$ and $D\in\orb_\gamma$. If instead $\tr D<N$, $D$ lies in $\hull_\gamma$ but not in $\orb_\gamma$: some particles have been lost. Physically this is ionization. The sequential weak-$\star$ closure of $\orb_\gamma$ is $\{D\in\Hil_+:\ \nu_k(D)\leq\gamma_k\ \text{for all }k\geq1\}$, which in general lies strictly between $\orb_\gamma$ and $\hull_\gamma$ and is not convex. This will be discussed in \cite{ManganelloII}.
\end{itemize}

\section{The Kohn-Sham energy}\label{sec:setting}

Throughout this section $\Hz$ satisfies \ref{H:sob}.

\subsection{Definitions and assumptions}\label{ssec:energy}

\begin{definition}[Energy]\label{def:energy}
The \emph{energy} or \emph{Kohn-Sham energy} of a density matrix $D\in\Hil_+$ with density $\rho=\rho_D$ is
\begin{equation}\label{eq:energy}
\EE(D):=\tr\left(\Hz D\right)+\langle v,\rho\rangle+\frac12\langle \rho,w*\rho\rangle+\int_\Omega\Gxc(\rho).
\end{equation}
\end{definition}
We introduce the following terminology and some comments.
\begin{itemize}
  \item As previously discussed, $\Tk(D):=\tr(\Hz D)$ is the \emph{kinetic energy} of $D$. By \cref{def:trH0} and the comments thereafter, it is the restriction to $\Hil_+$ of the continuous linear functional $A\mapsto\tr(\Hz A)$ on $\Hil$.
  \item The real-valued function $v$ is the \emph{external potential} and the \emph{external potential energy} is $\Eext(\rho):=\langle v,\rho\rangle=\int_\Omega v\rho$.
  \item The real-valued function $w$ is the \emph{interaction potential}. The \emph{Coulomb form} is defined as
  \[
  \Dc(f,g):=\langle f,w*g\rangle=\int_\Omega \overline{f(x)}\left(\int_\Omega w(x-y)\,g(y) \dd y\right)\dd x,
  \]
  and the \emph{Hartree energy} is $\EH(\rho):=\tfrac12\Dc(\rho,\rho)=\tfrac12\langle\rho,w*\rho\rangle$.
  \item $\Gxc$ is the \emph{exchange-correlation energy density} and $\Exc(\rho):=\int_\Omega\Gxc(\rho)$ is the \emph{exchange-correlation energy}.
  \item The first two terms are linear in $D$. The last two terms are nonlinear and account for the interaction between the particles: the Hartree term through the classical electrostatic self-interaction of $\rho$, and the exchange-correlation term through everything else.
\end{itemize}

We formulate the following assumptions which will be used throughout the paper. With \ref{H:sob}, they are the natural ones for the energy \eqref{eq:energy} to be well defined, bounded below and, under \ref{H:cpt}, weakly-$\star$ sequentially lower semicontinuous on the energy space $\Hil$ (\cref{lem:energy-basic}).

\begin{enumerate}[label=(A\arabic*)]
  \item\label{A:v} $v$ is real valued and $v=v_1+v_2$ with $v_1\in L^{\ps'}(\Omega)$ and $v_2\in L^\infty(\Omega)$.
  \item\label{A:w} $w:\R^3\to\R$ is measurable and even, and there exist $r\in[1,\ps)$ and $C_w\geq0$ such that
  \begin{equation}\label{eq:w-bilinear}
    \int_{\R^3}\int_{\R^3}|f(x)|\,|w(x-y)|\,|g(y)|\dd x\dd y\leq C_w\|f\|_{L^1\cap L^r}\|g\|_{L^1\cap L^r}\qquad\text{for all }f,g\in L^1\cap L^r(\R^3).
  \end{equation}
  Moreover $w$ is of \emph{positive type}, that is $\Dc(f,f)\geq0$ for all $f\in L^1\cap L^r$.
  \item\label{A:g} $\Gxc(x)=\int_{0}^{x}\gxc(s)\dd s$ for $x\geq 0$, where $\gxc:[0,\infty)\to\R$ is continuous, and there are a constant $\Cxc\geq0$ and exponents $0<\beta_-\leq\beta_+\leq\ps-1$ such that
    \[
    |\gxc(s)|\leq \Cxc\left(s^{\beta_-}+s^{\beta_+}\right)\quad\text{for all }s\geq0 .
    \]
    Moreover, either $\gxc\geq0$ (\emph{defocusing case}), or $\beta_+<1-\frac1{\ps}$ (\emph{focusing case}).
\end{enumerate}

Some comments are in order.
\begin{itemize}
  \item Some examples of energy functionals satisfying the above assumptions are listed in \cref{sec:examples}, and \ref{A:v}, \ref{A:w}, \ref{A:g} are verified for them. The reader may keep in mind the model case:
    \[
    \Hz=-\Delta,\qquad v=-\frac{Z}{|x|},\qquad w=\frac{1}{|x|},\qquad\gxc(\rho)=c\rho^\beta.
    \]
  \item For $\ps=3$, which is the case of the Laplacian, the above conditions read $v_1\in L^{3/2}$, $r\in[1,3)$, $\beta_+\leq2$ and, in the focusing case, $\beta_+<\tfrac23$.
  \item The assumption $\Hz\geq0$ in assumption \ref{H:sob} is only a choice of normalization, actually it is enough to assume that $\Hz$ is bounded below. Indeed if $\Hz\geq-c$, one replaces $\Hz$ by $\Hz+c$ and $v$ by $v-c$, which changes neither \ref{A:v} above nor the energy, indeed $\tr(cD)=\int_{\Omega}c\rho_D$ by \cref{eq:rhoA-dual}.
  \item By \eqref{eq:w-bilinear}, the integrals defining $\Dc(f,g)$ converge absolutely for $f,g\in L^1\cap L^r$, and
    \begin{equation}\label{eq:w-holder}
        |\Dc(f,g)|\leq C_w\|f\|_{L^1\cap L^r}\|g\|_{L^1\cap L^r};
    \end{equation}
  \item Since $w$ is real and even, $\overline{\Dc(f,g)}=\Dc(g,f)$, hence $\Dc(f,f)$ is real, so the positive type condition makes sense.
\end{itemize}

To conclude this subsection, we rewrite the energy in terms of a state $\Phi$ with density matrix $D=D_\Phi$:
\[
\EE(\Phi):=\EE(D_\Phi)=\sum_{j\geq1}\gamma_j\left(\qz(\phi_j)+\int_\Omega v|\phi_j|^2\right)+\EE_{\mathrm{H}}(\rho_\Phi)+\EE_{\mathrm{xc}}(\rho_\Phi).
\]
Indeed, $\Tk(D_\Phi)=\sum_{j\geq1}\gamma_j\,\qz(\phi_j)=\Tk(\Phi)$ by \cref{cor:states-energy}, and $\rho_{D_\Phi}=\rho_\Phi$ by \cref{ssec:dm}, which accounts for the Hartree term and the exchange-correlation term. As for the external potential energy, Tonelli's theorem gives $\int_\Omega|v|\rho_\Phi=\sum_{j\geq1}\gamma_j\int_\Omega|v||\phi_j|^2$. Under our assumptions (see \eqref{eq:v-state} in \cref{ssec:energy-properties}), this quantity is finite, hence by Fubini's theorem:
\[
\EE_{\mathrm{ext}}(\rho_\Phi)=\langle v,\rho_\Phi\rangle=\sum_{j\geq1}\gamma_j\int_\Omega v|\phi_j|^2 .
\]

In the light of this, we can make two comments.
\begin{itemize}
  \item The energy of a state $\Phi$ depends on $\Phi$ only through $D_\Phi$, and is therefore invariant under the unitary changes of orbitals within each eigenspace described in \cref{ssec:dm}. In other words, the density matrix $D_\Phi$ is the intrinsic object, and a state $\Phi$ is just a choice of coordinates for it.
  \item The formula above also shows how the orbitals interact through the different terms of the energy. Only the kinetic energy $\Tk$ depends on the full operator $D_\Phi$; the other three terms depend on $\Phi$ only through the density $\rho_\Phi$. In particular, $\EE_{\mathrm{H}}$ and $\EE_{\mathrm{xc}}$, the only nonlinear terms and hence the only ones that couple the orbitals, see the orbitals solely through $\rho_\Phi$.
\end{itemize}

We conclude this subsection with a remark showing that the orthonormality constraint is what makes the problem genuinely different from a scalar one.

\begin{remark}[Why orthonormality]\label{rem:why-ortho}
Physically, orthonormality of the orbitals encodes the \emph{Pauli exclusion principle}. Mathematically, it is what keeps the problem from reducing to a scalar one. To see this, let $\Hz=-\Delta$ be the Dirichlet Laplacian on some bounded $\Omega$, and suppose that in \cref{def:state} the orbitals were only required to be normalized, i.e.\ $\|\phi_j\|_2=1$, but not mutually orthogonal. For such a family, $D_\Phi=\sum_{j\geq1}\gamma_jP_{\phi_j}$ is still a rank-one decomposition of a nonnegative trace-class operator, so \cref{lem:form-trace} and \cref{lem:density} still give $\tr(\Hz D_\Phi)=\Tk(\Phi)$ and $\rho_{D_\Phi}=\rho_\Phi$. Hence $\EE(D_\Phi)$ is still given by the orbital formula above, and, as there, every term except the kinetic one depends on $\Phi$ only through $\rho_\Phi$. Given any such $\Phi$, set
\[
u:=\sqrt{\frac{\rho_\Phi}{N}},\qquad \Phi':=(u,u,u,\dots).
\]
Then $\|u\|_2=1$ and $\rho_{\Phi'}=\sum_{j\geq1}\gamma_j |u|^2=\rho_\Phi$, while by the Hoffmann-Ostenhof inequality \eqref{eq:A_HO}
\[
\Tk(\Phi')=N\|\nabla u\|_2^2=\|\nabla\sqrt{\rho_\Phi}\|_2^2\leq\Tk(\Phi).
\]
Hence passing from $\Phi$ to $\Phi'$ never increases the energy. The minimization would thus reduce to families of identical orbitals, that is, to a scalar Hartree-type problem for the single function $\sqrt N\,u=\sqrt{\rho_\Phi}$, with $\|\sqrt{\rho_\Phi}\|_2^2=N$. Orthonormality prevents this collapse, whence it is the ultimate source of the problems studied here.
\end{remark}

\subsection{Basic properties of the energy}\label{ssec:energy-properties}

\begin{proposition}[The energy on $\Hil_+$]\label{lem:energy-basic}
Assume \ref{H:sob} and \ref{A:v},\ref{A:w},\ref{A:g}.
\begin{enumerate}[(i)]
    \item\label{it:finite} (Good definition and a priori bounds.) For every $\e>0$ there is $C_\e$, depending only on $\e$, $\Cz$ and $v$, such that
    \begin{align}
    \int_\Omega|v||\phi|^2&\leq\e\,\qz(\phi)+C_\e\|\phi\|_2^2\qquad\text{for all }\phi\in\fdz,\label{eq:v-form-bound}\\
    \int_\Omega|v|\rho_D&\leq\e\tr(\Hz D)+C_\e\tr D\qquad\text{for all }D\in\Hil_+ .\label{eq:v-state}
    \end{align}
    Moreover, for every $D\in\Hil_+$
    \begin{align}
    0\leq\Dc(\rho_D,\rho_D)&\leq4C_w\Cu^2\,\|D\|_\Hil^2,\label{eq:w-bound}\\
    \int_\Omega|\Gxc(\rho_D)|&\leq \Cxc\sum_{\pm}(\tr D)^{\frac{\ps-1-\beta_\pm}{\ps-1}}\left(\Cz\|D\|_\Hil\right)^{\frac{\ps\beta_\pm}{\ps-1}},\label{eq:Gxc-bound}
    \end{align}
    where $\Cxc$ is the constant in \ref{A:g} and $\Cu=\max\{1,\Cz\}$ as in \cref{lem:rhoA}. In particular, $\EE$ is well defined and finite on $\Hil_+$.
    \item\label{it:coercive} (Coercivity.) For every $N>0$ there is a constant $C_\EE(N)$, nondecreasing in $N$, such that for all $D\in\Hil_+$ with $\tr D\leq N$,
    \begin{equation}\label{eq:E-coercive}
    \EE(D)\geq\tfrac12\tr(\Hz D)-C_\EE(N),\qquad\text{hence}\qquad\|D\|_\Hil\leq N+2\left(\EE(D)+C_\EE(N)\right).
    \end{equation}
    \item\label{it:continuous} (Lipschitz continuity on bounded sets.) For every $M>0$ there is $C(M)$ such that for every $D_1,D_2\in\Hil_+$,
    \[
    \text{if}\qquad\|D_1\|_\Hil,\|D_2\|_\Hil\leq M\qquad\text{then}\qquad|\EE(D_1)-\EE(D_2)|\leq C(M)\|D_1-D_2\|_{\Hil}.
    \]
    \item\label{it:wlsc} (Lower semicontinuity.) Assume moreover \ref{H:cpt}. Then $\EE$ is sequentially weak-$\star$ lower semicontinuous on $\Hil_+$: if $D_n,D\in\Hil_+$ and $D_n\wsto D$ in $\Hil$, then $\EE(D)\leq\liminf_n\EE(D_n)$.
\end{enumerate}
\end{proposition}

\begin{proof}
Throughout, for $D\in\Hil_+$ we write $\rho=\rho_D$ and use a spectral decomposition $D=\sum_{j\geq1}\nu_jP_{\psi_j}$ as in \eqref{eq:spectral-dec}; recall that $\rho=\sum_{j\geq1}\nu_j|\psi_j|^2$ by \cref{lem:density} and $\psi_j\in\fdz$ whenever $\nu_j>0$ by \cref{cor:states-energy}\ref{it:H-to-state}. Moreover, \cref{eq:rhoD} and \cref{cor:states-energy}\ref{it:state-to-H} give:
\[
\|\rho\|_1=\tr D=\sum_{j\geq1}\nu_j,\qquad\|\rho\|_{\ps}\leq \Cz\|D\|_\Hil,\qquad\tr(\Hz D)=\sum_{j\geq1}\nu_j\,\qz(\psi_j) .
\]

\emph{Proof of \cref{it:finite}.} For $f\in L^{\ps'}(\Omega)$ and $\phi\in\fdz$, H\"older's inequality and the Sobolev inequality \eqref{eq:H-sobolev} give
\[
\int_\Omega|f||\phi|^2\leq\|f\|_{\ps'}\,\|\phi\|_{2\ps}^2\leq \Cz\|f\|_{\ps'}\left(\qz(\phi)+\|\phi\|_2^2\right) .
\]
For $L>0$ split $v_1=v_1\mathbf 1_{\{|v_1|>L\}}+v_1\mathbf 1_{\{|v_1|\leq L\}}$, apply the latter estimate to the first summand, and bound the second summand and $v_2$ in $L^\infty$:
\[
\int_\Omega|v||\phi|^2\leq \Cz\left\|v_1\mathbf 1_{\{|v_1|>L\}}\right\|_{\ps'}\left(\qz(\phi)+\|\phi\|_2^2\right)+\left(L+\|v_2\|_\infty\right)\|\phi\|_2^2 .
\]
By dominated convergence, the $L^{\ps'}$ norm of $v_1\mathbf 1_{\{|v_1|>L\}}$ tends to zero as $L\to\infty$. Choosing $L=L_\e$ such that $\Cz\|v_1\mathbf 1_{\{|v_1|>L_\e\}}\|_{\ps'}\leq\e$ gives \eqref{eq:v-form-bound} with $C_\e=\e+L_\e+\|v_2\|_\infty$; (note that $C_\e$ depends on the distribution of the values of $v_1$, not only on $\|v_1\|_{\ps'}$). Applying \eqref{eq:v-form-bound} to each $\psi_j$ such that $\nu_j>0$, multiplying by $\nu_j$, summing, and using Tonelli's theorem, we obtain \eqref{eq:v-state}.

By \eqref{eq:rhoD}, $\|\rho\|_1=\tr D\leq\|D\|_\Hil$ and $\|\rho\|_r\leq\Cu\|D\|_\Hil$, since $r<\ps$; hence $\|\rho\|_{L^1\cap L^r}\leq2\Cu\|D\|_\Hil$. Therefore, by \eqref{eq:w-holder} and \ref{A:w},
\[
0\leq\Dc(\rho,\rho)\leq C_w\|\rho\|_{L^1\cap L^r}^2\leq4C_w \Cu^2\|D\|_\Hil^2 ,
\]
which is \eqref{eq:w-bound}.

Since $\gxc$ is continuous, $\Gxc(\rho)=\int_0^\rho\gxc(s)\dd s$ is of class $C^1$ on $[0,\infty)$, and integrating the inequality in \ref{A:g},
\begin{equation}\label{eq:Gxc-pointwise}
|\Gxc(\rho)|\leq\int_0^\rho|\gxc(s)|\dd s\leq \Cxc\left(\rho^{\beta_-+1}+\rho^{\beta_++1}\right)\qquad(\rho\geq0).
\end{equation}

Since $\beta_\pm+1\in(1,\ps]$, \eqref{eq:Gxc-pointwise}, \eqref{eq:H-interp} with $q=\beta_\pm+1$, and \eqref{eq:normH+} give \eqref{eq:Gxc-bound}.

\emph{Proof of \cref{it:coercive}.} In the focusing case we have the following bound for $0<\beta<1-\frac1{\ps}$ and $a\geq0$, with $\theta_\beta:=\frac{\beta\ps}{\ps-1}\in(0,1)$:
\begin{equation}\label{eq:xc-absorb}
a\int_\Omega\rho^{\beta+1}\leq\frac18\tr(\Hz D)+\frac18\tr D+\frac14K_\beta(4a)^{\frac{1}{1-\theta_\beta}}(\tr D)^{1+\frac{\beta}{1-\theta_\beta}},
\end{equation}
where $K_\beta$ is as in \eqref{eq:Kbeta}. To prove this bound, for each $j$ with $\nu_j>0$, one applies \eqref{eq:tail-interp} to $\int_\Omega\rho^\beta|\psi_j|^2$ with $\Omega'=\Omega$, $u=\psi_j$ and $c=4a$, which after dividing by $4$ gives:
\[
a\int_\Omega\rho^\beta|\psi_j|^2\leq\frac18\left(\qz(\psi_j)+1\right)+\frac14K_\beta(4a)^{\frac{1}{1-\theta_\beta}} \|\rho\|_1^{\frac{\beta}{1-\theta_\beta}}.
\]
Finally, multiplying by $\nu_j$, summing over $j$ and applying Tonelli's theorem gives \eqref{eq:xc-absorb}.

On the other hand, for the focusing case, \eqref{eq:Gxc-pointwise} gives $\Gxc(\rho)\geq-\Cxc\left(\rho^{\beta_-+1}+\rho^{\beta_++1}\right)$, and \eqref{eq:xc-absorb} with $a=\Cxc$ and $\beta=\beta_\pm<1-\frac1{\ps}$ yields
\[
\int_\Omega\Gxc(\rho)\geq-\frac14\tr(\Hz D)-M_{\rm xc}(\tr D),\qquad M_{\rm xc}(N):=\sum_\pm\left(\frac N8+\frac14K_{\beta_\pm}(4\Cxc)^{\frac{1}{1-\theta_{\beta_\pm}}}N^{1+\frac{\beta_\pm}{1-\theta_{\beta_\pm}}}\right) .
\]

Now we can bound the four terms of $\EE(D)$ from below. Let $D\in\Hil_+$ with $\tr D\leq N$.
\begin{itemize}
    \item \emph{External potential.} By \eqref{eq:v-state} with $\e=\frac14$,
        \[
        \int_\Omega v\rho\geq-\int_\Omega|v|\rho\geq-\frac14\tr(\Hz D)-C_{1/4}\tr D .
        \]
    \item \emph{Hartree term.} $\EH(\rho)=\frac12\Dc(\rho,\rho)\geq0$, by assumption \ref{A:w}.
    \item \emph{Exchange-correlation term.} In the focusing case we have just shown that
        \[
        \int_\Omega\Gxc(\rho)\geq-\frac14\tr(\Hz D)-M_{\rm xc}(\tr D).
        \]
        In the defocusing case $\int_\Omega\Gxc(\rho)\geq0$, so the same bound holds trivially with $M_{\rm xc}=0$.
\end{itemize}
Adding these bounds to the kinetic term, we obtain, in both cases,
\begin{align*}
  \EE(D)&\geq\tr(\Hz D)-\tfrac14\tr(\Hz D)-C_{1/4}\tr D-\tfrac14\tr(\Hz D)-M_{\rm xc}(\tr D)\\
  &=\tfrac12\tr(\Hz D)-C_{1/4}\tr D-M_{\rm xc}(\tr D).
\end{align*}
Now $C_{1/4}\geq0$, and $M_{\rm xc}$ is nondecreasing on $[0,\infty)$, since the exponents of $N$ in the definition are positive. Hence $\tr D\leq N$ gives
\[
C_{1/4}\tr D+M_{\rm xc}(\tr D)\leq C_{1/4}N+M_{\rm xc}(N)=:C_\EE(N),
\]
which proves the first inequality in \eqref{eq:E-coercive}; clearly $C_\EE$ is nondecreasing in $N$. For the second inequality in \eqref{eq:E-coercive}, the first inequality gives $\tr(\Hz D)\leq2\left(\EE(D)+C_\EE(N)\right)$, therefore \eqref{eq:normH+} gives
\[
\|D\|_\Hil=\tr D+\tr(\Hz D)\leq N+2\left(\EE(D)+C_\EE(N)\right).
\]
Finally, we remark that $C_\EE(N)$ depends only on $N$, on $v$ (through $C_{1/4}$), and on $\Cxc$, $\beta_\pm$, $\ps$ and $\Cz$ (through $K_{\beta_\pm}$).

\emph{Proof of \cref{it:continuous}.} Let $D_1=RT_1R$ and $D_2=RT_2R$, set $A:=D_1-D_2\in\Hil$, $\rho_1=\rho_{D_1}$ and $\rho_2=\rho_{D_2}$. Then $A=R(T_1-T_2)R$, so $\|A\|_\Hil=\|T_1-T_2\|_{\sS_1}$. By linearity of the density (\cref{lem:density}), $\rho_1-\rho_2=\rho_A$, and by \eqref{eq:rhoA},
\[
\|\rho_1-\rho_2\|_{\ps}=\|\rho_A\|_{\ps}\leq \Cz\|A\|_\Hil\qquad\text{and}\qquad\|\rho_1-\rho_2\|_q=\|\rho_A\|_{q}\leq\Cu\|A\|_\Hil\quad\text{for every }q\in[1,\ps].
\]
We bound the four terms of the energy separately.
\begin{itemize}
\item \emph{Kinetic term.} By \cref{def:trH0}, $A\mapsto\tr(\Hz A)$ is linear on $\Hil$ and $|\tr(\Hz A)|\leq\|A\|_\Hil$. Hence
    \[
    |\tr(\Hz D_1)-\tr(\Hz D_2)|=|\tr(\Hz A)|\leq\|A\|_\Hil.
    \]
\item \emph{Potential term.} By H\"older's inequality and the bounds above,
    \[
    \big|\Eext(\rho_1)-\Eext(\rho_2)\big|=\Big|\int_\Omega v\rho_A\Big|\leq\|v_1\|_{\ps'}\|\rho_A\|_{\ps}+\|v_2\|_\infty\|\rho_A\|_1\leq\big(\Cz\|v_1\|_{\ps'}+\|v_2\|_\infty\big)\|A\|_\Hil .
    \]
\item \emph{Hartree term.} By \ref{A:w}, $w$ is real-valued and even, hence $\Dc(f,g)=\Dc(g,f)$ for real-valued $f,g\in L^1\cap L^r$. Expanding by bilinearity we find
    \[
    \Dc(\rho_1,\rho_1)-\Dc(\rho_2,\rho_2)=\Dc(\rho_1-\rho_2,\rho_1+\rho_2)=\Dc(\rho_A,\sigma),\qquad\sigma:=\rho_1+\rho_2.
    \]
    Again, linearity of the density gives $\sigma=\rho_{D_1+D_2}$, where $D_1+D_2\in\Hil_+$ and $\|D_1+D_2\|_\Hil\leq\|D_1\|_\Hil+\|D_2\|_\Hil\leq2M$. By \eqref{eq:rhoA}, $\|\rho_A\|_{L^1\cap L^r}\leq2\Cu\|A\|_\Hil$ and $\|\sigma\|_{L^1\cap L^r}\leq4\Cu M$, so \eqref{eq:w-holder} gives
    \[
    \big|\EH(\rho_1)-\EH(\rho_2)\big|=\tfrac12\big|\Dc(\rho_A,\sigma)\big|\leq4C_w\Cu^2M\,\|A\|_\Hil .
    \]
\item \emph{Exchange-correlation term.} By \ref{A:g}, $\Gxc\in C^1([0,\infty))$ with $\Gxc'=\gxc$. Fix $x\in\Omega$. By the mean value theorem there is $\xi$ between $\rho_1(x)$ and $\rho_2(x)$, so that $0\leq\xi\leq\max\{\rho_1(x),\rho_2(x)\}\leq\sigma(x)$, with
    \[
    \Gxc(\rho_1(x))-\Gxc(\rho_2(x))=\gxc(\xi)\big(\rho_1(x)-\rho_2(x)\big).
    \]
    By \ref{A:g} and the monotonicity of $s\mapsto s^{\beta_\pm}$, we have $|\gxc(\xi)|\leq \Cxc(\xi^{\beta_-}+\xi^{\beta_+})\leq \Cxc(\sigma(x)^{\beta_-}+\sigma(x)^{\beta_+})$, obtaining the pointwise bound
    \[
    \big|\Gxc(\rho_1)-\Gxc(\rho_2)\big|\leq \Cxc\sum_\pm\sigma^{\beta_\pm}|\rho_A|\qquad\text{on }\Omega ,
    \]
    Both $\int_\Omega\Gxc(\rho_1)$ and $\int_\Omega\Gxc(\rho_2)$ are defined and finite by \cref{it:finite}. Integrating over $\Omega$ and applying Hölder's inequality with exponents $\frac{\ps}{\beta_\pm}$ and $\frac{\ps}{\ps-\beta_\pm}$, we get
    \[
    \big|\Exc(\rho_1)-\Exc(\rho_2)\big|\leq \Cxc\sum_\pm\int_\Omega\sigma^{\beta_\pm}|\rho_A|\leq \Cxc\sum_\pm\|\sigma\|_{\ps}^{\beta_\pm}\|\rho_A\|_{\frac{\ps}{\ps-\beta_\pm}} .
    \]
    Since $\beta_\pm\in(0,\ps-1]$, we have $\frac{\ps}{\ps-\beta_\pm}\in(1,\ps]$, so $\|\rho_A\|_{\frac{\ps}{\ps-\beta_\pm}}\leq\Cu\|A\|_\Hil$ by \eqref{eq:rhoA}. Moreover, $\|\sigma\|_{\ps}=\|\rho_{D_1+D_2}\|_{\ps}\leq \Cz\|D_1+D_2\|_\Hil\leq2\Cz M$, again by \eqref{eq:rhoA}. Therefore
    \[
    \big|\Exc(\rho_1)-\Exc(\rho_2)\big|\leq \Cxc\Cu\sum_\pm(2\Cz M)^{\beta_\pm}\|A\|_\Hil .
    \]
\end{itemize}
Adding the four bounds, \cref{it:continuous} holds with
\[
C(M):=1+\Cz\|v_1\|_{\ps'}+\|v_2\|_\infty+4C_w\Cu^2M+\Cxc\Cu\sum_\pm(2\Cz M)^{\beta_\pm}.
\]
The constant $C(M)$ is nondecreasing in $M$, and depends only on $M$, on $\Cz$, on the norms $\|v_1\|_{\ps'}$, $\|v_2\|_\infty$ of the splitting in \ref{A:v}, on $C_w$ in \ref{A:w} and on $\Cxc$ and $\beta_\pm$ in \ref{A:g}. Unlike $C_\e$ in \cref{it:finite}, it depends on $v_1$ only through its $L^{\ps'}$ norm.

\emph{Proof of \cref{it:wlsc}.} Let $D_n,D\in\Hil_+$ with $D_n\wsto D$ in $\Hil$, we write $D_n=RT_nR$, $D=RTR$ as usual, and $\rho_n=\rho_{D_n}$, $\rho=\rho_D$ for convenience. Let $M:=\sup_n\|D_n\|_\Hil$, which is finite by \cref{lem:Hil-wstar}\ref{it:Hil-wstar-char}. Passing to a subsequence, we may assume that $\EE(D_n)$ converges to $\liminf_n\EE(D_n)$.

By the weak-$\star$ lower semicontinuity of the norm (\cref{it:S1-dual} in \cref{ssec:trace_class_ops}), $\|D\|_\Hil=\|T\|_{\sS_1}\leq\liminf_n\|T_n\|_{\sS_1}\leq M$, whereas by \cref{lem:rellich}, $\rho_n\to\rho$ in $L^1(\Omega)$. Passing to a further subsequence (which we still denote $\rho_n$) we have that $\rho_n\to\rho$ almost everywhere.

Moreover, by \eqref{eq:rhoA}, $\|\rho_n\|_{\ps},\|\rho\|_{\ps}\leq\Cz M$. For $1<q<\ps$, taking $\theta\in(0,1)$ such that $\frac1q=1-\theta+\frac\theta{\ps}$ and interpolating with Hölder's inequality, we find
\[
\|\rho_n-\rho\|_q\leq\|\rho_n-\rho\|_1^{1-\theta}\,\|\rho_n-\rho\|_{\ps}^{\theta}\leq(2\Cz M)^\theta\,\|\rho_n-\rho\|_1^{1-\theta}\longrightarrow0 .
\]

All in all:
\begin{equation}\label{eq:rho-loc}
\rho_n\to\rho\quad\text{a.e.}\quad\text{and in}\quad L^q(\Omega)\quad\text{for all }1\leq q<\ps.
\end{equation}
Now we can consider each of the four summands of the energy.
\begin{itemize}
\item \emph{Kinetic term.} By \cref{lem:Hil-wstar}\ref{it:Hil-to-S1-kinetic}, $ST_nS\wsto STS$ in $\sS_1$, and these operators are nonnegative, so that their trace norm is their trace. By \eqref{eq:trH0-linear} and the weak-$\star$ lower semicontinuity of the norm (\cref{it:S1-dual} in \cref{ssec:trace_class_ops}),
    \[
    \tr(\Hz D)=\|STS\|_{\sS_1}\leq\liminf_n\|ST_nS\|_{\sS_1}=\liminf_n\tr(\Hz D_n).
    \]
  \item \emph{Potential term.} For $L>0$, write $v=v_1\mathbf 1_{\{|v_1|>L\}}+\left(v_1\mathbf 1_{\{|v_1|\leq L\}}+v_2\right)$. The second function is bounded by $L+\|v_2\|_\infty$, so its integral against $\rho_n-\rho$ tends to zero by \eqref{eq:rho-loc} with $q=1$. Instead, for the first function we have
      \[
        \Big|\int_\Omega v_1\mathbf 1_{\{|v_1|>L\}}(\rho_n-\rho)\Big|\leq\big\|v_1\mathbf 1_{\{|v_1|>L\}}\big\|_{\ps'}\left(\|\rho_n\|_{\ps}+\|\rho\|_{\ps}\right)\leq2\Cz M\big\|v_1\mathbf 1_{\{|v_1|>L\}}\big\|_{\ps'}.
      \]
      By dominated convergence the right hand side goes to zero as $L\to\infty$, uniformly in $n$. Hence $\int_\Omega v\rho_n\to\int_\Omega v\rho$.
  \item \emph{Hartree term.} As in the proof of \cref{it:continuous}, $\Dc(\rho_n,\rho_n)-\Dc(\rho,\rho)=\Dc(\rho_n-\rho,\rho_n+\rho)$, and by \eqref{eq:w-holder} and \eqref{eq:rhoA},
    \[
    \big|\Dc(\rho_n-\rho,\rho_n+\rho)\big|\leq C_w\|\rho_n-\rho\|_{L^1\cap L^r}\|\rho_n+\rho\|_{L^1\cap L^r}\leq4C_w\Cu M\,\|\rho_n-\rho\|_{L^1\cap L^r}.
    \]
    Since $r<\ps$, the right hand side goes to $0$ by \eqref{eq:rho-loc}, therefore $\Dc(\rho_n,\rho_n)\to\Dc(\rho,\rho)$.
    \item \emph{Exchange-correlation term.} In the defocusing case $\Gxc\geq0$, hence \eqref{eq:rho-loc}, continuity of $\Gxc$ and Fatou's lemma give $\int\Gxc(\rho)\leq\liminf_n\int\Gxc(\rho_n)$.

    If $\beta_+<\ps-1$, which applies in particular for the focusing case, we have that $\int\Gxc(\rho_n)\to\int\Gxc(\rho)$ by the generalized dominated convergence theorem.

    To see this, let $G_n:=\Cxc\big(\rho_n^{\beta_-+1}+\rho_n^{\beta_++1}\big)$ and $G:=\Cxc\big(\rho^{\beta_-+1}+\rho^{\beta_++1}\big)$. Then $G_n\to G$ a.e. by \eqref{eq:rho-loc} and continuity of $G$. Moreover, $\beta_\pm+1\in(1,\ps)$, so \eqref{eq:rho-loc} gives $\rho_n\to\rho$ in $L^{\beta_\pm+1}(\Omega)$, and therefore $\int_\Omega\rho_n^{\beta_\pm+1}\to\int_\Omega\rho^{\beta_\pm+1}$, which implies $\int_\Omega G_n\to\int_\Omega G<\infty$. By \eqref{eq:Gxc-pointwise}, the functions $\Gxc(\rho_n)$ are dominated by $G_n$, and $\Gxc(\rho_n)\to\Gxc(\rho)$ a.e. by \eqref{eq:rho-loc} and continuity of $\Gxc$. Therefore, the claim follows.
\end{itemize}
Adding up the four terms gives $\EE(D)\leq\liminf_n\EE(D_n)$.
\end{proof}

\begin{remark}\label{rem:energy_more}
The proof of \cref{it:wlsc} gives more than lower semicontinuity. Assume, in addition to the hypotheses of \cref{lem:energy-basic}, \ref{H:cpt} and $\beta_+<\ps-1$, and let $D_n,D\in\Hil_+$ with $D_n\wsto D$ in $\Hil$. By \cref{lem:rellich} and the interpolation leading to \eqref{eq:rho-loc}, $\rho_n\to\rho$ in $L^q(\Omega)$ for every $1\leq q<\ps$ along the whole sequence, so the arguments above give
\[
\Eext(\rho_n)\to\Eext(\rho),\qquad\EH(\rho_n)\to\EH(\rho).
\]
For the exchange-correlation term, every subsequence of $(\rho_n)_{n\geq1}$ has a further subsequence converging almost everywhere, along which $\Exc(\rho_n)\to\Exc(\rho)$ by the dominated convergence argument above. Since the limit does not depend on the subsequence, $\Exc(\rho_n)\to\Exc(\rho)$ along the whole sequence. Hence $\Eext$, $\EH$ and $\Exc$ are weakly-$\star$ sequentially continuous on $\Hil_+$, whereas the kinetic energy is in general only weakly-$\star$ sequentially lower semicontinuous.
\end{remark}

\section{Problems and results}\label{sec:results}

In this section we state the variational problems and the main results. Throughout, $\gamma\in\ell^1_+$ is an occupation sequence with $N=\sum_{j\geq1}\gamma_j$; \ref{H:sob} and \ref{A:v}, \ref{A:w}, \ref{A:g} are always assumed. The further assumptions on $\Hz$ are stated in the relevant result if needed.

\begin{definition}[Variational problems, ground states]\label{def:problems}
The \emph{ground-state problem with prescribed occupations} and its \emph{convex relaxation} are respectively
\begin{equation}\label{eq:I-Ihull}
I(\gamma):=\inf_{D\in\orb_\gamma}\EE(D),\qquad
\Ihulleq(\gamma):=\inf_{D\in\hull^=_\gamma}\EE(D).
\end{equation}
We call \emph{ground state} for $\gamma$ a minimizer of $I(\gamma)$,  and \emph{hull minimizer} a minimizer of $\Ihulleq(\gamma)$.
\end{definition}

We make two simple observations.
\begin{itemize}
  \item Since $\orb_\gamma\subset\hull^=_\gamma$, we have $\Ihulleq(\gamma)\leq I(\gamma)$.
  \item By \cref{cor:states-energy} and the discussion at the end of \cref{ssec:energy}, a ground state is the same as a state $\Phi$ with occupation sequence $\gamma$ and that minimizes $\EE(\Phi)$.
\end{itemize}

\subsection{The mean-field operator and the Euler-Lagrange equations}\label{ssec:results-mfo}

\begin{definition}[Mean-field operator]\label{def:hrho}
For the density $\rho=\rho_D$ of $D\in\Hil_+$, the \emph{mean-field potential} is
\[
V_\rho:=v+w*\rho+\gxc(\rho).
\]
The \emph{mean-field operator}, which we denote formally
\begin{equation}\label{eq:hrho}
\hrho:=\Hz+V_\rho=\Hz+v+w*\rho+\gxc(\rho),
\end{equation}
is the unique self-adjoint operator on $L^2(\Omega)$ with form domain $\fdz$ and associated quadratic form
\[
q_\rho(f)=\qz(f)+\int_\Omega V_\rho|f|^2.
\]
We write $\lambda_1(\hrho)\leq\lambda_2(\hrho)\leq\dots$ for the min-max values (see \eqref{eq:minmax-values}) of $\hrho$.
\end{definition}

The construction of the form $q_\rho(f)$ as well as the basic properties of $\hrho$ are given by \cref{lem:hrho}.

In order to apply the linearized energy to operators such as $|f\rangle\langle g|$ (see \eqref{eq:polarization-op}), we will consider the complex span $\Hil_\C:=\{A_1+iA_2:\ A_1,A_2\in\Hil\}$. The decomposition $A=A_1+iA_2$ is unique, since $A_1=\frac12(A+A^*)$ and $A_2=\frac1{2i}(A-A^*)$.

\begin{proposition}[The mean-field operator]\label{lem:hrho}
Assume \ref{H:sob} and \ref{A:v}, \ref{A:w}, \ref{A:g}. Let $D\in\Hil_+$ and $\rho=\rho_D$.
\begin{enumerate}[(i)]
\item\label{it:hrho-pot} $V_\rho$ is real valued, belongs to $L^1_{\rm loc}(\Omega)$, and for every $\e>0$ there exists $C_\e$, depending only on $\e$, $\Cz$, $\ps$, $v$, $w$, $\gxc$ and $\rho$, such that
    \begin{equation}\label{eq:Vrho-form-bound}
        \int_\Omega|V_\rho||f|^2\leq\e\,\qz(f)+C_\e\|f\|_2^2\qquad\text{for all }f\in\fdz.
    \end{equation}
\item\label{it:qrho} The Hermitian sesquilinear form
        \[
            q_\rho(f,g):=\qz(f,g)+\int_\Omega V_\rho\,\bar fg\qquad(f,g\in\fdz)
        \]
    is well defined, and there exists a constant $\Cr>0$ such that
    \begin{equation}\label{eq:hrho-two-sided}
        \tfrac12\qz(f)-\Cr\|f\|_2^2\leq q_\rho(f,f)\leq2\qz(f)+\Cr\|f\|_2^2\qquad\text{for all }f\in\fdz.
    \end{equation}
\item\label{it:hrho-op} The form $q_\rho$ is closed and bounded below on $\fdz$, and $\hrho$ is the unique self-adjoint operator associated with it (\cref{lem:A_forms}). Thus $\fdom(\hrho)=\fdz$, $q_{\hrho}=q_\rho$,
    \begin{equation}\label{eq:hrho-domain}
    \dom(\hrho)=\big\{f\in\fdz:\ \exists\,u_f\in L^2(\Omega)\text{ such that }q_\rho(g,f)=\langle g,u_f\rangle\text{ for every }g\in\fdz\big\}
    \end{equation}
    and $\hrho f=u_f$ for $f\in\dom(\hrho)$. In particular, $q_\rho(g,f)=\langle g,\hrho f\rangle$ for all $g\in\fdz$ and $f\in\dom(\hrho)$. Moreover, the min-max values of $\hrho$ satisfy
    \begin{equation}\label{eq:hrho-eigen-bounds}
        \tfrac12\lambda_k(\Hz)-\Cr\leq\lambda_k(\hrho)\leq2\lambda_k(\Hz)+\Cr\qquad(k\geq1).
    \end{equation}
\item\label{it:hrho-bounded} If moreover \ref{H:cpt} holds, $\hrho$ has compact resolvent. Its min-max values $\lambda_k(\hrho)$ are its eigenvalues, counted with multiplicity, and there is an orthonormal basis of $L^2(\Omega)$ of eigenvectors.
\item\label{it:hrho-trace} For $B\in\Hil$, the \emph{linearized energy}
    \begin{equation}\label{eq:tr-hrho}
        \tr(\hrho B):=\tr(\Hz B)+\int_\Omega V_\rho\,\rho_B
    \end{equation}
    (with $\tr(\Hz B)$ as in \cref{def:trH0}) is well defined, and $B\mapsto\tr(\hrho B)$ is a continuous linear functional on $\Hil$.

    If $B=\sum_{i\geq1}\tau_iP_{f_i}$ with $\tau_i\in\R$, $f_i\in\fdz$ and $\sum_{i\geq1}|\tau_i|\|f_i\|_{\fdz}^2<\infty$, then $B\in\Hil$ and
    \begin{equation}\label{eq:tr-hrho-dec}
        \tr(\hrho B)=\sum_{i\geq1}\tau_i\,q_\rho(f_i,f_i).
    \end{equation}
    Extending $\tr(\hrho\,\cdot\,)$ to $\Hil_\C$ by complex linearity, we have $|f\rangle\langle g|\in\Hil_\C$ and
    \begin{equation}\label{eq:tr-hrho-ketbra}
        \tr\left(\hrho\,|f\rangle\langle g|\right)=q_\rho(g,f)\qquad\text{for all }f,g\in\fdz.
    \end{equation}
\end{enumerate}
\end{proposition}

The proof of this proposition is given in \cref{sec:EL}.

\begin{definition}[Stationary Kohn-Sham equations]\label{def:sKS}
A state $\Phi=(\phi_j)_{j\geq1}$ with occupation sequence $\gamma$ \emph{solves the stationary Kohn-Sham equations} if there are real numbers $\kappa_j$, the \emph{orbital energies}, such that
\begin{equation*}\label{eq:sKS}\tag{sKS}
\hrho\phi_j=\kappa_j\phi_j\quad\text{for every }j\geq1\text{ with }\gamma_j>0,\qquad \rho=\rho_\Phi=\sum_{j\geq1}\gamma_j|\phi_j|^2 .
\end{equation*}
\end{definition}

Recall that the orbitals of a state are orthonormal. Only the orbitals with $\gamma_j>0$ enter \eqref{eq:sKS}. By \eqref{eq:hrho-domain}, applied with $u_{\phi_j}=\kappa_j\phi_j$, the eigenvalue equation in \eqref{eq:sKS} holds if and only if
\[
q_\rho(g,\phi_j)=\kappa_j\langle g,\phi_j\rangle\qquad\text{for all }g\in\fdz.
\]
in particular, \eqref{eq:sKS} is the usual weak formulation of the Kohn-Sham equations.

\begin{proposition}[Euler-Lagrange equations]\label{prop:EL}
Assume \ref{H:sob} and \ref{A:v}, \ref{A:w}, \ref{A:g}. Let $D\in\orb_\gamma$ be a minimizer of $I(\gamma)$, and $\rho=\rho_D$. Then
\begin{equation}\label{eq:commute}
q_\rho(Dg,f)=q_\rho(g,Df)\qquad\text{for all }f,g\in\fdz.
\end{equation}
Consequently, for every eigenvalue $\eta>0$ of $D$, the eigenspace $E_\eta:=\ker(D-\eta)$, which is finite-dimensional, is contained in $\dom(\hrho)$ and is invariant under $\hrho$. In particular, there is a state $\Phi=(\phi_j)_{j\geq1}$ with $D=D_\Phi$ which solves \eqref{eq:sKS}, and whose orbitals with equal occupations are labelled by nondecreasing orbital energies: $\kappa_j\leq\kappa_{j+1}$ whenever $\gamma_j=\gamma_{j+1}>0$.
\end{proposition}
Both sides of \eqref{eq:commute} are defined, since $D$ maps $L^2(\Omega)$ into $\fdz$. No compactness is needed: \cref{prop:EL} applies to any minimizer, whenever one exists. The proof is in \cref{ssec:EL}.

\subsection{Prescribed occupations}

\begin{theorem}[Existence of ground states]\label{thm:bounded}
Assume \ref{H:sob}, \ref{H:cpt} and \ref{A:v}, \ref{A:w}, \ref{A:g}, and let $\gamma\in\ell^1_+$. Then $\orb_\gamma\neq\emptyset$ if and only if
\begin{equation}\label{eq:weyl-assumption}
\sum_{j\geq1}\gamma_j\,\lambda_j(\Hz)<\infty.
\end{equation}
If \eqref{eq:weyl-assumption} holds, then:
\begin{enumerate}[(i)]
\item\label{it:bounded-orbit} $I(\gamma)$ is attained, every minimizing sequence for $I(\gamma)$ has a subsequence converging in $\Hil$ to a minimizer, and every minimizer is of the form $D_\Phi$ for some state $\Phi$ which solves \eqref{eq:sKS};
\item\label{it:bounded-hull} $\Ihulleq(\gamma)$ is attained, and every minimizing sequence for $\Ihulleq(\gamma)$ has a subsequence converging in $\Hil$ to a minimizer.
\end{enumerate}
\end{theorem}

The proof (\cref{sec:bounded}) uses the direct method of the calculus of variations, once the orbit is seen as a subset of $\Hil$ and the compactness in assumption \ref{H:cpt} is lifted to $\Hil_+$ via \cref{lem:rellich}.

Assumption \ref{H:cpt} enters also through the orthonormal basis of eigenvectors of $\Hz$, which provides a state with occupation sequence $\gamma$ when \eqref{eq:weyl-assumption} holds. The converse implication, namely that $\orb_\gamma\neq\emptyset$ implies \eqref{eq:weyl-assumption}, only uses Ky Fan's minimum principle (\cref{lem:A_kyfan-min}), and holds under \ref{H:sob} alone.

By \cref{prop:EL}, the Kohn-Sham equations are the Euler-Lagrange equations of the problem, and, as discussed after it, no compactness is needed for this.

\bigskip

The main content of this paper is in the structure of minimizers, rather than their existence. For this we need to assume more regularity in the exchange-correlation term. To this aim, we introduce the following assumption:
\begin{enumerate}[label=(A\arabic*),start=4]
\item\label{A:g1} $\gxc\in C^1((0,\infty))$, and, with $\beta_\pm$ as in \ref{A:g} and up to increasing the constant $\Cxc$ of \ref{A:g},
\[
s\,|\gxc'(s)|\leq\Cxc\left(s^{\beta_-}+s^{\beta_+}\right)\qquad\text{for all }s>0 .
\]
\end{enumerate}

It is worth noting that the power laws $\gxc(s)=cs^\beta$ of \cref{ex:powers} satisfy \ref{A:g1}, even though $\gxc'(s)=c\beta s^{\beta-1}$ is singular at $s=0$ when $\beta<1$.

\begin{definition}[Transition density and transition Hartree energy]\label{def:transition}
For $\phi,\psi\in\fdz$, the \emph{transition density} is the function $\bar\phi\psi$, and the \emph{transition Hartree energy} is the Coulomb form of \cref{ssec:energy} evaluated on the transition density:
\[
\XH(\phi,\psi):=\Dc\left(\bar\phi\psi,\bar\phi\psi\right)=\int_\Omega\int_\Omega\phi(x)\overline{\psi(x)}\,w(x-y)\,\overline{\phi(y)}\psi(y)\dd x\dd y .
\]
\end{definition}

A few comments are in order.
\begin{itemize}
  \item The transition Hartree energy is well defined because the integral converges absolutely: by \eqref{eq:w-bilinear} with $f=g=\bar\phi\psi$, and by H\"older's inequality,
  \[
  \int_\Omega\int_\Omega|\phi\psi|(x)\,|w(x-y)|\,|\phi\psi|(y)\dd x\dd y\leq C_w\big(\|\phi\|_2\|\psi\|_2+\|\phi\|_{2r}\|\psi\|_{2r}\big)^2<\infty ,
  \]
  where $\|\phi\|_{2r}$ and $\|\psi\|_{2r}$ are finite. Indeed, $\phi\in L^2\cap L^{2\ps}$ by \eqref{eq:H-sobolev}, and since $2\leq2r<2\ps$, interpolating with H\"older's inequality as in the proof of \cref{lem:hrho}\ref{it:hrho-pot} with $\frac1{2r}=\frac{1-\theta}2+\frac\theta{2\ps}$ gives $\|\phi\|_{2r}\leq\|\phi\|_2^{1-\theta}\|\phi\|_{2\ps}^{\theta}$. The same holds for $\psi$.
  \item $\XH(\phi,\psi)\geq0$, because $w$ is of positive type by \ref{A:w}.
  \item We can extend the Hartree energy to complex-valued functions by the same formula, to write $\EH(f)=\frac12\Dc(f,f)$. Hence, we have $\XH(\phi,\psi)=2\EH(\bar\phi\psi)$; in particular, $\XH(\phi,\phi)=2\EH(|\phi|^2)$ is twice the Hartree energy of the density of the single orbital $\phi$, that is, the so-called self-interaction of $\phi$.
\end{itemize}

\begin{definition}[Transition exchange-correlation energy]\label{def:transition-xc}
Assume \ref{A:g1}. Let $\rho\in L^1\cap L^{\ps}$ with $\rho\geq0$, and let $\phi,\psi\in\fdz$ be such that $|\phi|^2\leq c\rho$ almost everywhere, for some $c>0$. The \emph{transition exchange-correlation energy} of $\phi$ and $\psi$ at $\rho$ is
\[
\Xxc(\phi,\psi):=\int_{\{\rho>0\}}\gxc'(\rho)\,|\phi|^2|\psi|^2 .
\]
\end{definition}

We can make the following remarks.
\begin{itemize}
  \item The integral converges absolutely. Indeed, on $\{\rho>0\}$, the assumption $|\phi|^2\leq c\rho$ and \ref{A:g1} give
  \[
  |\gxc'(\rho)|\,|\phi|^2|\psi|^2\leq c\,\rho\,|\gxc'(\rho)|\,|\psi|^2\leq c\,\Cxc\sum_\pm\rho^{\beta_\pm}|\psi|^2 ,
  \]
  and $\rho^{\beta_\pm}|\psi|^2\in L^1$ by H\"older's inequality with $s_\pm:=\frac{\ps}{\ps-\beta_\pm}\in(1,\ps]$, we have
  \[
  \int_\Omega\rho^{\beta_\pm}|\psi|^2\leq\|\rho\|_{\ps}^{\beta_\pm}\,\big\||\psi|^2\big\|_{s_\pm}\leq\|\rho\|_{\ps}^{\beta_\pm}\,\big\||\psi|^2\big\|_{1}^{1-\theta_\pm}\big\||\psi|^2\big\|_{\ps}^{\theta_\pm}<\infty ,
  \]
  where $\theta_\pm\in(0,1]$ is defined by $\frac1{s_\pm}=1-\theta_\pm+\frac{\theta_\pm}{\ps}$, and the second inequality is the interpolation inequality, that is, H\"older's inequality applied to $|\psi|^{2(1-\theta_\pm)s_\pm}\cdot|\psi|^{2\theta_\pm s_\pm}$. The right-hand side is finite because $|\psi|^2\in L^1\cap L^{\ps}$ by \eqref{eq:H-sobolev}.
  \item The assumption $|\phi|^2\leq c\rho$ holds whenever $\phi$ is an occupied orbital of a state with density $\rho$ and occupation number $\gamma_j>0$, with $c=\gamma_j^{-1}$.
  \item Unlike $\XH$, $\Xxc(\phi,\psi)$ depends on $\rho$.
  \item Formally, $\XH$ and $\Xxc$ are the second derivatives of the Hartree and exchange-correlation energies in the direction of the transition density: for real-valued $f$, $\frac{\dd^2}{\dd t^2}\EH(\rho+tf)\big|_{t=0}=\Dc(f,f)$ and $\frac{\dd^2}{\dd t^2}\Exc(\rho+tf)\big|_{t=0}=\int_\Omega\gxc'(\rho)f^2$. This is made rigorous in \cref{lem:second-variation}, where both terms arise from the second variation of the energy.
\end{itemize}

\begin{theorem}[Aufbau estimate for the orbit]\label{thm:aufbau}
Assume \ref{H:sob} and \ref{A:v}, \ref{A:w}, \ref{A:g}, \ref{A:g1}. Let $D$ be a minimizer of $I(\gamma)$, let $\rho=\rho_D$, and let $\Phi=(\phi_j)_{j\geq1}$ be a state with $D=D_\Phi$ which solves \eqref{eq:sKS} and whose orbitals with equal occupations are labelled by nondecreasing orbital energies, that is, $\kappa_j\leq\kappa_{j+1}$ whenever $\gamma_j=\gamma_{j+1}>0$.  Then for every $j$ such that $\gamma_j>0$,
\begin{equation}\label{eq:aufbau-thm}
\kappa_j\leq\lambda_j(\hrho)+\delta_j,
\end{equation}
where
\begin{equation}\label{eq:delta-j}
\delta_j:=\gamma_j\max\left\{0,\ \sup_{\psi}\left[\,\XH(\phi_j,\psi)+\Xxc(\phi_j,\psi)\right]\right\}\in[0,+\infty],
\end{equation}
the supremum being over
\[
\psi\in\fdz\qquad\text{such that}\qquad\|\psi\|_2=1\text{ and }\psi\in\{\phi_1,\dots,\phi_{j-1}\}^\perp.
\]
\end{theorem}

In words: in a ground state, the $j$-th orbital energy $\kappa_j$ is at most the $j$-th min-max value of the mean-field operator, up to an error $\delta_j$ which is proportional to the occupation number $\gamma_j$ of that orbital and to its transition Hartree and exchange-correlation energies.

The proof (\cref{sec:aufbau}) is a second-variation argument on the orbit. Like \cref{prop:EL}, it uses no compactness, and applies to any minimizer.

\begin{theorem}[Aufbau principle for the relaxation]\label{thm:hull-bounded}
Assume \ref{H:sob}, \ref{H:cpt} and \ref{A:v}, \ref{A:w}, \ref{A:g}. Let $\gamma\in\ell^1_+$ satisfy \eqref{eq:weyl-assumption}, and let $\widetilde D$ be a hull minimizer. To simplify the notation, write $\tilde\rho:=\rho_{\widetilde D}$ and $\tilde h:=h_{\tilde\rho}$.
Let $\lambda_1(\tilde h)\leq\lambda_2(\tilde h)\leq\dots$ be the eigenvalues of $\tilde h$, counted with multiplicity as in \cref{lem:hrho}\ref{it:hrho-bounded}.

Let $\mu$ be an eigenvalue of $\tilde h$, let $\Pi_\mu$ be the orthogonal projection onto $\ker(\tilde h-\mu)$, and define $J_\mu:=\{j\geq1:\lambda_j(\tilde h)=\mu\}$. Then:
\begin{enumerate}[(i)]
  \item\label{it:hb-commute} $\widetilde D$ commutes with $\Pi_\mu$;
  \item\label{it:hb-trace}$\displaystyle \tr\left(\Pi_\mu\widetilde D\right)=\sum_{j\in J_\mu}\gamma_j$.
\end{enumerate}
Moreover, if $\gamma$ is constant on each $J_\mu$, for instance if all the eigenvalues of $\tilde h$ are simple, then $\widetilde D\in\orb_\gamma$ and $I(\gamma)=\Ihulleq(\gamma)$.
\end{theorem}

The proof is given in \cref{sec:hull-aufbau}. We can make some comments on the statement.
\begin{itemize}
  \item A minimizer $\widetilde D$ exists by \cref{thm:bounded}\ref{it:bounded-hull}, so the statement is not empty.
  \item Under \ref{H:cpt}, the min-max values $\lambda_j(\tilde h)$ are the eigenvalues of $\tilde h$, counted with multiplicity; hence the set $\{j:\lambda_j(\tilde h)=\mu\}$ has exactly $\dim\ker(\tilde h-\mu)$ elements, and the formula in \ref{it:hb-trace} assigns to each eigenspace as many occupation numbers as its dimension. Without \ref{H:cpt}, the $\lambda_j(\tilde h)$ are only min-max values, which need not be eigenvalues, and the statement loses its meaning.
\end{itemize}

\subsection{The Fermi-Dirac problem}\label{ssec:results-FD}

\begin{definition}[Entropy, free energy]\label{def:free-energy}
For $t\in[0,1]$, let $s(t):=-t\log t-(1-t)\log(1-t)$ if $t\in(0,1)$ and $s(t)=0$ if $t\in\{0,1\}$. Define
\[
\fFD(t):=(1+e^t)^{-1},\qquad (t\in\R).
\]
For fixed $N>0$, the \emph{admissible set} is
\[
\Adm:=\left\{D\in\Hil_+:\ D\leq1,\ \tr D=N\right\}.
\]
The \emph{entropy} of $D\in\Hil_+$ with $D\leq1$ is defined as
\[
\Ent(D):=\sum_{k\geq1}s(\nu_k(D))\in[0,+\infty].
\]
For a \emph{temperature} $T>0$ the \emph{free energy} is
\[
\FT(D):=\EE(D)-T\,\Ent(D)\in[-\infty,+\infty).
\]
We set
\[
F_T(N):=\inf_{D\in\Adm}\FT(D).
\]
\end{definition}

We note that the admissible set $\Adm$ is an equal-trace hull. To see this, define
\begin{equation*}
  \gamma^N:=(\gamma_j)_{j\geq1},\qquad\text{where}\qquad\gamma_j=\begin{cases}
              1, & \mbox{if } j\leq\lfloor N\rfloor,\\
              N-\lfloor N\rfloor, & \mbox{if } j=\lfloor N\rfloor+1, \\
              0, & \mbox{otherwise},
            \end{cases}
\end{equation*}
Since $\sum_{i\leq k}\gamma^N_i=\min\{k,N\}$ for every $k\geq1$, for $\nu\in\ell^1_+$ with $\sum_{k\geq1}\nu_k=N$ the condition $\nu\maj\gamma^N$ reads $\sum_{i\leq k}\nu_i\leq\min\{k,N\}$ for all $k$. This holds if and only if $\nu_1\leq1$: the case $k=1$ gives $\nu_1\leq1$, and conversely, if $\nu_1\leq1$, then $\sum_{i\leq k}\nu_i\leq k\nu_1\leq k$ since $\nu$ is nonincreasing, and $\sum_{i\leq k}\nu_i\leq N$. Since $\nu_1(D)=\|D\|$ for $D\in\Hil_+$, the condition $D\leq1$ is equivalent to $\nu_1(D)\leq1$, and therefore $\Adm=\hull^=_{\gamma^N}$. 

As a consequence, by \cref{lem:hull-basic}\ref{it:hull-equal-convec}, $\Adm$ is convex.

\begin{theorem}[Fermi-Dirac states]\label{thm:FD}
Assume \ref{H:sob}, \ref{H:heat} and \ref{A:v}, \ref{A:w}, \ref{A:g}, and let $N>0$ and $T>0$.
\begin{enumerate}[(i)]
\item\label{it:FD-exist} \emph{(Existence.)} $\Ent$ is finite on $\Adm$, $F_T(N)$ is finite and attained, and every minimizing sequence for $F_T(N)$ has a subsequence converging in $\Hil$ to a minimizer of $F_T(N)$.
\item\label{it:FD-EL} \emph{(Fermi-Dirac equation.)} Let $D$ be a minimizer of $F_T(N)$ and $\rho=\rho_D$. There is a unique $\mu_F\in\R$, the \emph{Fermi level}, such that
\begin{equation}\label{eq:FD}
D=\fFD\left(\frac{\hrho-\mu_F}{T}\right).
\end{equation}
Equivalently, if $(\chi_k)_{k\geq1}$ is an orthonormal basis of eigenvectors of $\hrho$ with $\hrho\chi_k=\lambda_k(\hrho)\chi_k$, then
\[
D=\sum_{k\geq1}\fFD\left(\frac{\lambda_k(\hrho)-\mu_F}{T}\right)P_{\chi_k},\qquad\rho=\sum_{k\geq1}\fFD\left(\frac{\lambda_k(\hrho)-\mu_F}{T}\right)|\chi_k|^2 .
\]
In particular $0<D<1$: $D$ has infinite rank, and neither $0$ nor $1$ is an eigenvalue of $D$.
\item\label{it:FD-ground} \emph{(Fermi-Dirac states are ground states.)} Let $D$ be as in \ref{it:FD-EL}, and $\gamma^T:=\spec D$. Then $\gamma^T$ satisfies \eqref{eq:weyl-assumption}, $D$ is a ground state for $\gamma^T$, and the eigenvectors $\chi_k$ solve \eqref{eq:sKS} with $\kappa_k=\lambda_k(\hrho)$.
\item\label{it:FD-unique} \emph{(Uniqueness.)} If $\Gxc$ is convex on $[0,\infty)$ and $w$ is of strictly positive type, that is, $\Dc(f,f)>0$ for every real-valued $f\in L^1\cap L^r$ with $f\neq0$, then $F_T(N)$ has a unique minimizer.
\item\label{it:FD-zero} \emph{(Zero temperature.)} $F_T(N)\to\Ihulleq(\gamma^N)$ as $T\to0$. If $T_n\to0$ and $D_n$ is a minimizer of $F_{T_n}(N)$, then a subsequence of $(D_n)_{n\geq1}$ converges in $\Hil$ to a minimizer of $\Ihulleq(\gamma^N)$, to which \cref{thm:hull-bounded} applies with $\gamma=\gamma^N$.
\end{enumerate}
\end{theorem}

The proof is in \cref{sec:fermi-dirac}. We conclude with some comments and a remark.
\begin{itemize}
  \item Item \ref{it:FD-ground} connects the Fermi-Dirac problem with the previous results: a Fermi-Dirac state is a ground state for its own occupation numbers, and for these the Aufbau principle holds exactly, that is, \eqref{eq:aufbau-thm} holds with $\delta_j=0$.
  \item In the physics literature the Fermi level is usually denoted by $\mu$. We write $\mu_F$ to avoid a clash with the eigenvalues $\mu$ of the mean-field operator in \cref{thm:hull-bounded}, and with the eigenvalues $\mu_k$ of $\Hz$ used in \cref{sec:fermi-dirac}.
    \item Item \ref{it:FD-zero} identifies the zero-temperature limit with the hull problem for $\gamma^N$. By \cref{thm:hull-bounded}, and more precisely by \cref{cor:FD-filling}, a minimizer $\widetilde D$ of $\Ihulleq(\gamma^N)$ fills the eigenspaces of its mean-field operator $\tilde h$ in increasing order of the eigenvalues, and only the eigenspace of $\lambda_{\lceil N\rceil}(\tilde h)$ may be partially filled. See also \cref{rem:FD-fractional}.
\end{itemize}

\begin{remark}[Spin]\label{rem:FD-variants} The $0\leq D\leq 1$ assumption corresponds to the so-called \emph{Pauli exclusion principle} of quantum chemistry for electrons without spin. With the electron spin taken into account, the natural constraint is $0\leq D\leq2$. The statements above hold with $s$ replaced by $s_2(t):=2s(t/2)$, $\fFD$ by $2\fFD$, and $\gamma^N$ by the sequence $(\gamma_{2,j})_{j\geq1}$, where
\begin{equation*}
  \gamma_{2,j}=\begin{cases}
              2, & \mbox{if } j\leq\lfloor N/2\rfloor,\\
              N-2\lfloor N/2\rfloor, & \mbox{if } j=\lfloor N/2\rfloor+1, \\
              0, & \mbox{otherwise};
            \end{cases}
\end{equation*}
the proofs are unchanged.
\end{remark}

\section{Examples}\label{sec:examples}

In this section we discuss a few examples of kinetic operators that satisfy assumptions \ref{H:sob}, \ref{H:cpt} and \ref{H:heat}, as well as external potentials, interaction potentials and exchange-correlation terms for which the assumptions \ref{A:v}, \ref{A:w}, \ref{A:g} and \ref{A:g1} hold. We then show that the focusing threshold in \ref{A:g} is sharp, and that the Dirac exchange term is critical in the semirelativistic case. Finally, we estimate the error terms $\delta_j$ in \cref{thm:aufbau} for the Coulomb interaction.

\subsection{Kinetic operators}\label{ssec:ex-kinetic}

\begin{example}[The Dirichlet Laplacian]\label{ex:dirichlet}
Let $\Omega\subset\R^3$ be a bounded open set, and let $\Hz=-\Delta$ be the Dirichlet Laplacian, that is, the self-adjoint operator associated with the closed form $f\mapsto\|\nabla f\|_2^2$ on $H^1_0(\Omega)$. In other words, $\fdz=H^1_0(\Omega)$, $\qz(f)=\|\nabla f\|_2^2$ and $\|f\|_{\fdz}=\|f\|_{H^1}$.
\begin{itemize}
  \item \ref{H:sob} holds with $\ps=3$ and $\Cz=S_3^{-1}$, by the Sobolev inequality \eqref{eq:sobolev}.
  \item \ref{H:cpt} holds by the Rellich-Kondrachov theorem as the embedding $H^1_0(\Omega)\to L^2(\Omega)$ is compact.
  \item The Weyl's law \cite{Weyl1912} (see also \cite[Ch.~VI, \S4.4]{CourantHilbert1953}) implies that for the eigenvalues $(\mu_k)_{k\geq1}$ of $-\Delta$ we have
      \begin{equation}\label{eq:weyl-law}
        \mu_k=C_W\ k^{2/3}+o\big(k^{2/3}\big)\qquad(k\to\infty)
      \end{equation}
      where $C_W$ depends on the measure of $\Omega$. Therefore, \ref{H:heat} holds as well.
\end{itemize}
In addition, since $0<\mu_1\leq\mu_2\leq\dots$, \eqref{eq:weyl-law} implies that there exist $c,C>0$ depending on $\Omega$ such that $c\,j^{2/3}\leq\mu_j\leq C\,j^{2/3}$ for every $j\geq1$. Hence \eqref{eq:weyl-assumption} reads
\begin{equation}\label{eq:weyl-constraint}
    \sum_{j\geq1}\gamma_j\mu_j<\infty\iff\sum_{j\geq1}\gamma_j\,j^{2/3}<\infty.
\end{equation}

Furthermore, for $D\in\Hil_+$ and $\rho=\rho_D$, the domain $\dom(\hrho)$ of \cref{lem:hrho}\ref{it:hrho-op} can be described in terms of distributions. Let $f\in H^1_0(\Omega)$. Since $V_\rho\in L^1_{\rm loc}(\Omega)$ and $|V_\rho|^{1/2}f\in L^2(\Omega)$ by \cref{lem:hrho}\ref{it:hrho-pot}, we have $V_\rho f=|V_\rho|^{1/2}\cdot|V_\rho|^{1/2}f\in L^1_{\rm loc}(\Omega)$, so $-\Delta f+V_\rho f$ is a well defined distribution on $\Omega$, and by definition of $q_\rho$
\[
\langle g,-\Delta f+V_\rho f\rangle=q_\rho(g,f)\qquad\text{for every }g\in C^\infty_c(\Omega).
\]
We claim that
\[
\dom(\hrho)=\{f\in H^1_0(\Omega):\ \text{the distribution }-\Delta f+V_\rho f\text{ belongs to }L^2(\Omega)\}.
\]
If $f\in\dom(\hrho)$, then $q_\rho(g,f)=\langle g,\hrho f\rangle$ for every $g\in H^1_0(\Omega)$, in particular for $g\in C^\infty_c(\Omega)$, so $-\Delta f+V_\rho f=\hrho f\in L^2(\Omega)$. Conversely, assume $-\Delta f+V_\rho f=u\in L^2(\Omega)$, so that $q_\rho(g,f)=\langle g,u\rangle$ for $g\in C^\infty_c(\Omega)$. Both sides are continuous in $g$ for the $H^1_0$ norm, the left one by \eqref{eq:Vrho-sesq} and the continuity of $\qz$, and $C^\infty_c(\Omega)$ is dense in $H^1_0(\Omega)$. Hence $q_\rho(g,f)=\langle g,u\rangle$ for every $g\in H^1_0(\Omega)$, and \eqref{eq:hrho-domain} gives $f\in\dom(\hrho)$ with $\hrho f=u$.
\end{example}

\begin{example}[Laplacian with confining potentials]\label{ex:trap}
A \emph{confining potential} is a locally integrable function $V:~\R^3\to[0,+\infty)$ such that
\begin{equation}\label{eq:trap}
  \left|\{x\in\R^3:\ V(x)\leq M\}\right|<\infty,\qquad\text{for every }M>0.
\end{equation}
This condition holds, for instance, if $V\to+\infty$ as $|x|\to\infty$.

For $\Omega=\R^3$ and a confining potential $V$, define
\[
q_V(f,g):=\int_{\R^3}\nabla\bar f\cdot\nabla g+\int_{\R^3}V\bar fg,\qquad\fdom_V:=\left\{f\in H^1(\R^3):\ \int_{\R^3}V|f|^2<\infty\right\}.
\]
Then $q_V$ is an Hermitian sesquilinear form, it is nonnegative, and densely defined, since $C^\infty_c(\R^3)\subset\fdom_V$ by the local integrability of $V$. Moreover, it is closed. Indeed, if $(f_n)_{n\geq1}\subset\fdom_V$ is a Cauchy sequence for the norm $\big(q_V(f)+\|f\|_2^2\big)^{1/2}$, then $f_n\to f$ in $H^1(\R^3)$, and, for a subsequence converging almost everywhere, Fatou's lemma gives $\int_{\R^3}V|f_n-f|^2\leq\liminf_m\int_{\R^3}V|f_n-f_m|^2$, so that $f\in\fdom_V$ and $q_V(f_n-f)\to0$. Therefore, by \cref{lem:A_forms}\ref{it:forms-rep} there exists a unique self-adjoint operator, which we denote $\Hz$ associated with the form $q_V$. As a distribution, $\Hz=-\Delta+V$. We have the following:
\begin{itemize}
  \item \ref{H:sob} holds with $\ps=3$, and $\Cz=S_3^{-1}$ by \cref{lem:A_sobolev}, as $\|\nabla f\|_2^2\leq q_V(f)$ for every $f\in\fdom_V$.
  \item \ref{H:cpt} holds because we can show that the embedding $\fdom_V\to L^2(\Omega)$ is compact. Indeed, let $(f_n)_{n\geq1}\subset\fdom_V$ be bounded in the form norm, i.e. $q_V(f_n)+\|f_n\|_2^2\leq C$. Since $\|\nabla f\|_2^2\leq q_V(f)$ for every $f\in\fdom_V$, $(f_n)_{n\geq 1}$ is bounded in the $H^1(\R^3)$ norm as well, so we might assume (up to a subsequence) that $f_n\rightharpoonup f$ in $H^1(\R^3)$ and that $f=0$. We have to show that $\|f_n\|_2\to0$. Fix $M,R>0$ and define $E_M:=\{V\leq M\}$. Then
      \[
      \int_{\R^3}|f_n|^2=\int_{\{V>M\}}|f_n|^2+\int_{E_M\setminus B_R}|f_n|^2+\int_{E_M\cap B_R}|f_n|^2 .
      \]
      The first summand is bounded above by $M^{-1}\int_{\R^3}V|f_n|^2\leq C/M$. H\"older's inequality and \eqref{eq:sobolev} imply that the second summand is at most $\|f_n\|_6^2|E_M\setminus B_R|^{2/3}\leq S_3^{-1}C\,|E_M\setminus B_R|^{2/3}$. The third summand goes to zero as $n\to\infty$, for fixed $R$, by the Rellich-Kondrachov theorem on the Lipschitz domain $B_R$. Choosing first $M$, then $R$, then $n$ large, we obtain $\|f_n\|_2\to0$, as desired.
\end{itemize}
For \ref{H:heat} and the condition \eqref{eq:weyl-assumption} we consider the concrete examples $V(x):=|x|^s$, $s>0$. The Weyl asymptotics for Schr\"odinger operators with confining potentials \cite[Theorem XIII.81]{ReedSimon4} (see also \cite{Rozenblum1974}) gives constants $c,C>0$ such that
\[
ck^{\frac{2s}{3s+6}}\leq\lambda_k(-\Delta+V)\leq C k^{\frac{2s}{3s+6}},\qquad (\text{for all }k\geq1).
\]
Therefore \ref{H:heat} holds and \eqref{eq:weyl-assumption} reads
\[
\sum_{j\geq1}\gamma_j\,j^{\frac{2s}{3s+6}}<\infty .
\]
The exponent in the series increases to $\frac23$ as $s\to +\infty$, and in the limit one recovers the condition \eqref{eq:weyl-constraint} of a bounded domain.
\end{example}

\begin{example}[Semirelativistic kinetic energy]\label{ex:semirel}
Fix $m\geq0$, and let $T_m:=\sqrt{-\Delta+m^2}-m$ on $\R^3$ be the Fourier multiplier with symbol $t_m(\xi):=\sqrt{|\xi|^2+m^2}-m$. Let $\Omega\subset\R^3$ be a bounded open set. We identify $L^2(\Omega)$ with the closed subspace $\{f\in L^2(\R^3): f=f\mathbf 1_\Omega\}$, and let $\Hz$ be the operator associated with the form
\[
\qz(f):=\int_{\R^3}t_m(\xi)\,|\hat f(\xi)|^2\dd\xi,\qquad\fdz:=\left\{f\in H^{1/2}(\R^3):\ f=f\mathbf 1_\Omega\right\}.
\]
Since $|\xi|-m\leq t_m(\xi)\leq|\xi|$, the form norm is equivalent to the $H^{1/2}$ norm. Hence $\fdz$ is a closed subspace of $H^{1/2}(\R^3)$ as convergence in $H^{1/2}(\R^3)$ implies convergence in $L^2(\R^3)$. Moreover, $\qz$ is nonnegative and it is densely defined in $L^2(\Omega)$ since $C^\infty_c(\Omega)\subset\fdz$.
\begin{itemize}
\item \ref{H:sob} holds with $\ps=\frac32$ and $\Cz=C_{1/2}\max\{1,m\}$. Indeed, $|\xi|\leq t_m(\xi)+m$ and \eqref{eq:sobolev-half} gives:
    \[
    \|f\|_3^2\leq C_{1/2}\int_{\R^3}|\xi||\hat f|^2\leq C_{1/2}\left(\qz(f)+m\|f\|_2^2\right).
    \]
\item\ref{H:cpt} holds as we can show that the embedding $\fdz\to L^2(\Omega)$ is compact. To this aim, consider an open ball $B\subset\R^3$ containing $\Omega$. Every $f\in\fdz$ vanishes outside $\Omega$, so $\|f\|_{L^2(\Omega)}=\|f|_B\|_{L^2(B)}$, and $\|f|_B\|_{H^{1/2}(B)}\leq\|f\|_{H^{1/2}(\R^3)}$. Since the form norm on $\fdz$ is equivalent to the $H^{1/2}(\R^3)$ norm, the embedding $\fdz\to L^2(\Omega)$ factors through the embedding $H^{1/2}(B)\to L^2(B)$, which is compact by \cite[Theorem~7.1]{DiNezzaPalatucciValdinoci2012}.
\item \ref{H:heat} holds. To see this, we follow an argument of F.A.~Berezin (see \cite{Berezin1972}). Since \ref{H:cpt} holds, $L^2(\Omega)$ has an orthonormal basis $(\phi_k)_{k\geq1}$ of eigenfunctions of $\Hz$, with $\Hz\phi_k=\lambda_k(\Hz)\phi_k$, so that $\lambda_k(\Hz)=\qz(\phi_k)=\int_{\R^3}t_m(\xi)|\hat\phi_k(\xi)|^2\dd\xi$. For every $\e>0$, Jensen's inequality gives
    \[
    e^{-\e\lambda_k(\Hz)}\leq\int_{\R^3}e^{-\e t_m(\xi)}|\hat\phi_k(\xi)|^2\dd\xi .
    \]
    Moreover, by Parseval's identity $   \sum_{k\geq1}|\hat\phi_k(\xi)|^2=(2\pi)^{-3}\sum_{k\geq1}\left|\langle e^{i\xi\cdot}\mathbf 1_\Omega,\phi_k\rangle\right|^2=(2\pi)^{-3}|\Omega|$.
    Summing over $k$, Tonelli's theorem and the fact that $t_m(\xi)\geq|\xi|-m$ give
    \[
    \sum_{k\geq1}e^{-\e\lambda_k(\Hz)}\leq\frac{|\Omega|}{(2\pi)^3}\int_{\R^3}e^{-\e t_m(\xi)}\dd\xi\leq e^{\e m}\frac{|\Omega|}{(2\pi)^3}\int_{\R^3}e^{-\e|\xi|}\dd\xi=e^{\e m}\frac{|\Omega|}{\pi^2\e^3}<\infty,
    \]
    as sought.
\end{itemize}
Finally, we note that a sufficient condition for \eqref{eq:weyl-assumption} to hold is $\sum_{j\geq1}\gamma_jj^{1/3}<\infty$. Indeed, let $(e_k)_{k\geq 1}$ be orthonormal eigenfunctions of the Dirichlet Laplacian $-\Delta$ of \cref{ex:dirichlet} with eigenvalues $0<\mu_1\leq\mu_2\leq\dots$ and extend them trivially to $\R^3$. We obtain functions that lie in $H^1(\R^3)\subset H^{1/2}(\R^3)$ and vanish outside $\Omega$, hence belong to $\fdz$. For $u\in V_k:=\operatorname{span}\{e_1,\dots,e_k\}$ with $\|u\|_2=1$, the fact that $t_m(\xi)\leq|\xi|$ and the Cauchy-Schwarz inequality give
\[
\qz(u)\leq\int_{\R^3}|\xi||\hat u|^2\dd\xi\leq\|\nabla u\|_2\|u\|_2\leq\sqrt{\mu_k} .
\]
Now let $V\subset L^2(\Omega)$ with $\dim V=k-1$. Since $\dim V_k=k$, there is $u\in V_k\cap V^\perp$ with $\|u\|_2=1$, and $u\in\fdz$. Hence the infimum in \eqref{eq:minmax-values} is at most $\sqrt{\mu_k}$ for every such $V$, and taking the supremum over $V$ gives $\lambda_k(\Hz)\leq\sqrt{\mu_k}\leq Ck^{1/3}$ by \eqref{eq:weyl-law}.
\end{example}

\begin{example}[Coulomb potentials in the semirelativistic case]\label{ex:semirel-coulomb}
For $\ps=\frac32$ as in \cref{ex:semirel}, \ref{A:v} requires $v_1\in L^3$, which excludes Coulomb potentials, so they must be included in the operator instead. Let $\Hz$ be the operator of \cref{ex:semirel}, and let $v(x)=-\sum_{k=1}^KZ_k|x-R_k|^{-1}$ be a molecular potential, with $R_1,\dots,R_K\in\R^3$, $Z_1,\dots,Z_K>0$ and $Z:=\sum_{k=1}^KZ_k$. Applying \cref{lem:A_kato} with $y=R_k$ for each $k$ and using $|\xi|\leq t_m(\xi)+m$, we get
\[
\int_\Omega|v||f|^2\dd x\leq\frac\pi2\,Z\int_{\R^3}|\xi||\hat f|^2\dd\xi\leq\frac\pi2\,Z\left(\qz(f)+m\|f\|_2^2\right)\qquad(f\in\fdz).
\]

If $Z<\frac2\pi$, set $a:=\frac\pi2Z<1$. The display above and the KLMN theorem (\cref{lem:A_forms}\ref{it:forms-klmn}) show that $\Hz+v$ is self-adjoint, with form domain $\fdz$, and that $q_{\Hz+v}\geq(1-a)\,\qz-am\|\cdot\|_2^2$. Following the comment after \ref{A:g} in \cref{ssec:energy}, we take as kinetic operator
\[
\widetilde H_0:=\Hz+v+am\geq0,
\]
and as external potential the constant $-am\in L^\infty(\Omega)$, which leaves the energy unchanged. Since $\qz\leq(1-a)^{-1}q_{\widetilde H_0}$ on $\fdz$, the Sobolev inequality of \cref{ex:semirel} gives
\[
\|f\|_3^2\leq\Cz\left(\qz(f)+\|f\|_2^2\right)\leq\frac{\Cz}{1-a}\left(q_{\widetilde H_0}(f)+\|f\|_2^2\right)\qquad(f\in\fdz),
\]
with $\Cz=C_{1/2}\max\{1,m\}$, that is, \ref{H:sob} holds for $\widetilde H_0$ with $\ps=\frac32$. The form norms of $\Hz$ and $\widetilde H_0$ are equivalent, so \ref{H:cpt} follows from \cref{ex:semirel}. Finally, \cref{lem:A_minmax-basic} gives $\lambda_k(\widetilde H_0)\geq(1-a)\lambda_k(\Hz)$, hence
\[
\sum_{k\geq1}e^{-\e\lambda_k(\widetilde H_0)}\leq\sum_{k\geq1}e^{-(1-a)\e\lambda_k(\Hz)}<\infty ,
\]
by \cref{ex:semirel}, which is \ref{H:heat}.

\end{example}

\subsection{External potentials}

\begin{example}[Coulomb potentials]\label{ex:coulomb-v}
If $\ps>\frac32$, then $1<\ps'<3$, and the molecular potential $v$ of \cref{ex:semirel-coulomb} satisfies \ref{A:v} with $v_1:=v\mathbf 1_{\{|v|>1\}}$ and $v_2:=v\mathbf 1_{\{|v|\leq1\}}$. Indeed, $\|v_2\|_\infty\leq1$, and since $|v(x)|\leq Z\big(\min_k|x-R_k|\big)^{-1}$, $v_1$ is supported in $\bigcup_{k=1}^KB(R_k,Z)$ and belongs to $L^q$ for every $1\leq q<3$, in particular for $q=\ps'$.
\end{example}

\begin{example}[Other external potentials]\label{ex:other-v}
Every $v\in L^q(\Omega)$ with $q\geq\ps'$ satisfies \ref{A:v}, with $v_1:=v$ and $v_2:=0$. More singular potentials can be included in the operator instead. Let $\Hz=-\Delta$ be the Dirichlet Laplacian of \cref{ex:dirichlet}, and let $u(x):=-a|x-R|^{-2}$ with $R\in\R^3$ and $0\leq a<\frac14$. Every $f\in H^1_0(\Omega)$, extended by zero, lies in $H^1(\R^3)$, so \cref{lem:A_hardy} with $y=R$ gives
\[
\int_\Omega|u||f|^2\dd x\leq4a\|\nabla f\|_2^2\qquad(f\in H^1_0(\Omega)).
\]
Since $4a<1$, the KLMN theorem (\cref{lem:A_forms}\ref{it:forms-klmn}) shows that $\Hz+u$ is self-adjoint and nonnegative, with form domain $H^1_0(\Omega)$ and an equivalent form norm, with $q_{\Hz+u}\geq(1-4a)\|\nabla\cdot\|_2^2$. Then \ref{H:sob} and \ref{H:cpt} with $\ps=3$ follow from the equivalence of the form norms. For \ref{H:heat}, \eqref{eq:minmax-values} implies $\lambda_k(\Hz+u)\geq(1-4a)\mu_k$, hence
\[
\sum_{k\geq1}e^{-\e\lambda_k(\Hz+u)}\leq\sum_{k\geq1}e^{-(1-4a)\e\mu_k}<\infty ,
\]
where the last sum is finite by \cref{ex:dirichlet}.
\end{example}

\subsection{Interaction potentials}

\begin{example}[Integrable kernels]\label{ex:w-Lp}
Let $w$ be real valued, even and of positive type, with $w=w_1+w_2$, $w_1\in L^p(\R^3)$ for some $p\geq1$ such that $p>\frac{\ps'}2$, and $w_2\in L^\infty(\R^3)$. Then \ref{A:w} holds with $r:=\frac{2p}{2p-1}$. Indeed, $r\in(1,2]$, and $r<\ps$ is equivalent to $p>\frac{\ps'}2$. By Young's inequality, as $\frac1p+\frac2r=2$,
\[
\int_{\R^3}\int_{\R^3}|f(x)||w(x-y)||g(y)|\dd x\dd y\leq\|w_1\|_p\|f\|_r\|g\|_r+\|w_2\|_\infty\|f\|_1\|g\|_1 .
\]
For $\ps=3$ every $p\geq1$ is admissible, and for $\ps=\frac32$ the condition reads $p>\frac32$.
\end{example}

\begin{example}[Coulomb and Riesz kernels]\label{ex:coulomb-w}
Let $w(x)=|x|^{-\lambda}$ with $0<\lambda<3$. By \cref{lem:HLS}, \eqref{eq:w-bilinear} holds with $r=\frac{6}{6-\lambda}$, since $\|f\|_r\leq\|f\|_{L^1\cap L^r}$, and $w$ is of positive type, strictly. As $r<\ps$ is equivalent to $\lambda<6(1-\frac1\ps)$, \ref{A:w} holds for every $\lambda\in(0,3)$ if $\ps=3$, and for $\lambda\in(0,2)$ if $\ps=\frac32$. In particular, the Coulomb kernel $w(x)=|x|^{-1}$ ($\lambda=1$, $r=\frac65$) satisfies \ref{A:w} whenever $\ps>\frac65$, and since it is strictly of positive type, \cref{thm:FD}\ref{it:FD-unique} applies.
\end{example}

\subsection{Exchange-correlation terms}

\begin{example}[Pure powers]\label{ex:powers}
Let $\gxc(s)=cs^\beta$ with $c\in\R$ and $\beta>0$, so that $\Gxc(s)=\frac{c}{\beta+1}s^{\beta+1}$. Then \ref{A:g} holds with $\beta_-=\beta_+=\beta$ if either $c\geq0$ and $\beta\leq\ps-1$ (defocusing case), or $c<0$ and $\beta<1-\frac1{\ps}$ (focusing case), and \ref{A:g1} holds since $s|\gxc'(s)|=|c|\beta s^\beta$. For $\ps=3$ these conditions read $\beta\leq2$ and $\beta<\frac23$, respectively, and for $\ps=\frac32$ they read $\beta\leq\frac12$ and $\beta<\frac13$.

The main example is the so-called \emph{Dirac exchange} term \cite{Dirac1930}, that is $\Gxc(\rho)=-C_D\rho^{4/3}$, with $C_D=\frac34\left(\frac3\pi\right)^{1/3}$. It corresponds to $\beta=\frac13$ and $c=-\frac43C_D=-\left(\frac3\pi\right)^{1/3}\approx-0.985$. For $\ps=3$ the Dirac term is focusing and subcritical, as $\frac13<\frac23$, so all our results apply. For $\ps=\frac32$ it is critical, see \cref{rem:dirac-critical}.
\end{example}

\begin{example}[Power-like behaviour at $0$ and at infinity]\label{ex:power-like}
Let $\gxc\in C([0,\infty))\cap C^1((0,\infty))$, and assume there are $\beta_0,\beta_\infty>0$ such that
\[
|\gxc(s)|+s|\gxc'(s)|=O(s^{\beta_0})\quad\text{as }s\to0,\qquad |\gxc(s)|+s|\gxc'(s)|=O(s^{\beta_\infty})\quad\text{as }s\to\infty .
\]
Then the bounds in \ref{A:g} and \ref{A:g1} hold with $\beta_-=\min\{\beta_0,\beta_\infty\}$ and $\beta_+=\beta_\infty$. Indeed, $s^{\beta_0}\leq s^{\beta_-}$ for $s\leq1$, and on any compact subset of $(0,\infty)$ the left sides are bounded by continuity while $s^{\beta_-}+s^{\beta_+}$ is bounded below by a positive constant. Hence \ref{A:g} and \ref{A:g1} hold if $\beta_\infty\leq\ps-1$, and either $\gxc\geq0$ or $\beta_\infty<1-\frac1\ps$: only the growth at infinity matters. For instance:
\begin{itemize}
  \item finite sums $\gxc(s)=\sum_i c_is^{\beta_i}$ with $\beta_i>0$, where $\beta_0=\min_i\beta_i$ and $\beta_\infty=\max_i\beta_i$, so that we need $\max_i\beta_i\leq\ps-1$, and either $c_i\geq0$ for all $i$ or $\max_i\beta_i<1-\frac1\ps$;
  \item logarithmic terms, such as $\Gxc(s)=-b\,s\log(1+s)$ with $b>0$. Here $\gxc(s)=-b\big(\log(1+s)+\frac{s}{1+s}\big)$ and $s\gxc'(s)=-b\big(\frac{s}{1+s}+\frac{s}{(1+s)^2}\big)$, so $\beta_0=1$ and $\beta_\infty>0$ can be taken arbitrarily small, and the focusing condition holds for every $\ps>1$.
\end{itemize}
\end{example}

\begin{remark}[Local density approximation]\label{rem:LDA}
In the so-called local density approximation (LDA), the exchange-correlation energy is $\int_\Omega\Gxc(\rho)$ with
\[
\Gxc(\rho)=-C_D\rho^{4/3}+\rho\,\epsilon_c(\rho),
\]
where, for the choices of $\epsilon_c$ used in practice\footnote{The function $\epsilon_c$ is not known in closed form: it is obtained by fitting smooth interpolating formulas to quantum Monte Carlo data \cite{CeperleyAlder1980}. In particular, its smoothness and its asymptotic behaviour are properties of the chosen formula.}, $\rho\,\epsilon_c(\rho)\sim-a\rho^{4/3}$ as $\rho\to0$ and $\rho\,\epsilon_c(\rho)\sim-b\rho\log\rho$ as $\rho\to\infty$, for some $a,b>0$, and
\[
\rho\,\Big|\frac{\mathrm d^2}{\mathrm d\rho^2}\big(\rho\,\epsilon_c(\rho)\big)\Big|=O(\rho^{1/3})\qquad\text{as }\rho\to0\text{ and as }\rho\to\infty .
\]
Since the logarithm is dominated by any power, \cref{ex:power-like} applies with $\beta_0=\beta_\infty=\frac13$. Thus, for $\ps=3$, the LDA exchange-correlation term is focusing and subcritical, and all our results apply. See also \cite{AnantharamanCances2009}, where the existence of minimizers for the LDA Kohn-Sham model is proved under assumptions of the same type.
\end{remark}

\begin{remark}[The Dirac term in the semirelativistic case]\label{rem:dirac-critical}
For $\ps=\frac32$ the focusing threshold $1-\frac1{\ps}$ equals $\frac13$, so the Dirac exponent, and with it the LDA of \cref{rem:LDA}, is excluded from \ref{A:g}. This is a genuine criticality: under dilations, $\int\rho^{4/3}$ scales like the kinetic energy of $\sqrt{-\Delta}$. By H\"older's inequality and \eqref{eq:H-sobolev}, we only have
\[
|c|\int_\Omega\rho^{1/3}|u|^2\leq|c|\,\|\rho\|_1^{1/3}\|u\|_3^2\leq|c|\Cz\|\rho\|_1^{1/3}\left(\qz(u)+\|u\|_2^2\right),
\]
so the Dirac term is controlled by the kinetic energy only under the smallness condition $|c|\Cz N^{1/3}<1$. We do not consider this critical case.
\end{remark}

\subsection{Sharpness of the assumptions}

The exponent $1-\frac1{\ps}$ in the focusing case of \ref{A:g} is sharp, at least for the Dirichlet Laplacian, $\ps=3$. Assume that \ref{A:w} holds with $r\leq\frac32$, as for the Coulomb kernel (see \cref{ex:coulomb-w}), and let $\gxc(s)=cs^{2/3}$, that is, $\Gxc(s)=\frac35cs^{5/3}$, with $c<0$. Fix a ball $B(x_0,\ell)\subset\Omega$, a nonzero occupation sequence $\gamma$ of finite rank, and a state $\Phi$ with occupation sequence $\gamma$ and orbitals $\phi_j\in C^\infty_c(B_R)$. For $\lambda\geq\max\{1,R/\ell\}$, let $\Phi_\lambda$ be the state with the same occupation sequence and orbitals $\phi_{j,\lambda}(x):=\lambda^{3/2}\phi_j(\lambda(x-x_0))$, which are orthonormal and supported in $B(x_0,\ell)\subset\Omega$. Then $\rho_{\Phi_\lambda}=\lambda^3\rho_\Phi(\lambda(\cdot-x_0))$, and
\[
\Tk(\Phi_\lambda)=\lambda^2\Tk(\Phi),\qquad\int_\Omega\rho_{\Phi_\lambda}^{5/3}=\lambda^2\int_\Omega\rho_\Phi^{5/3},\qquad\|\rho_{\Phi_\lambda}\|_1=N,\qquad\|\rho_{\Phi_\lambda}\|_r=\lambda^{3(1-\frac1r)}\|\rho_\Phi\|_r .
\]
By \eqref{eq:v-state} with $\e=1$, $\left|\int_\Omega v\rho_{\Phi_\lambda}\right|\leq\lambda^2\Tk(\Phi)+C_1N$. By \eqref{eq:w-holder}, and since $3(1-\frac1r)\leq1$ for $r\leq\frac32$ and $\lambda\geq1$, we have $\frac12\Dc(\rho_{\Phi_\lambda},\rho_{\Phi_\lambda})\leq C'\lambda^2$, with $C'$ depending only on $\Phi$ and $w$. Hence
\[
\EE(\Phi_\lambda)\leq\lambda^2\left(2\Tk(\Phi)+C'-\frac35|c|\int_\Omega\rho_\Phi^{5/3}\right)+C_1N ,
\]
so $\EE(\Phi_\lambda)\to-\infty$ as $\lambda\to\infty$ as soon as $|c|$ is large enough for the bracket to be negative.

\subsection{The error in the Aufbau estimate}\label{ssec:explicit-aufbau-estimate}

In general, $\delta_j$ defined in \eqref{eq:delta-j} may be $+\infty$, in which case \eqref{eq:aufbau-thm} holds trivially. We now show that it is finite, with an explicit bound, for the Coulomb interaction. Let $w(x)=|x|^{-1}$ as in \cref{ex:coulomb-w} and assume $\gxc'\leq0$ on $(0,\infty)$, as for the Dirac exchange term of \cref{ex:powers}. Then $\Xxc(\phi_j,\psi)\leq0$, and since dropping the orthogonality constraint only enlarges the supremum,
\[
\delta_j\leq\gamma_j\max\Big\{0,\sup_{\psi\in\fdz,\ \|\psi\|_2=1}\XH(\phi_j,\psi)\Big\}.
\]
For such $\psi$, let $\zeta:=\bar\phi_j\psi$, so that $|\zeta(x)||\zeta(y)|=\big(|\phi_j(x)||\psi(y)|\big)\big(|\psi(x)||\phi_j(y)|\big)$. Since $w\geq0$, the Cauchy-Schwarz inequality for the measure $|x-y|^{-1}\dd x\dd y$ gives
\begin{equation}\label{eq:X-bound}
\XH(\phi_j,\psi)\leq\int_\Omega\int_\Omega\frac{|\zeta(x)||\zeta(y)|}{|x-y|}\dd x\dd y\leq\Dc\left(|\phi_j|^2,|\psi|^2\right)\leq\Big\|\tfrac1{|\cdot|}*|\phi_j|^2\Big\|_\infty ,
\end{equation}
where $\phi_j$ is extended by zero outside $\Omega$.
\begin{itemize}
  \item If $\Hz=-\Delta+V$ as in \cref{ex:dirichlet} ($V=0$) or \cref{ex:trap}, \eqref{eq:hardy_consequences} and $\|\phi_j\|_2=1$ give $\big\|\tfrac1{|\cdot|}*|\phi_j|^2\big\|_\infty\leq2\|\nabla\phi_j\|_2\leq2\,\qz(\phi_j)^{1/2}$, hence $\delta_j\leq2\gamma_j\,\qz(\phi_j)^{1/2}$.
  \item If $\Hz=T_m$ is as in \cref{ex:semirel}, \eqref{eq:kato} and $|\xi|\leq t_m(\xi)+m$ give $\big\|\tfrac1{|\cdot|}*|\phi_j|^2\big\|_\infty\leq\frac\pi2\big\|(-\Delta)^{1/4}\phi_j\big\|_2^2\leq\frac\pi2\big(\qz(\phi_j)+m\big)$, hence $\delta_j\leq\frac\pi2\gamma_j\big(\qz(\phi_j)+m\big)$. If the kinetic operator is $\widetilde H_0=T_m+v+am$ of \cref{ex:semirel-coulomb}, then $q_{T_m}\leq(1-a)^{-1}q_{\widetilde H_0}$ gives
  \[
  \delta_j\leq\frac\pi2\,\gamma_j\Big(\frac{q_{\widetilde H_0}(\phi_j)}{1-a}+m\Big),\qquad a=\frac\pi2Z .
  \]
\end{itemize}

\subsection{Summary for the model case}\label{ssec:ex-summary}

We conclude this section by summarizing in \cref{tab:model-case} which results apply to the model case
\[
v(x)=-\sum_{k=1}^K\frac{Z_k}{|x-R_k|},\qquad w(x)=\frac1{|x|},\qquad\gxc(s)=cs^\beta,
\]
with $R_1,\dots,R_K\in\R^3$, $Z_1,\dots,Z_K>0$ and $Z:=\sum_{k=1}^KZ_k$, according to the sign of $c$. In the table, $\Hz$ satisfies the hypotheses listed with each result, for instance the Dirichlet Laplacian of \cref{ex:dirichlet} or $-\Delta+V$ with a confining potential as in \cref{ex:trap}, both with $\ps=3$, and $\gamma$ satisfies \eqref{eq:weyl-assumption}. For the semirelativistic kinetic energy of \cref{ex:semirel}, $\ps=\frac32$, the Coulomb singularities of $v$ are included in the kinetic operator $\widetilde H_0$ of \cref{ex:semirel-coulomb}, under the condition $Z<\frac2\pi$. The power laws satisfy \ref{A:g} under the conditions on $\beta$ in the table, and \ref{A:g1} (\cref{ex:powers}), and the Coulomb kernel is of strictly positive type (\cref{ex:coulomb-w}). No other condition is needed.

\begin{table}[htbp]
\centering
\footnotesize
\renewcommand{\arraystretch}{1.6}
\begin{tabular}{>{\raggedright\arraybackslash}p{7.2cm}|>{\centering\arraybackslash}p{2.4cm}|>{\centering\arraybackslash}p{2.4cm}|>{\centering\arraybackslash}p{2.4cm}}
 & $c<0$, $\beta<1-\frac1{\ps}$ & $c=0$ & $c>0$, $\beta\leq\ps-1$\\\hline
Existence with prescribed occupations, \ref{H:sob}, \ref{H:cpt} (\cref{thm:bounded}) & yes & yes & yes\\
Euler-Lagrange equations Aufbau estimate, \ref{H:sob} (\cref{prop:EL,thm:aufbau}) & yes & yes & yes\\
Aufbau principle for the relaxation, \ref{H:sob}, \ref{H:cpt} (\cref{thm:hull-bounded}) & yes & yes & yes\\
Fermi-Dirac states: existence, self-consistent equation, exact Aufbau, \ref{H:sob}, \ref{H:heat} (\cref{thm:FD}) & yes & yes & yes\\
Uniqueness of the Fermi-Dirac state (\cref{thm:FD}\ref{it:FD-unique}) & not covered & yes & yes\\
Zero-temperature limit (\cref{thm:FD}\ref{it:FD-zero}) & yes & yes & yes
\end{tabular}
\caption{Results that apply to the model case, according to the sign of $c$. For $c<0$, $\Gxc$ is not convex, and \cref{thm:FD}\ref{it:FD-unique} does not apply.}\label{tab:model-case}
\end{table}
\section{Proofs: the mean-field operator and the Euler-Lagrange equations}\label{sec:EL}

In this section \ref{H:sob} and \ref{A:v}, \ref{A:w} and \ref{A:g} are assumed. We stress that \ref{H:cpt} is used only in \cref{lem:hrho}\ref{it:hrho-bounded}.

First we prove \cref{lem:hrho}, which enables us to construct the mean-field operator $\hrho$ of \eqref{eq:hrho} starting from its quadratic form. Next, we compute the first variation of the energy, and derive the Euler-Lagrange equations of the minimization on the orbit, which are the stationary Kohn-Sham equations \eqref{eq:sKS}.

\subsection{The mean-field operator}

Recall that $V_\rho=v+w*\rho+\gxc(\rho)$.

\begin{proof}[Proof of \cref{lem:hrho}]
Throughout this proof, $\rho=\rho_D$ for $D\in\Hil_+$ is fixed, and constants may depend on $v$, $w$, $\gxc$ and $\rho$. By \eqref{eq:rhoD}, $\rho\in L^1\cap L^{\ps}$. The five items are proved in order. Everything rests on the form bound \eqref{eq:Vrho-form-bound} of \cref{it:hrho-pot}. From it, \cref{it:qrho} follows directly, \cref{it:hrho-op} by the KLMN theorem, \cref{it:hrho-bounded} by \ref{H:cpt}, and \cref{it:hrho-trace} by the rank-one decompositions discussed in \cref{ssec:energy-space}.

\emph{Proof of \cref{it:hrho-pot}.} We treat the three summands of $V_\rho$ separately, and show for each of them that it belongs to $L^1_{\rm loc}(\Omega)$ and satisfies a bound of the form \eqref{eq:Vrho-form-bound}. In particular each summand is finite almost everywhere, and since $v$, $w$ and $\gxc$ are real valued and $\rho\geq0$, $V_\rho$ is real valued.
\begin{itemize}
  \item \emph{External potential.} By \ref{A:v}, $v\in L^{\ps'}+L^\infty\subset L^1_{\rm loc}(\Omega)$, and the form bound is \eqref{eq:v-form-bound}.
  \item \emph{Hartree term.} Let $f$ be measurable with $|f|^2\in L^1\cap L^r$. Applying \eqref{eq:w-bilinear} to $|f|^2$ and $\rho$ gives
      \begin{equation}\label{eq:hartree-local}
      \int_\Omega|f|^2\left(|w|*\rho\right)\leq C_w\left(\|f\|_2^2+\|f\|_{2r}^2\right)\|\rho\|_{L^1\cap L^r}.
      \end{equation}
      Taking $f=\mathbf 1_K$ for a compact $K\subset\Omega$ shows that $|w|*\rho\in L^1_{\rm loc}(\Omega)$; in particular $w*\rho$ is defined almost everywhere, and $|w*\rho|\leq|w|*\rho$.
      Now let $f\in\fdz$. By \ref{A:w}, $r\in[1,\ps)$. If $r>1$, let $\theta\in(0,1)$ be such that $\frac1{2r}=\frac{1-\theta}2+\frac\theta{2\ps}$. By H\"older's inequality, \eqref{eq:H-sobolev} and Young's inequality, for every $\e'>0$ there is $C_{\e'}$, depending on $\e'$, $\Cz$, $\ps$ and $r$, such that
      \[
      \|f\|_{2r}^2\leq\|f\|_2^{2(1-\theta)}\|f\|_{2\ps}^{2\theta}\leq\|f\|_2^{2(1-\theta)}\left(\Cz\|f\|_{\fdz}^2\right)^{\theta}\leq\e'\qz(f)+C_{\e'}\|f\|_2^2 ;
      \]
      if $r=1$ this holds trivially with $C_{\e'}=1$. In particular $|f|^2\in L^1\cap L^r$, so \eqref{eq:hartree-local} applies. If $C_w\|\rho\|_{L^1\cap L^r}=0$ there is nothing to prove; otherwise, choosing $\e':=\e\big(C_w\|\rho\|_{L^1\cap L^r}\big)^{-1}$ gives
      \[
      \int_\Omega|w*\rho||f|^2\leq\e\,\qz(f)+C_w\|\rho\|_{L^1\cap L^r}\left(1+C_{\e'}\right)\|f\|_2^2 .
      \]
  \item \emph{Exchange-correlation term.} By \ref{A:g}, $|\gxc(\rho)|\leq2\Cxc$ on $\{\rho\leq1\}$ and $|\gxc(\rho)|\leq2\Cxc\rho^{\beta_+}$ on $\{\rho>1\}$. Since $\beta_+\leq\ps-1$, we have $\beta_+\ps'\leq\ps$, whence
      \[
      \int_\Omega\left|\gxc(\rho)\mathbf 1_{\{\rho>1\}}\right|^{\ps'}\leq(2\Cxc)^{\ps'}\int_{\{\rho>1\}}\rho^{\beta_+\ps'}\leq(2\Cxc)^{\ps'}\|\rho\|_{\ps}^{\ps}<\infty .
      \]
      Thus $\gxc(\rho)\in L^{\ps'}+L^\infty\subset L^1_{\rm loc}(\Omega)$, and the proof of \eqref{eq:v-form-bound}, which only used that $v\in L^{\ps'}+L^\infty$, applies verbatim to $\gxc(\rho)$.
\end{itemize}
Adding the three bounds gives \eqref{eq:Vrho-form-bound}, and $V_\rho\in L^1_{\rm loc}(\Omega)$.

\emph{Proof of \cref{it:qrho}.} Let $f,g\in\fdz$. The Cauchy-Schwarz inequality for the measure $|V_\rho|\dd x$ and \eqref{eq:Vrho-form-bound} with $\e=1$ give
\begin{equation}\label{eq:Vrho-sesq}
\int_\Omega|V_\rho||f||g|\leq\left(\int_\Omega|V_\rho||f|^2\right)^{1/2}\left(\int_\Omega|V_\rho||g|^2\right)^{1/2}\leq(1+C_1)\|f\|_{\fdz}\|g\|_{\fdz} .
\end{equation}
Hence $(f,g)\mapsto\int_\Omega V_\rho\bar fg$ is a well defined sesquilinear form on $\fdz$, continuous with respect to the form norm, and it is Hermitian because $V_\rho$ is real valued. By construction, $\qz$ has these properties, as well, thus the same holds for $q_\rho$. Finally, \eqref{eq:Vrho-form-bound} with $\e=\frac12$ and $\e=1$ gives \eqref{eq:hrho-two-sided} with $\Cr:=\max\{C_{1/2},C_1\}$.

\emph{Proof of \cref{it:hrho-op}.} The form $q_\rho$ is the sum of $\qz$ and of the Hermitian sesquilinear form $(f,g)\mapsto\int_\Omega V_\rho\bar fg$ of \cref{it:qrho}. By \eqref{eq:Vrho-form-bound} with $\e=\frac12$, the latter satisfies
\[
\left|\int_\Omega V_\rho|f|^2\right|\leq\tfrac12\,\qz(f)+C_{1/2}\|f\|_2^2\qquad\text{for all }f\in\fdz,
\]
so the KLMN theorem, i.e.\ \cref{lem:A_forms}\ref{it:forms-klmn}, applies with $A=\Hz$, $a=\frac12$ and $b=C_{1/2}$: the form $q_\rho$ is closed and bounded below by $-C_{1/2}$ on $\fdz$. \Cref{lem:A_forms}\ref{it:forms-rep} then gives the self-adjoint operator $\hrho$ associated with $q_\rho$, and the description of $\hrho f$ in terms of $q_\rho$. Finally, \eqref{eq:hrho-two-sided} states that $q_{\frac12\Hz-\Cr}\leq q_\rho\leq q_{2\Hz+\Cr}$ on $\fdz$, which is the common form domain of the three operators. Since the min-max values of $\frac12\Hz-\Cr$ and $2\Hz+\Cr$ are $\frac12\lambda_k(\Hz)-\Cr$ and $2\lambda_k(\Hz)+\Cr$, \cref{lem:A_minmax-basic} gives \eqref{eq:hrho-eigen-bounds}.

\emph{Proof of \cref{it:hrho-bounded}.} By \eqref{eq:hrho-two-sided}, $\hrho\geq-\Cr$, and the norm $\big(q_\rho(f)+(\Cr+1)\|f\|_2^2\big)^{1/2}=\|(\hrho+\Cr+1)^{1/2}f\|_2$ on the form domain is equivalent to the norm $\|\cdot\|_{\fdz}$. By \ref{H:cpt} and \cref{thm:A_compact-resolvent} applied to $\Hz$, the embedding of $\fdz$ into $L^2(\Omega)$ is compact for $\|\cdot\|_{\fdz}$, hence also for the form norm of $\hrho$. Then \cref{thm:A_compact-resolvent} applied to $\hrho$ shows that $\hrho$ has compact resolvent, that $L^2(\Omega)$ has an orthonormal basis of eigenvectors of $\hrho$, and that the min-max values $\lambda_k(\hrho)$ are its eigenvalues, counted with multiplicity.

\emph{Proof of \cref{it:hrho-trace}.} Let $B\in\Hil$, write $B=RTR$ with $T\in\sS_1$, and let $T=\sum_{i\geq1}\tau_iP_{\chi_i}$ be a spectral decomposition. As in the proof of \cref{lem:rhoA}, $B=\sum_{i\geq1}\tau_iP_{f_i}$ where $f_i:=R\chi_i$, $\|f_i\|_{\fdz}=1$ and $\sum_{i\geq1}|\tau_i|=\|B\|_\Hil$, and $|\rho_B|\leq\sum_{i\geq1}|\tau_i||f_i|^2$. Hence, by \eqref{eq:Vrho-form-bound} with $\e=1$,
\[
\int_\Omega|V_\rho||\rho_B|\leq\sum_{i\geq1}|\tau_i|\int_\Omega|V_\rho||f_i|^2\leq(1+C_1)\|B\|_\Hil .
\]
Moreover $|\tr(\Hz B)|\leq\|B\|_\Hil$ by \cref{def:trH0}, and both terms of \eqref{eq:tr-hrho} are linear in $B$. This proves that $\tr(\hrho\,\cdot\,)$ is well defined, linear and continuous on $\Hil$.

Now let $B=\sum_{i\geq1}\tau_iP_{f_i}$ be as in the statement, and set $g_i:=(1+\Hz)^{1/2}f_i$, so that $Rg_i=f_i$ and $\|g_i\|_2=\|f_i\|_{\fdz}$ by \eqref{eq:q-Laplacian}. Then $T:=\sum_{i\geq1}\tau_iP_{g_i}$ is a rank-one decomposition of a self-adjoint $T\in\sS_1$, and, since $T\mapsto RTR$ is continuous on $\sS_1$, \eqref{eq:BPB} gives $RTR=\sum_{i\geq1}\tau_iP_{f_i}=B$. Hence $B\in\Hil$ and, in the same way, $STS=\sum_{i\geq1}\tau_iP_{Sg_i}$, where $Sg_i=\Hz^{1/2}f_i$ has squared norm $\qz(f_i)$. Therefore \eqref{eq:trH0-linear} gives $\tr(\Hz B)=\tr(STS)=\sum_{i\geq1}\tau_i\,\qz(f_i)$. On the other hand, $\rho_B=\sum_{i\geq1}\tau_i|f_i|^2$ by \cref{lem:density}. By \eqref{eq:Vrho-form-bound} with $\e=1$ we have
\[
\sum_{i\geq1}|\tau_i|\int_\Omega|V_\rho||f_i|^2\leq(1+C_1)\sum_{i\geq1}|\tau_i|\|f_i\|_{\fdz}^2<\infty ,
\]
thus Fubini's theorem gives $\int_\Omega V_\rho\rho_B=\sum_{i\geq1}\tau_i\int_\Omega V_\rho|f_i|^2$. Adding the two contributions gives \eqref{eq:tr-hrho-dec}.

Finally, let $f,g\in\fdz$. By \eqref{eq:polarization-op}, $|f\rangle\langle g|=\frac14\sum_{k=0}^3i^kP_{f+i^kg}=A_1+iA_2$, with $A_1:=\frac14(P_{f+g}-P_{f-g})$ and $A_2:=\frac14(P_{f+ig}-P_{f-ig})$. These belong to $\Hil$ by what we have just proved, so $|f\rangle\langle g|\in\Hil_\C$, thus \eqref{eq:tr-hrho-dec} and complex linearity give
\[
\tr\left(\hrho\,|f\rangle\langle g|\right)=\frac14\sum_{k=0}^3i^k\,q_\rho\left(f+i^kg,f+i^kg\right)=q_\rho(g,f),
\]
where the last equality is the polarization identity for the Hermitian sesquilinear form $q_\rho$, antilinear in its first argument.
\end{proof}

We conclude this subsection with the following remark.

\begin{remark}[Consistency of $\tr(\hrho\,\cdot\,)$]\label{rem:tr-hrho-consistent}
For $D\in\Hil_+$, the linear functional \eqref{eq:tr-hrho} agrees with the quantity $\tr(\hrho D)$ of \cref{ssec:A_forms}, defined for self-adjoint operators bounded below.

Indeed, let $D=\sum_{j\geq1}\nu_j(D)P_{\psi_j}$ be a spectral decomposition, and keep only the terms with $\nu_j(D)>0$, so that $\psi_j\in\fdz$. By \eqref{eq:trH1} and \eqref{eq:normH+},
\[
\sum_{j:\,\nu_j(D)>0}\nu_j(D)\|\psi_j\|_{\fdz}^2=\tr D+\tr(\Hz D)=\|D\|_\Hil<\infty ,
\]
so \eqref{eq:tr-hrho-dec} applies and gives $\tr(\hrho D)=\sum_{j\geq1}\nu_j(D)\,q_\rho(\psi_j,\psi_j)$. Since $q_{\hrho}=q_\rho$ by \cref{lem:hrho}\ref{it:hrho-op}, this is the series that defines $\tr(\hrho D)$ in \cref{ssec:A_forms}.

In particular, Ky Fan's minimum principle (\cref{lem:A_kyfan-min}) applies to $\tr(\hrho D)$ as given by \eqref{eq:tr-hrho}.
\end{remark}

\subsection{The Euler-Lagrange equations}\label{ssec:EL}

Since $\orb_\gamma$ is not convex, we cannot use affine variations, i.e.\ curves of the form $D+t(D'-D)$, to compute the Euler-Lagrange equations for the Kohn-Sham energy \eqref{eq:energy}. Instead we move along the orbit by conjugation with unitary operators.

\begin{lemma}[Variations along the orbit]\label{lem:orbit-variation}
Let $D\in\Hil$ and let $A$ be a bounded, finite-rank, self-adjoint operator with range contained in $\fdz$. For $\theta\in\R$ define $U_\theta:=e^{i\theta A}$ and $D(\theta):=U_\theta DU_\theta^*$. Then $D(\theta)\in\Hil$ for every $\theta$, $i[A,D],\ [A,[A,D]]\in\Hil$, and
\begin{equation}\label{eq:conj-variation}
\left\|D(\theta)-D-i\theta[A,D]+\frac{\theta^2}{2}[A,[A,D]]\right\|_\Hil=O\left(|\theta|^3\right)\qquad\text{as }\theta\to0 .
\end{equation}
If $D\geq0$, then $D(\theta)\geq0$ and $\spec D(\theta)=\spec D$; in particular, if $D\in\orb_\gamma$ then $D(\theta)\in\orb_\gamma$.
\end{lemma}

\begin{proof}
Since $A$ is self-adjoint and of finite rank, there is an orthonormal basis $(f_j)_{j\leq n}$ of $\operatorname{Ran}A$ consisting of eigenvectors, $Af_j=a_jf_j$ with $a_j\in\R\setminus\{0\}$, so that $A=\sum_{j=1}^na_jP_{f_j}$. Since $f_j=a_j^{-1}Af_j$, every $f_j$ lies in $\fdz$. Let $\mathcal A$ be the set of operators of the form $X=c+\sum_{j,k\leq n}c_{jk}|f_j\rangle\langle f_k|$ with $c,c_{jk}\in\C$; it is closed under (finite) linear combinations and composition, it contains $A$, $A^2$ and $U_\theta=1+\sum_{j=1}^n(e^{i\theta a_j}-1)P_{f_j}$, and its elements map $\fdz$ into itself. For $X\in\mathcal A$ we set
\[
\widetilde X:=(1+\Hz)^{1/2}XR=c+\sum_{j,k\leq n}c_{jk}\,\big|(1+\Hz)^{1/2}f_j\big\rangle\big\langle Rf_k\big| ,
\]
which is bounded, since $(1+\Hz)^{1/2}f_j\in L^2(\Omega)$; here we used $(1+\Hz)^{1/2}R=1$ and $\langle f_k,Ru\rangle=\langle Rf_k,u\rangle$ by the properties of $R$ (\cref{lem:R-S}). Furthermore, since $X$ maps $\fdz$ into itself and $R(1+\Hz)^{1/2}$ is the identity on $\fdz$, we have $R\widetilde X=XR$, hence also $\widetilde X^{\,*}R=RX^*$, and $\widetilde{XY}=\widetilde X\,\widetilde Y$ for $X,Y\in\mathcal A$. Writing $D=RTR$ with $T\in\sS_1$ self-adjoint, as in \cref{def:energy-space}, we obtain for all $X,Y\in\mathcal A$
\begin{equation}\label{eq:RK-identities}
XDY^*=XR\,T\,RY^*=R\,\widetilde X\,T\,\widetilde Y^{\,*}R .
\end{equation}

Applying \eqref{eq:RK-identities} with $X=Y=U_\theta$ gives $D(\theta)=R\,\widetilde U_\theta T\widetilde U_\theta^{\,*}R$, where $\widetilde U_\theta T\widetilde U_\theta^{\,*}$ is self-adjoint since $T$ is, and trace class by \eqref{eq:S1-ideal}. Hence $D(\theta)\in\Hil$.

Similarly, with $(X,Y)=(A,1),(1,A),(A,A),(A^2,1),(1,A^2)$, we obtain
\[
i[A,D]=R\,Z_1R,\qquad -\tfrac12[A,[A,D]]=ADA-\tfrac12A^2D-\tfrac12DA^2=R\,Z_2R,
\]
where
\[
Z_1:=i\big(\widetilde AT-T\widetilde A^{\,*}\big),\qquad Z_2:=\widetilde AT\widetilde A^{\,*}-\tfrac12\widetilde A^{\,2}T-\tfrac12T\big(\widetilde A^{\,2}\big)^*
\]
are self-adjoint and trace class. Hence, by \cref{def:energy-space}, $i[A,D]$ and $[A,[A,D]]$ belong to $\Hil$.

Now $e^{i\theta a}=1+i\theta a-\frac{\theta^2}2a^2+O(\theta^3)$ for each of the finitely many $a=a_j$, so setting
\[
F_\theta:=1+i\theta\widetilde A-\tfrac{\theta^2}2\widetilde A^{\,2},\qquad \widetilde E_\theta:=\sum_{j=1}^n\Big(e^{i\theta a_j}-1-i\theta a_j+\tfrac{\theta^2}2a_j^2\Big)\big|(1+\Hz)^{1/2}f_j\big\rangle\big\langle Rf_j\big| ,
\]
we obtain $\widetilde U_\theta=F_\theta+\widetilde E_\theta$,
with $\|\widetilde E_\theta\|=O(|\theta|^3)$ and $\|\widetilde U_\theta\|$, $\|F_\theta\|$ bounded for $|\theta|\leq1$. Multiplying, we obtain
\[
\widetilde U_\theta T\widetilde U_\theta^{\,*}=F_\theta TF_\theta^*+\widetilde E_\theta T\widetilde U_\theta^{\,*}+F_\theta T\widetilde E_\theta^{\,*},
\]
and by \eqref{eq:S1-ideal} the last two terms are $O(|\theta|^3)$ in $\sS_1$. The first term is a polynomial in $\theta$ of degree $4$ with coefficients in $\sS_1$:
\[
F_\theta TF_\theta^*=T+\theta Z_1+\theta^2Z_2+\theta^3\Big(\tfrac i2\widetilde A^{\,2}T\widetilde A^{\,*}-\tfrac i2\widetilde AT\big(\widetilde A^{\,2}\big)^*\Big)+\tfrac{\theta^4}4\widetilde A^{\,2}T\big(\widetilde A^{\,2}\big)^*.
\]
Therefore $\widetilde U_\theta T\widetilde U_\theta^{\,*}-T-\theta Z_1-\theta^2Z_2=O(|\theta|^3)$ in $\sS_1$. This operator is self-adjoint, and $R$ applied on both sides of it gives $D(\theta)-D-i\theta[A,D]+\frac{\theta^2}2[A,[A,D]]$; hence \eqref{eq:conj-variation} follows from the definition of $\|\cdot\|_\Hil$.

Finally, if $D\geq0$, then $D(\theta)\geq0$ and $\spec D(\theta)=\spec D$, since $D(\theta)$ is unitarily equivalent to $D$. Together with $D(\theta)\in\Hil$, this gives $D(\theta)\in\orb_\gamma$ whenever $D\in\orb_\gamma$.
\end{proof}

\begin{remark}
The curves of \cref{lem:orbit-variation} are the orbits of $D$ under the one-parameter unitary groups $\theta\mapsto e^{i\theta A}$ generated by finite-rank self-adjoint operators $A$, and $i[A,D]$ is the corresponding infinitesimal variation. To the best of our knowledge, it is not known whether $\orb_\gamma$ carries a natural manifold structure when $\gamma$ has infinite rank: in that case the differences $\gamma_j-\gamma_k$ accumulate at $0$, so that the map $A\mapsto i[A,D]$ is not expected to have closed range in $\Hil$. We shall not need such a structure: the family of curves of \cref{lem:orbit-variation} is all that the variational arguments of this paper require.
\end{remark}

\begin{lemma}[First variation]\label{lem:first-variation}
Let $D\in\Hil_+$ and let $J\ni\theta\mapsto D(\theta)\in\Hil_+$ be such that:
\begin{itemize}
  \item $J\subset\R$ is an interval containing $0$ (possibly as an endpoint);
  \item $D(0)=D$;
  \item there exists $B\in\Hil$ such that $\|D(\theta)-D-\theta B\|_\Hil=o(\theta)$ as $\theta\to0$, $\theta\in J$.
\end{itemize}
Then
\[
\EE(D(\theta))=\EE(D)+\theta\,\tr(\hrho B)+o(\theta)\qquad\text{as }\theta\to0,\ \theta\in J,
\]
where $\hrho$ is the mean-field operator of \cref{def:hrho} with $\rho=\rho_D$.
\end{lemma}

\begin{proof}
For convenience, let us write  $\rho_\theta:=\rho_{D(\theta)}$ and $\rho=\rho_D$.

The kinetic and external potential energies are restrictions to $\Hil_+$ of continuous linear functionals on $\Hil$, namely $A\mapsto\tr(\Hz A)$, by \cref{def:trH0}, and $A\mapsto\int_\Omega v\rho_A$, by \eqref{eq:rhoA} and H\"older's inequality as in the proof of \cref{lem:energy-basic}\ref{it:continuous}. Hence, by the third assumption on $D(\theta)$, their contribution to the expansion of $\EE(D(\theta))$ is simply $\theta\tr(\Hz B)+\theta\int_\Omega v\rho_B+o(\theta)$.

It remains to study the Hartree and exchange-correlation terms of the energy.

By linearity of the density and \eqref{eq:rhoA}, we have that $\rho_\theta\to\rho$ in $L^q$, for every  $1\leq q\leq\ps$. Define $g_\theta:=\theta^{-1}(\rho_\theta-\rho)$ for $\theta\in J$, $\theta\neq0$. By the third assumption on $D(\theta)$ and \eqref{eq:rhoA}, we have that $g_\theta=\rho_{\theta^{-1}(D(\theta)-D)}\to\rho_B$ in $L^q(\Omega)$ for every $1\leq q\leq\ps$.

\emph{Hartree term.} Since $w$ is real and even, $\Dc(f,h)=\Dc(h,f)$ for real-valued $f,h\in L^1\cap L^r$. Expanding $\Dc(\rho+\theta g_\theta,\rho+\theta g_\theta)$ therefore gives
\[
\EH(\rho_\theta)-\EH(\rho)=\theta\,\Dc(g_\theta,\rho)+\tfrac{\theta^2}2\,\Dc(g_\theta,g_\theta).
\]
Since $r<\ps$, we have $g_\theta\to\rho_B$ in $L^1\cap L^r$; in particular $\|g_\theta\|_{L^1\cap L^r}$ is bounded as $\theta\to0$. Therefore as $\theta\to0$, $\theta\in J$ the inequality \eqref{eq:w-holder} implies:
\[
\big|\Dc(g_\theta,\rho)-\Dc(\rho_B,\rho)\big|\leq C_w\|g_\theta-\rho_B\|_{L^1\cap L^r}\|\rho\|_{L^1\cap L^r}\longrightarrow0,\qquad\big|\Dc(g_\theta,g_\theta)\big|\leq C_w\|g_\theta\|_{L^1\cap L^r}^2=O(1).
\]
And since $\Dc(\rho_B,\rho)=\int_\Omega(w*\rho)\,\rho_B$, we conclude that
\[
\EH(\rho_\theta)=\EH(\rho)+\theta\int_\Omega(w*\rho)\,\rho_B+o(\theta).
\]

\emph{Exchange-correlation term.} We show that
\begin{equation}\label{eq:xc-first-var}
\int_\Omega|Q_\theta|\longrightarrow0\quad\text{as }\theta\to0,\ \theta\in J,\qquad\text{where}\quad Q_\theta:=\frac{\Gxc(\rho_\theta)-\Gxc(\rho)}{\theta}-\gxc(\rho)\rho_B ,
\end{equation}
which gives $\Exc(\rho_\theta)=\Exc(\rho)+\theta\int_\Omega\gxc(\rho)\rho_B+o(\theta)$. It suffices to show that every sequence $\theta_n\to0$ in $J\setminus\{0\}$ has a subsequence along which \eqref{eq:xc-first-var} holds. Fix such a sequence and write $\rho_n:=\rho_{\theta_n}$, $g_n:=g_{\theta_n}$ and $Q_n:=Q_{\theta_n}$. Set $q_\pm:=\frac{\ps}{\ps-\beta_\pm}$, so that $q_\pm\in(1,\ps]$ since $\beta_\pm\in(0,\ps-1]$. Then $\rho_n\to\rho$ in $L^{\ps}$ and $g_n\to\rho_B$ in $L^{q_\pm}$, and after passing to a subsequence we may assume that $\rho_n\to\rho$ and $g_n\to\rho_B$ almost everywhere.

Fix $x\in\Omega$. By the mean value theorem there is $\xi_n(x)$ between $\rho(x)$ and $\rho_n(x)$ such that $\Gxc(\rho_n(x))-\Gxc(\rho(x))=\gxc(\xi_n(x))\big(\rho_n(x)-\rho(x)\big)$, that is,
\[
Q_n(x)=\gxc(\xi_n(x))\,g_n(x)-\gxc(\rho(x))\,\rho_B(x).
\]
Since $Q_n$ is measurable and we only use pointwise bounds on $\xi_n$, no measurability of $\xi_n$ in $x$ is needed. Almost everywhere, $\xi_n\to\rho$ and $g_n\to\rho_B$, so $Q_n\to0$ by the continuity of $\gxc$.

To dominate $Q_n$, we use \ref{A:g}, the bound $0\leq\xi_n\leq\rho+\rho_n$, and Young's inequality $a^{\beta_\pm}b\leq\frac{\beta_\pm}{\ps}a^{\ps}+\frac{\ps-\beta_\pm}{\ps}b^{q_\pm}\leq a^{\ps}+b^{q_\pm}$ for $a,b\geq0$:
\[
|Q_n|\leq\Cxc\sum_\pm\Big((\rho+\rho_n)^{\beta_\pm}|g_n|+\rho^{\beta_\pm}|\rho_B|\Big)\leq H_n:=\Cxc\sum_\pm\Big((\rho+\rho_n)^{\ps}+|g_n|^{q_\pm}+\rho^{\ps}+|\rho_B|^{q_\pm}\Big).
\]
Almost everywhere, $H_n\to H:=\Cxc\sum_\pm\big((2\rho)^{\ps}+2|\rho_B|^{q_\pm}+\rho^{\ps}\big)$, and $\int_\Omega H_n\to\int_\Omega H<\infty$, since $\|\rho+\rho_n\|_{\ps}\to\|2\rho\|_{\ps}$ and $\|g_n\|_{q_\pm}\to\|\rho_B\|_{q_\pm}$. The generalized dominated convergence theorem then gives $\int_\Omega|Q_n|\to0$, that is, \eqref{eq:xc-first-var} along the subsequence.

Adding the four contributions, and recalling \eqref{eq:tr-hrho}, gives the claim.
\end{proof}

We now give the proof of \cref{prop:EL}.

\begin{proof}[Proof of \cref{prop:EL}]
We break the proof in several steps.

\emph{Step 1: the commutation relation \eqref{eq:commute}.} Let $f,g\in\fdz$ and set $X:=|f\rangle\langle g|$. The operators
\[
A_1:=X+X^*,\qquad A_2:=i(X-X^*)
\]
are self-adjoint, of finite rank, and have range in $\operatorname{span}\{f,g\}\subset\fdz$. For $m=1,2$ and $\theta\in\R$ let $D_m(\theta):=e^{i\theta A_m}De^{-i\theta A_m}$. By \cref{lem:orbit-variation}, $D_m(\theta)\in\orb_\gamma$ for every $\theta\in\R$, and
\[
\|D_m(\theta)-D-\theta\,i[A_m,D]\|_\Hil=O(\theta^2).
\]
Since $D$ minimizes $\EE$ on $\orb_\gamma$, \cref{lem:first-variation} with $J=\R$ gives
\[
0\leq\EE(D_m(\theta))-\EE(D)=\theta\,\tr\big(\hrho\,i[A_m,D]\big)+o(\theta)\qquad(\theta\to0),
\]
and since $\theta$ takes both signs, $\tr(\hrho\,i[A_m,D])=0$ for $m=1,2$.

Since $D$ maps $L^2(\Omega)$ into $\fdz$, the operators
\[
i[X,D]=i\big(|f\rangle\langle Dg|-|Df\rangle\langle g|\big),\qquad i[X^*,D]=i\big(|g\rangle\langle Df|-|Dg\rangle\langle f|\big)
\]
belong to $\Hil_\C$ by \cref{lem:hrho}\ref{it:hrho-trace}. Set $a:=\tr(\hrho\,i[X,D])\in\C$ and $b:=\tr(\hrho\,i[X^*,D])\in \C$. Since $i[A_1,D]=i[X,D]+i[X^*,D]$ and $i[A_2,D]=i\big(i[X,D]-i[X^*,D]\big)$, applying $\tr(\hrho\cdot)$ on both sides of these equalities, we obtain by complex linearity that $a+b=0$ and $i(a-b)=0$, hence $a=0$. By \eqref{eq:tr-hrho-ketbra},
\[
0=a=i\tr\big(\hrho|f\rangle\langle Dg|-\hrho|Df\rangle\langle g|\big)=i\big(q_\rho(Dg,f)-q_\rho(g,Df)\big),
\]
which is \eqref{eq:commute}.

\emph{Step 2: the eigenspaces of $D$ are invariant under $\hrho$.} Let $\eta>0$ be an eigenvalue of $D$, let $E_\eta:=\ker(D-\eta)$, and let $\Pi_\eta$ be the orthogonal projection onto $E_\eta$. Since $D$ is compact and $\eta\neq0$, $E_\eta$ is finite-dimensional. Moreover $E_\eta\subset\fdz$, since every $f\in E_\eta$ satisfies $f=\eta^{-1}Df$ and $D$ maps $L^2(\Omega)$ into $\fdz$.

We first observe that $D-\eta$ is invertible on $E_\eta^\perp$. Indeed, since $D$ is self-adjoint and $DE_\eta\subset E_\eta$, also $DE_\eta^\perp\subset E_\eta^\perp$, and the restriction $D_\perp$ of $D$ to $E_\eta^\perp$ is a compact self-adjoint operator on $E_\eta^\perp$. By construction $\eta$ is not an eigenvalue of $D_\perp$, and since $\eta\neq0$, the Fredholm alternative shows that $D_\perp-\eta$ is a bijection of $E_\eta^\perp$ onto itself.

Now let $f\in E_\eta$ and $g\in\fdz$, and write $g=\Pi_\eta g+g_\perp$ with $g_\perp:=g-\Pi_\eta g$. Since $\Pi_\eta g\in E_\eta\subset\fdz$, also $g_\perp\in\fdz\cap E_\eta^\perp$. Let $z\in E_\eta^\perp$ be such that $(D-\eta)z=g_\perp$. Then $z=\eta^{-1}(Dz-g_\perp)\in\fdz$, because $Dz\in\fdz$ and $g_\perp\in\fdz$. By \eqref{eq:commute} and $Df=\eta f$,
\[
q_\rho(g_\perp,f)=q_\rho\big((D-\eta)z,f\big)=q_\rho(z,Df)-\eta\,q_\rho(z,f)=0 .
\]
Hence, if $(\chi_l)_{l\leq L}$ is an orthonormal basis of $E_\eta$,
\[
q_\rho(g,f)=q_\rho(\Pi_\eta g,f)=\sum_{l\leq L}\overline{\langle\chi_l,g\rangle}\,q_\rho(\chi_l,f)=\langle g,u_f\rangle,\qquad u_f:=\sum_{l\leq L}q_\rho(\chi_l,f)\,\chi_l\in E_\eta .
\]
Since $g\in\fdz$ is arbitrary, \eqref{eq:hrho-domain} gives $f\in\dom(\hrho)$ and $\hrho f=u_f\in E_\eta$.
Thus $E_\eta\subset\dom(\hrho)$ and $\hrho E_\eta\subset E_\eta$. Finally, $\langle g,\hrho f\rangle=q_\rho(g,f)$ for all $f,g\in E_\eta$, and $q_\rho$ is Hermitian, so the restriction of $\hrho$ to $E_\eta$ is a Hermitian operator on the finite-dimensional space $E_\eta$.

\emph{Step 3: construction of the state.} For every eigenvalue $\eta>0$ of $D$, choose an orthonormal basis of $E_\eta$ consisting of eigenvectors of the restriction of $\hrho$ to $E_\eta$, ordered by nondecreasing eigenvalues. Such a basis exists since, by Step 2, the restriction of $\hrho$ to $E_\eta$ is a Hermitian operator on a finite-dimensional space. Listing the eigenvalues $\eta$ in decreasing order, and since $\spec D=\gamma$, we obtain orthonormal vectors $\phi_j$, for the $j$ with $\gamma_j>0$, such that
\[
D\phi_j=\gamma_j\phi_j,\qquad\hrho\phi_j=\kappa_j\phi_j,\qquad\kappa_j\in\R,
\]
and $\kappa_j\leq\kappa_{j+1}$ whenever $\gamma_j=\gamma_{j+1}>0$. If $\rk(\gamma)<\infty$, we complete them by an arbitrary orthonormal family in $\ker D$, which is infinite-dimensional. Since $\sum_{j:\gamma_j=\eta}P_{\phi_j}=\Pi_\eta$ for every $\eta$ (\cref{ssec:dm}), we have $D_\Phi=D$, and by \cref{cor:states-energy}\ref{it:H-to-state}, $\Phi=(\phi_j)_{j\geq1}$ is a state with occupation sequence $\gamma$. By construction it solves \eqref{eq:sKS}.
\end{proof}

\begin{remark}
\Cref{prop:EL} explains how the stationary Kohn-Sham equations \eqref{eq:sKS} arise from the minimization, and why the Lagrange multipliers form a \emph{diagonal} matrix. If one formally derives the Euler-Lagrange equations by the Lagrange multiplier rule for the constraints $\langle\phi_i,\phi_j\rangle=\delta_{ij}$, one finds $\gamma_j\hrho\phi_j=\sum_{k\geq1}\Theta_{jk}\phi_k$, with $\Theta$ a Hermitian matrix. For $j,k$ with $\gamma_j,\gamma_k>0$, pairing with $\phi_k$ and using the symmetry of $\hrho$ gives $\left(\gamma_j^{-1}-\gamma_k^{-1}\right)\Theta_{jk}=0$, so that $\Theta$ is automatically diagonal across different occupations; within blocks of equal occupations, it can be diagonalized by a unitary change of orbitals, which does not change $D$. The proof above is a rigorous version of this computation, which avoids the Lagrange multiplier rule for infinitely many constraints.
\end{remark}

\section{Proof: the existence theorem}\label{sec:bounded}

In this section \ref{H:sob}, \ref{H:cpt} and \ref{A:v}, \ref{A:w}, \ref{A:g} are assumed.

\begin{proof}[Proof of \cref{thm:bounded}]
We break the proof into four steps.

\emph{Step 1: $\orb_\gamma\neq\emptyset$ if and only if \eqref{eq:weyl-assumption} holds.} Let $\mu_j=\lambda_j(\Hz)$ and $(e_j)_{j\geq1}$ be the eigenvalues and an orthonormal basis of eigenvectors of $\Hz$ (see the discussion in \cref{ssec:H0} or \cref{thm:A_compact-resolvent}). If $\Phi$ is a state with occupation sequence $\gamma$, then, by Ky Fan's minimum principle (\cref{lem:A_kyfan-min}\ref{it:kfmin-weighted}), $\sum_{j\geq1}\gamma_j\mu_j\leq\Tk(\Phi)<\infty$.

Conversely, if $\sum_{j\geq1}\gamma_j\mu_j<\infty$, the eigenvectors $(e_j)_{j\geq1}$ form a state with occupation sequence $\gamma$, since $e_j\in\dom(\Hz)\subset\fdz$ and $\qz(e_j)=\langle e_j,\Hz e_j\rangle=\mu_j$, so that $\Tk\big((e_j)_{j\geq1}\big)=\sum_{j\geq1}\gamma_j\mu_j<\infty$. By \cref{cor:states-energy}, $\sum_{j\geq1}\gamma_jP_{e_j}\in\orb_\gamma$.

\emph{Step 2: existence of minimizers.} From now on we assume \eqref{eq:weyl-assumption}. Let $\mathcal X$ be either $\orb_\gamma$ or $\hull^=_\gamma$. Both sets are nonempty, since $\orb_\gamma\subset\hull^=_\gamma$, and both are contained in $\{D\in\Hil_+:\ \tr D=N\}$. Hence, by \cref{lem:energy-basic}\ref{it:coercive}, we have that $\EE\geq-C_\EE(N)$ on $\mathcal X$, so that the infimum of $\EE$ on $\mathcal X$ is finite, and that every minimizing sequence $(D_n)_{n\geq1}\subset\mathcal X$ is bounded in $\Hil$. By \cref{lem:Hil-wstar}\ref{it:Hil-compact}, after extraction of a subsequence, $D_n\wsto D$ in $\Hil$ for some $D\in\Hil$, and $D\in\Hil_+$ by \cref{lem:Hil-wstar}\ref{it:Hplus-closed}. By \cref{lem:rellich}, $\tr D=\lim_n\tr D_n=N$.

We claim that $D\in\mathcal X$. If $\mathcal X=\orb_\gamma$, this follows from \cref{lem:hull-basic}\ref{it:hull-return}, since $\spec D_n=\gamma$ for every $n$ and $\tr D=N$. If $\mathcal X=\hull^=_\gamma$, then $D\in\hull_\gamma$ by \cref{lem:hull-basic}\ref{it:hull-closed}, and $\tr D=N$, so $D\in\hull^=_\gamma$. By \cref{lem:energy-basic}\ref{it:wlsc}, $\EE(D)\leq\liminf_n\EE(D_n)=\inf_{\mathcal X}\EE$, hence $D$ is a minimizer of $\EE$ on $\mathcal X$, and $\EE(D_n)\to\EE(D)$.

\emph{Step 3: convergence of minimizing sequences in $\Hil$.} We now show that $D_n\to D$ in $\Hil$. Write $\rho_n:=\rho_{D_n}$ and $\rho:=\rho_D$, so that
\[
\EE(D_n)=\Tk(D_n)+\Eext(\rho_n)+\EH(\rho_n)+\Exc(\rho_n),\qquad\EE(D)=\Tk(D)+\Eext(\rho)+\EH(\rho)+\Exc(\rho).
\]
By \cref{lem:energy-basic}\ref{it:wlsc} and its proof, $\liminf_n\Tk(D_n)\geq\Tk(D)$. By \cref{rem:energy_more}, whose argument for the external potential and Hartree terms does not use the condition $\beta_+<\ps-1$,
\[
\Eext(\rho_n)\to\Eext(\rho),\qquad\EH(\rho_n)\to\EH(\rho).
\]
For the exchange-correlation term there are two cases. If $\beta_+<\ps-1$, then $\Exc(\rho_n)\to\Exc(\rho)$ by \cref{rem:energy_more}. Otherwise $\beta_+=\ps-1>1-\frac1{\ps}$, so we are in the defocusing case $\gxc\geq0$, and, after extraction of a further subsequence, Fatou's lemma gives $\liminf_n\Exc(\rho_n)\geq\Exc(\rho)$, as in the proof of \cref{lem:energy-basic}\ref{it:wlsc}. In both cases $\liminf_n\Exc(\rho_n)\geq\Exc(\rho)$.

Since $\EE(D_n)\to\EE(D)$ by Step 2, we obtain
\[
\Tk(D_n)+\Exc(\rho_n)=\EE(D_n)-\Eext(\rho_n)-\EH(\rho_n)\longrightarrow\Tk(D)+\Exc(\rho),
\]
and therefore
\[
\limsup_n\Tk(D_n)\leq\lim_n\big(\Tk(D_n)+\Exc(\rho_n)\big)-\liminf_n\Exc(\rho_n)\leq\Tk(D).
\]
Together with $\liminf_n\Tk(D_n)\geq\Tk(D)$, this gives $\Tk(D_n)\to\Tk(D)$.

Write $D_n=RT_nR$ and $D=RTR$. Since $D_n,D\in\Hil_+$, we have $T_n,T\geq0$ (see the comments after \cref{def:energy-space}), so that $\|D_n\|_\Hil=\|T_n\|_{\sS_1}=\tr T_n$, and similarly for $D$. Hence, by \eqref{eq:normH+} and $\tr D_n=N=\tr D$,
\[
\tr T_n=\tr D_n+\Tk(D_n)\longrightarrow\tr D+\Tk(D)=\tr T .
\]
Since moreover $T_n\wsto T$ in $\sS_1$, by definition of weak-$\star$ convergence in $\Hil$, \cref{it:S1-scheffe} in \cref{ssec:trace_class_ops} gives $\|D_n-D\|_\Hil=\|T_n-T\|_{\sS_1}\to0$.

Steps 2 and 3 prove the existence and compactness statements in \cref{thm:bounded}\ref{it:bounded-orbit} and \cref{thm:bounded}\ref{it:bounded-hull}.

\emph{Step 4: the Kohn-Sham equations.} By \cref{prop:EL}, every minimizer of $I(\gamma)$ is of the form $D_\Phi$ for a state $\Phi$ which solves \eqref{eq:sKS}.
\end{proof}

\begin{remark}
The argument shows more: under \ref{H:cpt}, $\EE$ attains its infimum on every nonempty set $\mathcal X\subset\Hil_+$ on which the trace is bounded and which is sequentially closed for the convergence ``$D_n\wsto D$ in $\Hil$ and $D_n\to D$ in $\sS_1$''; the orbit is such a set because the spectrum is continuous in $\sS_1$.
\end{remark}

\section{Proof: Aufbau estimate for the orbit}\label{sec:aufbau}

In this section \ref{H:sob} and \ref{A:v}, \ref{A:w}, \ref{A:g}, \ref{A:g1} are always assumed, so for convenience, they will not appear in the upcoming statements.

Throughout, $D=D_\Phi\in\orb_\gamma$ is a minimizer of $I(\gamma)$, $\rho=\rho_D$, and the orbitals $\phi_j$ and the orbital energies $\kappa_j$ are chosen as in \cref{prop:EL}; in particular, $\kappa_j\leq\kappa_{j+1}$ whenever $\gamma_j=\gamma_{j+1}>0$.

As usual, we write $q_\rho$ for the form of $\hrho$ and abbreviate $q_\rho(f)=q_\rho(f,f)$. We recall that $q_\rho(f,g)=\langle f,\hrho g\rangle$ when $f\in\fdz$ and $g\in\dom(\hrho)$ (see \cref{lem:hrho}).

\subsection{Second variation along a rotation}

The Aufbau estimate for the orbit is a consequence of the second-order expansion of the energy along a \emph{rotation} of one occupied orbital $\phi_j$ towards a direction $\psi\in\fdz$ orthogonal to it. We formulate the computation once, in a form that applies both to rotations towards unoccupied directions, that is, $\psi\in\ker D\cap\fdz$ (\cref{lem:aufbau}), and to rotations between two occupied orbitals, that is, $\psi=\phi_k$ with $\gamma_k>0$ (\cref{cor:order}).

\begin{lemma}[Second variation]\label{lem:second-variation}
Let $\phi,\psi\in\fdz$ be orthonormal, $a>0$ and $\kappa\in\R$, and for $\theta,\alpha\in\R$ define
\[
u_{\theta,\alpha}:=\cos\theta\,\phi+\sin\theta\,e^{i\alpha}\psi,\qquad \text{and}\qquad D_{\theta,\alpha}:=D+a\left(P_{u_{\theta,\alpha}}-P_\phi\right).
\]
Assume that:
\begin{enumerate}[label=(\alph*)]
\item\label{it:sv-a} $\phi\in\dom(\hrho)$ and $\hrho\phi=\kappa\phi$;
\item\label{it:sv-b} $D_{\theta,\alpha}\in\orb_\gamma$ for all $\theta,\alpha\in\R$;
\item\label{it:sv-c} $a|\phi|^2\leq\rho$ and $a|u_{\theta,\alpha}|^2\leq\rho_{D_{\theta,\alpha}}$ almost everywhere, for all $\theta,\alpha\in\R$.
\end{enumerate}
Then the right-hand side below is well defined, and
\begin{equation}\label{eq:second-variation}
q_\rho(\psi)\ \geq\ \kappa-a\left[\,\XH(\phi,\psi)+\Xxc(\phi,\psi)\right].
\end{equation}
\end{lemma}

We can make some comments.
\begin{itemize}
    \item As observed at the beginning of \cref{ssec:EL}, it is not possible to consider affine perturbations on the orbit $\orb_\gamma$, as $\orb_\gamma$ is not convex. There, first-order variations were obtained by unitary conjugation (\cref{lem:orbit-variation}). Here, for the second variation, the perturbation $D_{\theta,\alpha}$ moves the orbital $\phi$ within the plane $\operatorname{span}\{\phi,\psi\}$: the parameter $\theta$ is a rotation angle, and $\alpha$ fixes the relative phase of $\psi$, a gauge degree of freedom which we average out at the end of the proof.
        However, we note that for general $\phi$, $\psi$ and $a$, the operator $D_{\theta,\alpha}$ need not lie on $\orb_\gamma$, which is why \ref{it:sv-b} is an assumption; in the two applications below, \cref{lem:aufbau,cor:order}, $D_{\theta,\alpha}$ is a unitary conjugate of $D$ (see \eqref{eq:rotation} below), and \ref{it:sv-b} holds.
  \item The first term of the correction, $\XH(\phi,\psi)$, is the transition Hartree energy of $\phi$ and $\psi$, that is, the Coulomb form evaluated on the transition density $\bar\phi\psi$ (\cref{def:transition}), and it measures how much the Hartree term penalizes the rotation of $\phi$ towards $\psi$.
  \item The second term of the correction, $\Xxc(\phi,\psi)$, is the transition exchange-correlation energy (\cref{def:transition-xc}). It has the sign of $\gxc'$: if $\gxc'\geq0$, that is, if $\Gxc$ is convex, the exchange-correlation energy also penalizes the rotation; if $\gxc'\leq0$, that is, if $\Gxc$ is concave, it favors it.
  \item Both corrections are multiplied by the weight $a$ (an occupation number, or a difference of two, in the applications below), which is the essential feature: the correction is small when $a$ is small, that is, for orbitals with small occupation numbers (\cref{lem:aufbau}), or for pairs of orbitals with close occupation numbers (\cref{cor:order}).
\end{itemize}

\begin{proof}
Throughout, $\alpha\in\R$ is fixed, and since we let $\theta\to0$ in the end, we may assume $|\theta|\leq1$.

\emph{Step 1: the right-hand side of \eqref{eq:second-variation} is well defined.} The transition Hartree energy $\XH(\phi,\psi)$ is well defined by \cref{def:transition}, and the transition exchange-correlation energy $\Xxc(\phi,\psi)$ is well defined by \cref{def:transition-xc}, which applies with $c=a^{-1}$ by \ref{it:sv-c}.

\emph{Step 2: preliminary estimates.} For convenience, let us write $u:=u_{\theta,\alpha}$, $D(\theta):=D_{\theta,\alpha}$, and define
\[
\delta:=\rho_{D(\theta)}-\rho=a\big(|u|^2-|\phi|^2\big),\qquad \zeta:=\bar\phi\psi,\qquad f:=\re\big(e^{i\alpha}\zeta\big).
\]
Since $|u|^2=\cos^2\theta\,|\phi|^2+\sin^2\theta\,|\psi|^2+2\sin\theta\cos\theta\,f$,
\begin{equation}\label{eq:sv-delta}
\delta=a\sin^2\theta\big(|\psi|^2-|\phi|^2\big)+2a\sin\theta\cos\theta\,f.
\end{equation}
We set $\omega:=\rho+|\phi|^2+|\psi|^2$. We have $\rho\in L^1\cap L^{\ps}$ by \eqref{eq:rhoD}, and $|\phi|^2,|\psi|^2\in L^1\cap L^{\ps}$, since $\phi,\psi\in L^2\cap L^{2\ps}$ by \eqref{eq:H-sobolev}. Hence $\omega\in L^1\cap L^{\ps}$, and $\omega\in L^q$ for every $q\in[1,\ps]$ by interpolation with H\"older's inequality.

Moreover $|f|\leq|\phi||\psi|\leq \omega$, and $|u|\leq|\phi|+|\psi|$. Since $u-\phi=(\cos\theta-1)\phi+\sin\theta\,e^{i\alpha}\psi$, and $|1-\cos\theta|\leq|\theta|$, $|\sin\theta|\leq|\theta|$, we also have $|u-\phi|\leq|\theta|\,(|\phi|+|\psi|)$. Using the fact that $(|\phi|+|\psi|)^2\leq2(|\phi|^2+|\psi|^2)\leq2\omega$, we obtain
\begin{equation}\label{eq:sv-delta-bound}
|\delta|=a\big||u|^2-|\phi|^2\big|\leq a\big(|u|+|\phi|\big)|u-\phi|\leq2a|\theta|\,(|\phi|+|\psi|)^2\leq4a|\theta|\,\omega .
\end{equation}

\emph{Step 3: energy difference.} Let $B:=D(\theta)-D=a\,P_u-a\,P_\phi$, which is of the form in the second part of \cref{lem:hrho}\ref{it:hrho-trace}, with $\tau_1=a$, $f_1=u$, $\tau_2=-a$, $f_2=\phi$, since $u,\phi\in\fdz$. Hence $B\in\Hil$, $\rho_B=\delta$, and, by \eqref{eq:tr-hrho-dec},
\begin{equation}\label{eq:sv-trB}
\tr(\hrho B)=a\,q_\rho(u)-a\,q_\rho(\phi).
\end{equation}

We split the energy into its linear part, $\tr(\Hz\,\cdot\,)+\int_\Omega v\,\rho_{(\cdot)}$, which is linear on $\Hil$ by \eqref{eq:trH0-linear}, and its nonlinear part $\EH+\Exc$, which depends only on the density. Since $V_\rho=v+w*\rho+\gxc(\rho)$, \eqref{eq:tr-hrho} reads
\[
\tr(\hrho B)=\tr(\Hz B)+\int_\Omega v\,\delta+\int_\Omega(w*\rho)\,\delta+\int_\Omega\gxc(\rho)\,\delta.
\]
The last two integrals are finite: the first by \eqref{eq:w-bilinear}, and the second since $|\gxc(\rho)\delta|\leq4a\Cxc\sum_\pm \omega^{\beta_\pm+1}$ by \ref{A:g} and \eqref{eq:sv-delta-bound}. Subtracting $\tr(\hrho B)$ from $\EE(D(\theta))-\EE(D)$, the linear terms of the energy cancel, and we obtain
\[
\EE(D(\theta))-\EE(D)-\tr(\hrho B)=\Big[\EH(\rho+\delta)-\EH(\rho)-\int_\Omega(w*\rho)\,\delta\Big]+\int_\Omega\Big[\Gxc(\rho+\delta)-\Gxc(\rho)-\gxc(\rho)\,\delta\Big].
\]
Since $\EH(f)=\frac12\Dc(f,f)$ and $\Dc$ is symmetric on real-valued functions, the first bracket equals $\frac12\Dc(\delta,\delta)$. Therefore, defining $R_\theta:=\Gxc(\rho+\delta)-\Gxc(\rho)-\gxc(\rho)\delta$, we obtain
\begin{equation}\label{eq:sv-identity}
\EE(D(\theta))-\EE(D)=\tr\left(\hrho\left(D(\theta)-D\right)\right)+\tfrac12\Dc(\delta,\delta)+\int_\Omega R_\theta,
\end{equation}
where $R_\theta\in L^1$, since $\Gxc(\rho),\Gxc(\rho+\delta)\in L^1$ by \eqref{eq:Gxc-pointwise}, as $\rho+\delta=\rho_{D(\theta)}$ and $\rho,\rho_{D(\theta)}\in L^1\cap L^{\ps}$ by \eqref{eq:rhoD}.

By \ref{it:sv-a} and \cref{lem:hrho}\ref{it:hrho-op}, $q_\rho(\phi)=\langle\phi,\hrho\phi\rangle=\kappa\|\phi\|_2^2=\kappa$, so that \eqref{eq:sv-trB} becomes
\[
\tr\left(\hrho(D(\theta)-D)\right)=a\left(q_\rho(u)-\kappa\right).
\]
Moreover, the Hermitian symmetry of $q_\rho$, \ref{it:sv-a} and the orthogonality of $\phi$ and $\psi$ give
\[
q_\rho(\phi,e^{i\alpha}\psi)=\overline{q_\rho(e^{i\alpha}\psi,\phi)}=\overline{\langle e^{i\alpha}\psi,\hrho\phi\rangle}=\kappa\,\overline{\langle e^{i\alpha}\psi,\phi\rangle}=0.
\]
Expanding $q_\rho(u)$ by sesquilinearity we obtain
\[
q_\rho(u)=\cos^2\theta\,\kappa+\sin^2\theta\,q_\rho(\psi)+2\sin\theta\cos\theta\,\re q_\rho(\phi,e^{i\alpha}\psi)=\cos^2\theta\,\kappa+\sin^2\theta\,q_\rho(\psi),
\]
and therefore
\begin{equation}\label{eq:sv-identity2}
\EE(D(\theta))-\EE(D)=a\sin^2\theta\left(q_\rho(\psi)-\kappa\right)+\tfrac12\Dc(\delta,\delta)+\int_\Omega R_\theta .
\end{equation}
We now expand the last two terms as $\theta\to 0$.

\emph{Step 4: the Hartree term.} Let $k:=|\psi|^2-|\phi|^2$, so that $\delta=2a\sin\theta\cos\theta\,f+a\sin^2\theta\,k$ by \eqref{eq:sv-delta}. Since $|f|\leq \omega$ and $|k|\leq \omega$, and $\omega\in L^1\cap L^r$, as $r\in[1,\ps]$, the functions $f$ and $k$ are real valued and belong to $L^1\cap L^r$. Since $\Dc$ is a continuous symmetric bilinear form on real-valued functions in $L^1\cap L^r$, by \eqref{eq:w-holder}, we obtain
\[
\tfrac12\Dc(\delta,\delta)=2a^2\sin^2\theta\cos^2\theta\,\Dc(f,f)+2a^2\sin^3\theta\cos\theta\,\Dc(f,k)+\tfrac12a^2\sin^4\theta\,\Dc(k,k)=2a^2\theta^2\,\Dc(f,f)+O(\theta^3).
\]

\emph{Step 5: the exchange-correlation term.} We claim that
\begin{equation}\label{eq:G-second}
\lim_{\theta\to0}\frac1{\theta^2}\int_\Omega R_\theta=2a^2\int_{\{\rho>0\}}\gxc'(\rho)f^2 .
\end{equation}

The set $\{\rho=0\}$ does not contribute to the limit. Indeed, if $\rho=0$ then $\phi=0$ by \ref{it:sv-c}, hence $f=0$ and $\delta=a\sin^2\theta|\psi|^2$. Since $\Gxc(0)=\gxc(0)=0$ we have $R_\theta=\Gxc(\delta)=\int_0^\delta\gxc(s)\dd s$, and since $0\leq\delta\leq a\theta^2\omega$, as $\sin^2\theta\leq\theta^2$ and $|\psi|^2\leq \omega$, \ref{A:g} gives
\[
|R_\theta|\leq\int_0^\delta|\gxc(s)|\dd s\leq\Cxc\sum_\pm\delta^{\beta_\pm+1}\leq\Cxc\sum_\pm(a\theta^2)^{\beta_\pm+1}\omega^{\beta_\pm+1}\qquad\text{on }\{\rho=0\}.
\]
Integrating, since $\omega^{\beta_\pm+1}\in L^1$ and $|\theta|\leq1$, we obtain $\int_{\{\rho=0\}}|R_\theta|=O\big(\theta^{2\beta_-+2}\big)=o(\theta^2)$, as $\beta_->0$.

On the set $\{\rho>0\}$, we write $\theta^{-2}R_\theta$ as an integral over a segment and apply the dominated convergence theorem. By \ref{A:g1}, $\gxc\in C^1((0,\infty))$ and
\begin{equation}\label{eq:g1-pointwise}
|\gxc'(s)|\leq\Cxc\sum_\pm s^{\beta_\pm-1}\qquad\text{for }s>0.
\end{equation}
Write $\rho_\theta:=\rho_{D(\theta)}=\rho+\delta$, and for $t\in[0,1]$ let $\xi_t:=\rho+t\delta=(1-t)\rho+t\rho_\theta$, which satisfies $\xi_t\geq(1-t)\rho>0$ for $t<1$. Hence the segments between $\rho$ and $\xi_t$, $t<1$, lie in $(0,\infty)$, where $\gxc$ is of class $C^1$, and the fundamental theorem of calculus and Fubini's theorem give Taylor's formula with integral remainder:
\[
R_\theta=\int_0^1\big(\gxc(\xi_t)-\gxc(\rho)\big)\delta\dd t=\delta^2\int_0^1(1-t)\,\gxc'(\xi_t)\dd t ,
\]
where the integrand is bounded in $t$: by \eqref{eq:g1-pointwise}, $(1-t)|\gxc'(\xi_t)|\leq\Cxc\sum_\pm(1-t)\,\xi_t^{\beta_\pm-1}$, and $(1-t)\,\xi_t^{\beta-1}$ is at most $\max\{\rho,\rho_\theta\}^{\beta-1}$ if $\beta\geq1$, and at most $(1-t)^{\beta}\rho^{\beta-1}\leq\rho^{\beta-1}$ if $\beta<1$, since $\xi_t\geq(1-t)\rho$.

Therefore, setting
\[
F_\theta(x,t):=\theta^{-2}\delta^2(1-t)\,\gxc'(\xi_t),\qquad F_0(x,t):=4a^2f^2(1-t)\,\gxc'(\rho),
\]
for $x\in\{\rho>0\}$ and $t\in(0,1)$, we have
\[
\frac1{\theta^2}\int_{\{\rho>0\}}R_\theta=\int_{\{\rho>0\}}\int_0^1F_\theta\dd t\dd x,\qquad 2a^2\int_{\{\rho>0\}}\gxc'(\rho)f^2=\int_{\{\rho>0\}}\int_0^1F_0\dd t\dd x .
\]
Thus \eqref{eq:G-second} follows once we prove that $F_\theta\to F_0$ pointwise on $\{\rho>0\}\times(0,1)$, and that $|F_\theta|$ is bounded there by an integrable function independent of $\theta$.

The pointwise convergence is immediate. As $\theta\to0$, \eqref{eq:sv-delta} gives $\theta^{-2}\delta^2\to4a^2f^2$. Moreover $\delta\to0$, so $\xi_t\to\rho>0$, and $\gxc'(\xi_t)\to\gxc'(\rho)$ by the continuity of $\gxc'$ on $(0,\infty)$.

To construct the majorant, we use \ref{it:sv-c}, which gives $|u|^2+|\phi|^2\leq a^{-1}(\rho+\rho_\theta)$, so that, as in \eqref{eq:sv-delta-bound},
\[
\delta^2\leq a^2\big(|u|+|\phi|\big)^2|u-\phi|^2\leq2a^2\big(|u|^2+|\phi|^2\big)\,\theta^2\big(|\phi|+|\psi|\big)^2\leq4a\theta^2\,\omega\,(\rho+\rho_\theta).
\]
On the other hand, $\min\{t,1-t\}(\rho+\rho_\theta)\leq\xi_t\leq\rho+\rho_\theta$, hence, for $\beta>0$,
\[
\xi_t^{\beta-1}\leq m_\beta(t)\,(\rho+\rho_\theta)^{\beta-1},\qquad m_\beta(t):=\begin{cases}1&\text{if }\beta\geq1,\\ \min\{t,1-t\}^{\beta-1}&\text{if }\beta<1.\end{cases}
\]
Combining these two bounds with \eqref{eq:g1-pointwise}, and using $\rho+\rho_\theta=2\rho+\delta\leq(2+4a)\omega$ by \eqref{eq:sv-delta-bound}, we obtain
\[
|F_\theta|\leq4a\Cxc\sum_\pm m_{\beta_\pm}(t)\,\omega\,(\rho+\rho_\theta)^{\beta_\pm}\leq4a\Cxc\sum_\pm(2+4a)^{\beta_\pm}\,m_{\beta_\pm}(t)\,\omega^{\beta_\pm+1}.
\]
The right-hand side is independent of $\theta$, and integrable on $\{\rho>0\}\times(0,1)$, since $\omega^{\beta_\pm+1}\in L^1$, as $\beta_\pm+1\in(1,\ps]$, and $m_{\beta_\pm}$ is integrable on $(0,1)$, as $\beta_\pm>0$. The dominated convergence theorem now proves \eqref{eq:G-second}.

\emph{Step 6: conclusion.} Since $D$ is a minimizer and $D(\theta)\in\orb_\gamma$ by \ref{it:sv-b}, the left-hand side of \eqref{eq:sv-identity2} is nonnegative. Dividing by $a\theta^2$ and letting $\theta\to0$, since $\theta^{-2}\sin^2\theta\to1$, Steps 4 and 5 give, for every $\alpha\in\R$,
\[
q_\rho(\psi)-\kappa+2a\left[\Dc(f_\alpha,f_\alpha)+\int_{\{\rho>0\}}\gxc'(\rho)f_\alpha^2\right]\geq0 ,
\]
where we write $f_\alpha$ instead of simply $f$ to emphasize the dependence on $\alpha$. We average this inequality over $\alpha\in[0,2\pi]$. Since $f_\alpha=\frac12\left(e^{i\alpha}\zeta+e^{-i\alpha}\bar\zeta\right)$, we have $f_\alpha^2=\tfrac14\left[e^{2i\alpha}\zeta^2+2|\zeta|^2+e^{-2i\alpha}\bar\zeta^2\right]$,
whose average is $\frac12|\zeta|^2$. Similarly, by the sesquilinearity of $\Dc$,
\[
\Dc(f_\alpha,f_\alpha)=\tfrac14\left[\Dc(\zeta,\zeta)+\Dc(\bar\zeta,\bar\zeta)+e^{-2i\alpha}\Dc(\zeta,\bar\zeta)+e^{2i\alpha}\Dc(\bar\zeta,\zeta)\right],
\]
whose average is $\frac14\left[\Dc(\zeta,\zeta)+\Dc(\bar\zeta,\bar\zeta)\right]=\frac12\Dc(\zeta,\zeta)$, because $\Dc(\bar\zeta,\bar\zeta)=\overline{\Dc(\zeta,\zeta)}=\Dc(\zeta,\zeta)$, $w$ being real and even.

Finally, since $\int_{\{\rho>0\}}\gxc'(\rho)|\zeta|^2=\Xxc(\phi,\psi)$ and $\Dc(\zeta,\zeta)=\XH(\phi,\psi)$, this is \eqref{eq:second-variation}.
\end{proof}

Now we consider two applications of \cref{lem:second-variation}. For both, the assumption \ref{it:sv-b} is checked by the following observation.

Let $\chi_1,\chi_2\in\fdz$ be orthonormal, and for $\theta,\alpha\in\R$ let $U=U_{\theta,\alpha}$ be the unitary operator which is the identity on $\{\chi_1,\chi_2\}^\perp$ and acts on $\operatorname{span}\{\chi_1,\chi_2\}$ by
\begin{equation}\label{eq:rotation}
U\chi_1=\cos\theta\,\chi_1+\sin\theta\,e^{i\alpha}\chi_2,\qquad U\chi_2=-\sin\theta\,e^{-i\alpha}\chi_1+\cos\theta\,\chi_2 .
\end{equation}

Then $UDU^*\in\orb_\gamma$. Indeed, $UDU^*\geq0$, and $UDU^*$ has the same eigenvalues as $D$, with the same multiplicities, so that $\spec(UDU^*)=\spec D=\gamma$. It remains to show that $UDU^*\in\Hil$. Let $P$ be the orthogonal projection onto $\operatorname{span}\{\chi_1,\chi_2\}$. Since $U$ is the identity on $\{\chi_1,\chi_2\}^\perp$ and leaves $\operatorname{span}\{\chi_1,\chi_2\}$ invariant, $U-1=P(U-1)P$, and writing $UDU^*=D+(U-1)DU^*+D(U^*-1)$ we obtain
\[
UDU^*-D=\sum_{i=1,2}\Big(|(U-1)\chi_i\rangle\langle UD\chi_i|+|D\chi_i\rangle\langle(U-1)\chi_i|\Big).
\]
All the vectors on the right-hand side belong to $\fdz$. Indeed, $(U-1)\chi_i\in\operatorname{span}\{\chi_1,\chi_2\}\subset\fdz$, and $D\chi_i\in\fdz$, since every element of $\Hil$ maps $L^2(\Omega)$ into $\fdz$ (see the comments after \cref{def:energy-space}). Moreover, $UD\chi_i\in\fdz$, as $U=1+(U-1)$ maps $\fdz$ into itself. Hence $UDU^*-D\in\Hil_\C$ by \cref{lem:hrho}\ref{it:hrho-trace}, and since it is self-adjoint, it belongs to $\Hil$. Therefore $UDU^*\in\Hil_+$ with $\spec(UDU^*)=\gamma$, that is, $UDU^*\in\orb_\gamma$ by \cref{def:orbit-hull}.

\begin{proposition}[Unoccupied directions]\label{lem:aufbau}
Fix $j$ with $\gamma_j>0$. Let $\psi\in\fdz$ be such that $\|\psi\|_2=1$ and $\psi\perp\phi_k$ for every $k$ with $\gamma_k>0$. Then
\begin{equation}\label{eq:aufbau}
q_\rho(\psi)\ \geq\ \kappa_j-\gamma_j\left[\,\XH(\phi_j,\psi)+\Xxc(\phi_j,\psi)\right].
\end{equation}
\end{proposition}

In words: the energy $q_\rho(\psi)$ of every unoccupied direction is at least the orbital energy $\kappa_j$, up to a correction proportional to the occupation number $\gamma_j$. Indeed, $\ker D=\{\phi_k:\gamma_k>0\}^\perp$, hence the assumption on $\psi$ means that $\psi\in\ker D\cap\fdz$, that is, $\psi$ is a normalized unoccupied direction in $\fdz$ (see \cref{ssec:dm}).

\begin{proof}
We apply \cref{lem:second-variation} with $\phi=\phi_j$, $a=\gamma_j$ and $\kappa=\kappa_j$.

Condition \ref{it:sv-a} is \eqref{eq:sKS}.

For \ref{it:sv-b}, let $U$ be as in \eqref{eq:rotation} with $\chi_1=\phi_j$ and $\chi_2=\psi$, so that $U\phi_j=u_{\theta,\alpha}$. Every $\phi_k$ with $k\neq j$ and $\gamma_k>0$ is orthogonal to $\phi_j$ and $\psi$, hence fixed by $U$, so that
\[
UDU^*=D+\gamma_j\big(P_{u_{\theta,\alpha}}-P_{\phi_j}\big)=D_{\theta,\alpha},
\]
and $D_{\theta,\alpha}\in\orb_\gamma$.

For \ref{it:sv-c}, $\gamma_j|\phi_j|^2\leq\rho$ and $\gamma_j|u_{\theta,\alpha}|^2\leq\rho_{D_{\theta,\alpha}}$, since these are single terms of the sums defining the densities.
\end{proof}

\begin{proposition}[Ordering of orbital energies]\label{cor:order}
If $\gamma_i>\gamma_j>0$, then
\begin{equation}\label{eq:order}
\kappa_j\ \geq\ \kappa_i-(\gamma_i-\gamma_j)\left[\,\XH(\phi_i,\phi_j)+\Xxc(\phi_i,\phi_j)\right].
\end{equation}
\end{proposition}

In words: the occupied orbital with higher occupation number sits lower, up to a correction of the same form as in \cref{lem:aufbau}, weighted by the difference $\gamma_i-\gamma_j$ of the occupation numbers. In the linear problem, without Hartree and exchange-correlation terms, the correction is absent, and \eqref{eq:order} reads $\kappa_i\leq\kappa_j$.

The correction vanishes as $\gamma_i-\gamma_j\to0$. For equal occupations, $\gamma_i=\gamma_j$, the orbitals can be rotated freely inside the eigenspace of $D$ without changing $D$, and the order of the corresponding orbital energies is fixed by the labelling convention of \cref{prop:EL}.

\begin{proof}
We apply \cref{lem:second-variation} with $\phi=\phi_i$, $\psi=\phi_j$, $a=\gamma_i-\gamma_j$ and $\kappa=\kappa_i$.

Condition \ref{it:sv-a} is \eqref{eq:sKS}.

For \ref{it:sv-b}, let $U$ be as in \eqref{eq:rotation} with $\chi_1=\phi_i$ and $\chi_2=\phi_j$, and write $u:=U\phi_i=u_{\theta,\alpha}$ and $u^\perp:=U\phi_j$. Since $U$ fixes every other occupied orbital, and $P_u+P_{u^\perp}=P_{\phi_i}+P_{\phi_j}$, as both sides are the projection onto $\operatorname{span}\{\phi_i,\phi_j\}$,
\[
UDU^*=D+\gamma_i\left(P_u-P_{\phi_i}\right)+\gamma_j\left(P_{u^\perp}-P_{\phi_j}\right)=D+(\gamma_i-\gamma_j)\left(P_u-P_{\phi_i}\right)=D_{\theta,\alpha},
\]
hence $D_{\theta,\alpha}\in\orb_\gamma$.

For \ref{it:sv-c}, $a|\phi_i|^2\leq\gamma_i|\phi_i|^2\leq\rho$ and $a|u|^2\leq\gamma_i|u|^2\leq\rho_{D_{\theta,\alpha}}$.

Finally, since $q_\rho(\phi_j)=\langle\phi_j,\hrho\phi_j\rangle=\kappa_j$, \eqref{eq:second-variation} is \eqref{eq:order}.
\end{proof}

\subsection{Proof of \texorpdfstring{\cref{thm:aufbau}}{the Aufbau estimate for the orbit}}

\begin{proof}[Proof of \cref{thm:aufbau}]
Fix $j$ with $\gamma_j>0$, and let $\delta_j$ be as in \eqref{eq:delta-j}; we may assume $\delta_j<\infty$, otherwise \eqref{eq:aufbau-thm} holds trivially. By the very definition of $\delta_j$, for every $\chi\in\fdz$ such that $\|\chi\|_2=1$ and $\chi\perp\phi_1,\dots,\phi_{j-1}$, we have
\begin{equation}\label{eq:bracket-delta}
\gamma_j\left[\,\XH(\phi_j,\chi)+\Xxc(\phi_j,\chi)\right]\leq\delta_j.
\end{equation}
The space $\mathcal A:=\operatorname{span}\{\phi_1,\dots,\phi_{j-1}\}$ has dimension $j-1$. We claim that
\begin{equation}\label{eq:aufbau-claim}
q_\rho(\psi)\geq(\kappa_j-\delta_j)\|\psi\|_2^2\qquad\text{for every }\psi\in\fdz\cap\mathcal A^\perp .
\end{equation}
Given the claim, the definition \eqref{eq:minmax-values} of the min-max values, with $V=\mathcal A$, gives $\lambda_j(\hrho)\geq\kappa_j-\delta_j$, which is \eqref{eq:aufbau-thm}.

It remains to prove the claim.

Let $\Pi$ be the orthogonal projection onto the closure of the span of $\{\phi_k:\ k\geq j,\ \gamma_k>0\}$. By \eqref{eq:sKS}, the $\phi_k$ are orthonormal eigenvectors of $\hrho$, with eigenvalues $\kappa_k$. Therefore, by \cref{lem:A_reducing}, for $\psi\in\fdz\cap\mathcal A^\perp$,
\[
q_\rho(\psi)=\sum_{k\geq j,\ \gamma_k>0}\kappa_k|\langle\phi_k,\psi\rangle|^2+q_\rho(\psi_C),\qquad\text{where}\qquad\psi_C:=\psi-\Pi\psi\in\fdz. \]
On the other hand, $\|\psi\|_2^2=\sum_{k\geq j,\ \gamma_k>0}|\langle\phi_k,\psi\rangle|^2+\|\psi_C\|_2^2$. Hence \eqref{eq:aufbau-claim} follows from the two bounds
\begin{equation}\label{eq:aufbau-two-bounds}
q_\rho(\psi_C)\geq(\kappa_j-\delta_j)\|\psi_C\|_2^2\qquad\text{and}\qquad\kappa_k\geq\kappa_j-\delta_j\quad\text{for every }k\geq j\text{ with }\gamma_k>0,
\end{equation}
for which we now give the proofs.

\emph{Proof of the first bound in \eqref{eq:aufbau-two-bounds}.} Since $\psi\perp\mathcal A$ and $\Pi\psi\perp\mathcal A$, and $\psi_C\perp\operatorname{Ran}\Pi$, the vector $\psi_C$ is orthogonal to every $\phi_k$ with $\gamma_k>0$.

If $\psi_C\neq0$, \cref{lem:aufbau} applied to $\psi_C/\|\psi_C\|_2$, together with \eqref{eq:bracket-delta}, gives the first bound in \eqref{eq:aufbau-two-bounds}.

If $\psi_C=0$ there is nothing to prove.

\emph{Proof of the second bound in \eqref{eq:aufbau-two-bounds}.} Let $k\geq j$ with $\gamma_k>0$. Since $\gamma$ is nonincreasing, $\gamma_k\leq \gamma_j$. If $\gamma_k=\gamma_j$, then $\kappa_k\geq\kappa_j$ by the labelling convention of \cref{prop:EL}. If $\gamma_k<\gamma_j$, \cref{cor:order}, applied to the pair $(j,k)$ in place of $(i,j)$, gives
\[
\kappa_k\geq\kappa_j-(\gamma_j-\gamma_k)\,b_k,\qquad b_k:=\XH(\phi_j,\phi_k)+\Xxc(\phi_j,\phi_k) .
\]
Since $0<\gamma_j-\gamma_k\leq\gamma_j$, and since $\phi_k\in\fdz$ is normalized and orthogonal to $\phi_1,\dots,\phi_{j-1}$, \eqref{eq:bracket-delta} gives $(\gamma_j-\gamma_k)\,b_k\leq\gamma_j\max\{b_k,0\}\leq\delta_j$.

In both cases $\kappa_k\geq\kappa_j-\delta_j$, which is the second bound in \eqref{eq:aufbau-two-bounds}.
\end{proof}

\section{Proof: Aufbau principle for the relaxation}\label{sec:hull-aufbau}

\subsection{The Ky Fan principle on the hull}

In this subsection, $H$ is a self-adjoint operator on $L^2(\Omega)$, bounded below. We use the notation of \cref{ssec:A_forms,ssec:A_kyfan}: $\lambda_j(H)$ are the min-max values of $H$, $\Sigma(H)$ is the bottom of its essential spectrum, $q_H$ is its form, and $\tr(HD)\in(-\infty,+\infty]$ is defined for $D\in\sS_1$ with $D\geq0$. For an eigenvalue $\mu$ of $H$, we denote by $\Pi_\mu$ the orthogonal projection onto the eigenspace $E_\mu(H)$.

\begin{lemma}[Ky Fan principle on the hull]\label{lem:kyfan}
Let $D\in\sS_1$ with $D\geq0$ and $\tr(HD)<\infty$, let $(\nu_j)_{j\geq 1}:=\spec D$, let $D=\sum_{j\geq1}\nu_jP_{\psi_j}$ be a spectral decomposition, and let $\gamma\in\ell^1_+$. Write $\lambda_j:=\lambda_j(H)$ and $S_k:=\sum_{j=1}^k(\nu_j-\gamma_j)$.
\begin{enumerate}[(i)]
\item\label{it:kf-lower} $\tr(HD)\geq\sum_{j\geq1}\nu_j\lambda_j$, and the series converges absolutely.
\item\label{it:kf-weak} If $\nu\wmaj\gamma$ and $\lambda_j\leq0$ for every $j$, then $\sum_{j\geq1}\nu_j\lambda_j\geq\sum_{j\geq1}\gamma_j\lambda_j$.
\item\label{it:kf-equal} If $\nu\maj\gamma$ and $\sum_{j\geq1}\gamma_j|\lambda_j|<\infty$, then $\sum_{j\geq1}\nu_j\lambda_j\geq\sum_{j\geq1}\gamma_j\lambda_j$.
\item\label{it:kf-case} Assume that we are in the situation of \ref{it:kf-weak} or \ref{it:kf-equal}, that $\tr(HD)=\sum_{j\geq1}\gamma_j\lambda_j$, and that $\lambda_k<\Sigma(H)$ for every $k$ with $\nu_k>0$. Then:
\begin{enumerate}[(a)]
\item\label{it:kf-case-a} $S_k=0$ for every $k$ such that $\lambda_k<\lambda_{k+1}$;
\item\label{it:kf-case-b} $D$ commutes with every spectral projection of $H$, and the range of $D$ is contained in the closed span of the eigenvectors of $H$ with eigenvalues below $\Sigma(H)$;
\item\label{it:kf-case-c} for every eigenvalue $\mu<\Sigma(H)$ of $H$,
\[
\tr(\Pi_\mu D)=\sum_{j:\,\lambda_j=\mu}\nu_j=\sum_{j:\,\lambda_j=\mu}\gamma_j ;
\]
\item\label{it:kf-case-d} if $\lambda_j<\Sigma(H)$ for every $j$ with $\gamma_j>0$, and $\gamma$ is constant on each set $\{j:\lambda_j=\mu\}$ with $\mu<\Sigma(H)$, then $\nu=\gamma$.
\end{enumerate}
\end{enumerate}
\end{lemma}

\begin{proof}
\emph{Proof of \ref{it:kf-lower}.} The inequality is \cref{lem:A_kyfan-min}\ref{it:kfmin-weighted}. Since $H\geq-C_H$ for some $C_H\geq0$, we have $\lambda_j\geq-C_H$, hence $|\lambda_j|\leq\lambda_j+2C_H$ for every $j$. Since $\sum_{j\geq1}\nu_j=\tr D<\infty$, we obtain
\[
\sum_{j\geq1}\nu_j|\lambda_j|\leq\sum_{j\geq1}\nu_j\lambda_j+2C_H\tr D\leq\tr(HD)+2C_H\tr D<\infty .
\]

\emph{Proof of \ref{it:kf-weak}.} Since $\nu\wmaj\gamma$, we have $S_k\leq0$ for every $k$, and $S_\infty:=\lim_{k\to\infty}S_k\leq0$. Since $-C_H\leq\lambda_j\leq0$ the series $\sum_{j\geq1}\gamma_j\lambda_j$ converges absolutely. Moreover, the limit $L:=\lim_{j\to\infty}\lambda_j\in[-C_H,0]$ exists as $(\lambda_j)_{j\geq1}$ is nondecreasing. By \ref{it:kf-lower}, the series $\sum_{j\geq1}\nu_j\lambda_j$ converges absolutely, as well. For $k\geq1$ set $\delta_k:=\lambda_{k+1}-\lambda_k\geq0$, so that $\lambda_j=L-\sum_{k\geq j}\delta_k$. Since
\[
\sum_{j\geq1}|\nu_j-\gamma_j|\sum_{k\geq j}\delta_k=\sum_{j\geq1}|\nu_j-\gamma_j|(L-\lambda_j)\leq C_H\sum_{j\geq1}(\nu_j+\gamma_j)<\infty,
\]
we may exchange the order of summation, and $\sum_{j\leq k}(\nu_j-\gamma_j)=S_k$ gives
\begin{equation}\label{eq:abel-weak}
\sum_{j\geq1}(\nu_j-\gamma_j)\lambda_j=L\,S_\infty+\sum_{k\geq1}(-S_k)\,\delta_k .
\end{equation}
Every term on the right-hand side is nonnegative, since $L\leq0$, $S_\infty\leq0$, $S_k\leq0$ and $\delta_k\geq0$.

\emph{Proof of \ref{it:kf-equal}.} Since $\nu\maj\gamma$, we have $S_k\leq0$ for every $k$, and $\sum_{j\geq1}(\nu_j-\gamma_j)=0$. The series $\sum_{j\geq1}\nu_j\lambda_j$ converges absolutely by \ref{it:kf-lower}, while $\sum_{j\geq1}\gamma_j\lambda_j$ converges absolutely by assumption. For $k\geq 1$, set $\delta_k:=\lambda_{k+1}-\lambda_k\geq0$, so that $\lambda_j=\lambda_1+\sum_{k<j}\delta_k$. Since
\[
\sum_{j\geq1}|\nu_j-\gamma_j|\sum_{k<j}\delta_k=\sum_{j\geq1}|\nu_j-\gamma_j|(\lambda_j-\lambda_1)\leq\sum_{j\geq1}(\nu_j+\gamma_j)\big(|\lambda_j|+|\lambda_1|\big)<\infty,
\]
we may exchange the order of summation, and $\sum_{j>k}(\nu_j-\gamma_j)=-S_k$ gives
\begin{equation}\label{eq:abel-equal}
\sum_{j\geq1}(\nu_j-\gamma_j)\lambda_j=\lambda_1\sum_{j\geq1}(\nu_j-\gamma_j)+\sum_{k\geq1}(-S_k)\,\delta_k=\sum_{k\geq1}(-S_k)\,\delta_k ,
\end{equation}
and every term on the right-hand side is nonnegative.

\emph{Proof of \ref{it:kf-case-a}.} By \ref{it:kf-lower} and by \ref{it:kf-weak} or \ref{it:kf-equal}, $\tr(HD)\geq\sum_{j\geq1}\nu_j\lambda_j\geq\sum_{j\geq1}\gamma_j\lambda_j$, so the assumption forces equality throughout. Hence the left-hand side of \eqref{eq:abel-weak}, or of \eqref{eq:abel-equal}, vanishes. Since every term on the right-hand side is nonnegative, each of them vanishes; in particular $0=S_k\delta_k=S_k(\lambda_{k+1}-\lambda_k)=0$ for every $k$.

\emph{Proof of \ref{it:kf-case-b}.} Recall that $\rk(\nu)=\sup\{j:\nu_j>0\}\in\N\cup\{\infty\}$ (\cref{def:occupation}), and let $a_j:=q_H(\psi_j)$ for $j\leq\rk(\nu)$, so that $\sum_{j\leq\rk(\nu)}\nu_ja_j=\tr(HD)=\sum_{j\geq1}\nu_j\lambda_j$, the last equality as in the proof of \ref{it:kf-case-a}. Set $A_k:=\sum_{j=1}^k(a_j-\lambda_j)$ for $k\leq\rk(\nu)$, $k<\infty$, which is nonnegative by \cref{lem:A_kyfan-min}\ref{it:kfmin-ineq}. Since $\nu_k$ is nonincreasing and $\nu_k\to0$, we have $\nu_j=\sum_{j\leq k\leq\rk(\nu)}(\nu_k-\nu_{k+1})$ for $j\leq\rk(\nu)$. Moreover, as in the proof of \ref{it:kf-lower}, $|a_j|\leq a_j+2C_H$, so that $\sum_{j\leq\rk(\nu)}\nu_j|a_j|\leq\tr(HD)+2C_H\tr D<\infty$, and $\sum_{j\geq1}\nu_j|\lambda_j|<\infty$ by \ref{it:kf-lower}. Hence
\[
\sum_{j\leq\rk(\nu)}\ \sum_{j\leq k\leq\rk(\nu)}(\nu_k-\nu_{k+1})\,|a_j-\lambda_j|=\sum_{j\leq\rk(\nu)}\nu_j|a_j-\lambda_j|<\infty,
\]
and exchanging the order of summation gives
\begin{align*}
0&=\sum_{j\leq\rk(\nu)}\nu_ja_j-\sum_{j\leq\rk(\nu)}\nu_j\lambda_j=\sum_{j\leq\rk(\nu)}\nu_j(a_j-\lambda_j)
=\sum_{j\leq\rk(\nu)}\ \sum_{j\leq k\leq\rk(\nu)}(\nu_k-\nu_{k+1})(a_j-\lambda_j)\\
&=\sum_{k\leq\rk(\nu)}\ \sum_{j=1}^{k}(\nu_k-\nu_{k+1})(a_j-\lambda_j)
=\sum_{k\leq\rk(\nu)}(\nu_k-\nu_{k+1})\,A_k .
\end{align*}
In the last series every term is nonnegative, hence $A_k=0$ for every $k$ with $\nu_k>\nu_{k+1}$, that is, equality holds in \eqref{eq:kyfan-classical} for $\psi_1,\dots,\psi_k$. For such $k$, $\nu_k>0$, hence $\lambda_k<\Sigma(H)$ by assumption, and \cref{lem:A_kyfan-min}\ref{it:kfmin-eq} shows that $V_k:=\operatorname{span}\{\psi_1,\dots,\psi_k\}$ satisfies $E_{<\lambda_k}(H)\subset V_k\subset E_{\leq\lambda_k}(H)$. Since $E_{\leq\lambda_k}(H)=E_{<\lambda_k}(H)\oplus E_{\lambda_k}(H)$, this means
\[
V_k=E_{<\lambda_k}(H)\oplus W_k,\qquad W_k:=V_k\cap E_{\lambda_k}(H).
\]
Hence the orthogonal projection $P_k:=\sum_{j\leq k}P_{\psi_j}$ onto $V_k$ is $P_k=\mathbf 1_{(-\infty,\lambda_k)}(H)+Q_k$, where $Q_k$ is the orthogonal projection onto $W_k\subset E_{\lambda_k}(H)$. The first term is a spectral projection of $H$, and every spectral projection $\mathbf 1_B(H)$ acts on $E_{\lambda_k}(H)$ as the scalar $\mathbf 1_B(\lambda_k)$, so that $\mathbf 1_B(H)Q_k=\mathbf 1_B(\lambda_k)Q_k=Q_k\mathbf 1_B(H)$. Hence $P_k$ commutes with every spectral projection of $H$, and its range is contained in $E_{\leq\lambda_k}(H)$, with $\lambda_k<\Sigma(H)$.

Finally, since $\sum_{j\leq\rk(\nu)}\sum_{j\leq k\leq\rk(\nu)}(\nu_k-\nu_{k+1})\|P_{\psi_j}\|_{\sS_1}=\sum_{j\leq\rk(\nu)}\nu_j<\infty$, exchanging the order of summation in $\sS_1$ gives
\[
D=\sum_{j\leq\rk(\nu)}\nu_jP_{\psi_j}=\sum_{k\leq\rk(\nu)}(\nu_k-\nu_{k+1})P_k\qquad\text{in }\sS_1,
\]
where only the $k$ with $\nu_k>\nu_{k+1}$ contribute. The series converges in operator norm, so $D$ commutes with every spectral projection of $H$. Its range is contained in the closure of $\bigcup_kV_k$, hence in the closed span of the eigenvectors of $H$ with eigenvalues below $\Sigma(H)$. This proves \ref{it:kf-case-b}.

\emph{Proof of \ref{it:kf-case-c}.} Let $\mu<\Sigma(H)$ be an eigenvalue of $H$, and let $k$ be such that $\nu_k>\nu_{k+1}$. Then $\Pi_\mu P_k$ is the orthogonal projection onto $V_k\cap E_\mu(H)$, which is $E_\mu(H)$ if $\mu<\lambda_k$, $W_k$ if $\mu=\lambda_k$, and $\{0\}$ if $\mu>\lambda_k$. Since $\dim E_\mu(H)=\#\{j:\lambda_j=\mu\}$ and $\dim W_k=k-\dim E_{<\lambda_k}(H)=\#\{j\leq k:\lambda_j=\lambda_k\}$ (\cref{ssec:A_kyfan}), in all cases $\tr(\Pi_\mu P_k)=\#\{j\leq k:\lambda_j=\mu\}$. Therefore
\[
\tr(\Pi_\mu D)=\sum_{k\geq1}(\nu_k-\nu_{k+1})\,\#\{j\leq k:\lambda_j=\mu\}=\sum_{j:\,\lambda_j=\mu}\ \sum_{k\geq j}(\nu_k-\nu_{k+1})=\sum_{j:\,\lambda_j=\mu}\nu_j .
\]
Define $k_0:=\min\{j:\lambda_j=\mu\}-1$ and $k_1:=\max\{j:\lambda_j=\mu\}$; these are well defined, since $\{j:\lambda_j=\mu\}$ is nonempty and finite, as $\mu<\Sigma(H)$ is an eigenvalue of $H$ (\cref{thm:A_minmax} and \cref{ssec:A_kyfan}). Since $(\lambda_j)_{j\geq1}$ is nondecreasing,
\[
\{j:\lambda_j=\mu\}=\{k_0+1,\dots,k_1\},\qquad\lambda_{k_1}=\mu<\lambda_{k_1+1},\qquad\lambda_{k_0}<\mu=\lambda_{k_0+1}\ \text{ if }k_0\geq1 .
\]
Hence \ref{it:kf-case-a} gives $S_{k_1}=0$, and $S_{k_0}=0$ if $k_0\geq1$; with the convention $S_0:=0$, this holds also if $k_0=0$. Therefore
\[
\sum_{j=k_0+1}^{k_1}\nu_j-\sum_{j=k_0+1}^{k_1}\gamma_j=S_{k_1}-S_{k_0}=0 .
\]

\emph{Proof of \ref{it:kf-case-d}.} Let $j$ be such that $\nu_j>0$ or $\gamma_j>0$. Then $\lambda_j<\Sigma(H)$, by the assumption of \ref{it:kf-case} or of \ref{it:kf-case-d}, and $j$ belongs to the block $\{k_0+1,\dots,k_1\}=\{i:\lambda_i=\mu\}$ of the proof of \ref{it:kf-case-c}, with $\mu:=\lambda_j$. By assumption, $\gamma$ takes a constant value $g$ on this block. For $k_0<k\leq k_1$, since $S_{k_0}=0$ and $S_k\leq0$,
\[
\sum_{i=k_0+1}^k\nu_i=S_k+(k-k_0)g\leq(k-k_0)g ,
\]
with equality for $k=k_1$. Since $\nu$ is nonincreasing, the average of $\nu_{k_0+1},\dots,\nu_k$ is at least the average over the whole block, which is $g$. Hence equality holds for every $k_0<k\leq k_1$, and taking differences of consecutive partial sums gives $\nu_i=g=\gamma_i$ on the block. Thus $\nu_j=\gamma_j$ whenever $\nu_j>0$ or $\gamma_j>0$, and trivially otherwise, that is, $\nu=\gamma$.
\end{proof}

\subsection{Proof of \texorpdfstring{\cref{thm:hull-bounded}}{the Aufbau principle on the hull}}

\begin{lemma}[First-order condition on a convex set]\label{lem:foc}
Let $\mathcal X\subset\Hil_+$ be convex, and let $\widetilde D\in\mathcal X$ minimize $\EE$ on $\mathcal X$, with $\tilde\rho=\rho_{\widetilde D}$. Then $\tr\big(h_{\tilde\rho}D\big)\geq\tr\big(h_{\tilde\rho}\widetilde D\big)$ for every $D\in\mathcal X$.
\end{lemma}

\begin{proof}
Let $D\in\mathcal X$. For $t\in[0,1]$, $\widetilde D+t(D-\widetilde D)\in\mathcal X$ by convexity, so $t\mapsto\EE(\widetilde D+t(D-\widetilde D))$ has a minimum at $t=0$. By \cref{lem:first-variation}, with $B=D-\widetilde D$, its right derivative at $t=0$ is $\tr\big(h_{\tilde\rho}(D-\widetilde D)\big)$, which is therefore nonnegative.
\end{proof}

\begin{definition}[Aufbau state]\label{def:aufbau-state}
Let $(\chi_k)_{k\geq1}$ be an orthonormal family with $\chi_k\in\dom(H)$ and $H\chi_k=\lambda_k(H)\chi_k$ for every $k$, and let $\gamma\in\ell^1_+$. We call \emph{Aufbau state} of $H$ with occupations $\gamma$ the operator $D_{\mathrm{auf}}:=\sum_{k\geq1}\gamma_kP_{\chi_k}$.
\end{definition}

By \cref{lem:A_rank-one-dec}, the series converges absolutely in $\sS_1$ and $D_{\mathrm{auf}}\geq0$. The Aufbau state need not be unique when $H$ has degenerate eigenvalues.

\begin{proof}[Proof of \cref{thm:hull-bounded}]
By \cref{lem:hrho}\ref{it:hrho-bounded}, $\tilde h$ has compact resolvent, so that $\Sigma(\tilde h)=+\infty$, and there is an orthonormal basis $(\chi_j)_{j\geq1}$ of $L^2(\Omega)$ with $\chi_j\in\dom(\tilde h)\subset\fdz$ and $\tilde h\chi_j=\lambda_j(\tilde h)\chi_j$. By \eqref{eq:hrho-eigen-bounds}, $|\lambda_j(\tilde h)|\leq2\lambda_j(\Hz)+\Cr$, so that $\sum_{j\geq1}\gamma_j|\lambda_j(\tilde h)|<\infty$ by \eqref{eq:weyl-assumption}. Moreover, by \eqref{eq:hrho-two-sided}, $\qz(\chi_j)\leq2\big(q_{\tilde\rho}(\chi_j)+\Cr\big)=2\big(\lambda_j(\tilde h)+\Cr\big)$, so that $\sum_{j\geq1}\gamma_j\qz(\chi_j)<\infty$. Hence $(\chi_j)_{j\geq1}$ is a state with occupation sequence $\gamma$, and the corresponding Aufbau state $D_{\mathrm{auf}}$ of $\tilde h$ with occupations $\gamma$ (\cref{def:aufbau-state}) belongs to $\orb_\gamma\subset\hull^=_\gamma$. By \eqref{eq:tr-hrho-dec}, $\tr(\tilde hD_{\mathrm{auf}})=\sum_{j\geq1}\gamma_j\lambda_j(\tilde h)$.

The set $\hull^=_\gamma$ is convex by \cref{lem:hull-basic}\ref{it:hull-equal-convec}, so, by \cref{lem:foc}, $\widetilde D$ minimizes $D\mapsto\tr(\tilde hD)$ on $\hull^=_\gamma$. Here $\tr(\tilde hD)$ is the linear functional of \cref{lem:hrho}\ref{it:hrho-trace}; by \eqref{eq:tr-hrho-dec}, for $D\in\hull^=_\gamma$ it is finite and equals $\sum_{j\geq1}\nu_j\,q_{\tilde\rho}(\psi_j)$ for any spectral decomposition $D=\sum_{j\geq1}\nu_jP_{\psi_j}$, which is the form trace $\tr(\tilde hD)$ of \cref{def:A_bounded-below} used in \cref{lem:kyfan}. Since $\spec D\maj\gamma$, \cref{lem:kyfan}\ref{it:kf-lower} and \ref{it:kf-equal} give
\[
\tr(\tilde hD)\geq\sum_{j\geq1}\gamma_j\lambda_j(\tilde h)=\tr(\tilde hD_{\mathrm{auf}}) .
\]
Since $D_{\mathrm{auf}}\in\hull^=_\gamma$ and $\widetilde D$ is a minimizer, $\tr(\tilde h\widetilde D)=\sum_{j\geq1}\gamma_j\lambda_j(\tilde h)$.

Finally, $\spec\widetilde D\maj\gamma$, $\sum_{j\geq1}\gamma_j|\lambda_j(\tilde h)|<\infty$ and $\tr(\tilde h\widetilde D)=\sum_{j\geq1}\gamma_j\lambda_j(\tilde h)$, and $\Sigma(\tilde h)=+\infty$, so \cref{lem:kyfan}\ref{it:kf-case} applies to $\widetilde D$ and $H=\tilde h$, in the situation of \ref{it:kf-equal}. Items \ref{it:kf-case-b} and \ref{it:kf-case-c} give \ref{it:hb-commute} and \ref{it:hb-trace}.

For the last assertion, if $\gamma$ is constant on each $J_\mu$, item \ref{it:kf-case-d} gives $\spec\widetilde D=\gamma$, so that $\widetilde D\in\orb_\gamma$, and $I(\gamma)\leq\EE(\widetilde D)=\Ihulleq(\gamma)\leq I(\gamma)$.
\end{proof}

\section{The Fermi-Dirac problem}\label{sec:fermi-dirac}

In this section we prove \cref{thm:FD}. Throughout, \ref{H:sob}, \ref{H:heat} and \ref{A:v}, \ref{A:w}, \ref{A:g} are assumed, $N>0$ and $T>0$, and we use the notation of \cref{def:free-energy}. Assumption \ref{H:heat} forces $\lambda_k(\Hz)\to+\infty$, so \ref{H:cpt} holds by \cref{thm:A_compact-resolvent}. As a consequence, we can write $\mu_1\leq\mu_2\leq\dots$ for the eigenvalues of $\Hz$ with $\mu_k=\lambda_k(\Hz)\geq0$. We set
\begin{equation}\label{eq:heat-trace}
Z_\e:=\sum_{k\geq1}e^{-\e\mu_k}<\infty\qquad(\e>0).
\end{equation}

\subsection{The entropy}\label{ssec:entropy}

\begin{lemma}[Legendre transform of $s$]\label{lem:FD-young}
For every $t\in[0,1]$ and $x\in\R$,
\begin{equation}\label{eq:FD-young}
s(t)\leq t\,x+\log\left(1+e^{-x}\right),
\end{equation}
with equality if and only if $t=\fFD(x)$.
\end{lemma}

\begin{proof}
For every  $x\in\R$ fixed, the function $\varphi(t):=s(t)-tx$ is continuous and strictly concave on $[0,1]$. On $(0,1)$ its derivative $\log\frac{1-t}{t}-x$ vanishes exactly at $t_*:=\fFD(x)$. Hence $t_*$ is the unique maximizer of $\varphi$ on $[0,1]$. By a direct computation we have that $s(t_*)=\log(1+e^x)-(1-t_*)x$, so that $\varphi(t_*)=\log(1+e^x)-x=\log(1+e^{-x})$.
\end{proof}

In what follows we will use this elementary fact. If $(e_i)_{i\geq1}$ and $(u_k)_{k\geq1}$ are orthonormal bases of $L^2(\Omega)$, then the matrix $p_{ik}:=|\langle u_k,e_i\rangle|^2$ is \emph{doubly stochastic}, that is $p_{ik}\geq0$ and $\sum_{k\geq1}p_{ik}=\|e_i\|_2^2=1$, $\sum_{i\geq1}p_{ik}=\|u_k\|_2^2=1$ for all $i,k$. This is a consequence of Parseval's identity.

\begin{lemma}[Properties of the entropy]\label{lem:FD-entropy}
In \ref{it:ent-bound}, \ref{it:ent-diag} and \ref{it:ent-concave}, let $D\in\Hil_+$ with $D\leq1$, and write $\nu_k=\nu_k(D)$.
\begin{enumerate}[(i)]
\item\label{it:ent-bound} \emph{(Tail bound.)} For every $\e>0$ and every $K\geq0$,
\[
\sum_{k>K}s(\nu_k)\leq\e\,\tr(\Hz D)+\sum_{k>K}e^{-\e\mu_k} .
\]
In particular, $\Ent(D)\leq\e\,\tr(\Hz D)+Z_\e<\infty$.
\item\label{it:ent-cont} \emph{(Continuity.)} Let $D_n\in\Hil_+$ with $D_n\leq1$ and $\sup_n\tr(\Hz D_n)<\infty$, and assume that $D_n\to D$ in $\sS_1$ for some $D\in\sS_1$. Then $D\in\Hil_+$, $D\leq1$, and $\Ent(D_n)\to\Ent(D)$.
\item\label{it:ent-diag} \emph{(Diagonals.)} For every orthonormal basis $(u_i)_{i\geq1}$ of $L^2(\Omega)$,
\[
\sum_{i\geq1}s\left(\langle u_i,Du_i\rangle\right)\geq\Ent(D).
\]
\item\label{it:ent-concave} \emph{(Concavity.)} If $D'\in\Hil_+$ with $D'\leq1$ and $t\in[0,1]$, then $\Ent\left((1-t)D+tD'\right)\geq(1-t)\Ent(D)+t\,\Ent(D')$.
\end{enumerate}
\end{lemma}

\begin{proof}
\emph{Proof of \ref{it:ent-bound}.} For every $k$, applying \eqref{eq:FD-young} with $t=\nu_k$ and $x=\e\mu_k$, and using the fact $\log(1+y)\leq y$, we have
\[
s(\nu_k)\leq\e\mu_k\nu_k+e^{-\e\mu_k}.
\]
Now we sum over $k>K$. Since $\mu_k,\nu_k\geq0$ and $\mu_k=\lambda_k(\Hz)$, Ky Fan's minimum principle (\cref{lem:A_kyfan-min}\ref{it:kfmin-weighted}) gives
\[
\sum_{k>K}\mu_k\nu_k\leq\sum_{k\geq1}\mu_k\nu_k\leq\tr(\Hz D),
\]
and the tail bound follows. The second claim corresponds to the case $K=0$.

\emph{Proof of \ref{it:ent-cont}.} Let $M:=\sup_n\tr(\Hz D_n)\geq0$. Since $D_n\to D$ in $\sS_1$, \cref{it:S1-closed} in \cref{ssec:trace_class_ops} gives that $D\geq0$. Hence, by Weyl's inequality (\cref{prop:A_weakstar}\ref{it:lidskii}) and \cref{prop:A_trace-basic},
\[
|\nu_k(D_n)-\nu_k(D)|\leq\|D_n-D\|\leq\|D_n-D\|_{\sS_1}\longrightarrow0\qquad\text{for every }k\geq1 .
\]
In particular $\nu_1(D)=\lim_n\nu_1(D_n)\leq1$, so that $D\leq1$.

For $\Lambda>0$, let $(\Hz)_\Lambda:=\Hz\big(1+\tfrac{\Hz}{\Lambda}\big)^{-1}$ be as in \cref{lem:A_BM}. Since $(\Hz)_\Lambda$ is bounded, \cref{prop:A_trace-basic} and \cref{lem:form-trace} give
\[
\tr\big((\Hz)_\Lambda D\big)=\lim_{n\to\infty}\tr\big((\Hz)_\Lambda D_n\big)\leq\sup_n\tr(\Hz D_n)=M ,
\]
where the inequality holds because $\tr((\Hz)_\Lambda D_n)$ is nondecreasing in $\Lambda$ with limit $\tr(\Hz D_n)$ by \eqref{eq:BM} and \cref{lem:form-trace}. Letting $\Lambda\to\infty$, \cref{lem:form-trace} gives $\tr(\Hz D)\leq M<\infty$, and therefore $D\in\Hil_+$ by \cref{lem:H+char}.

Fix $\eta>0$ and let $\e:=\eta/(3M+1)$, so that $\e M\leq\eta/3$. Choose $K$ large enough so that $\sum_{k>K}e^{-\e\mu_k}\leq\eta/3$. By \ref{it:ent-bound}, the tails $\sum_{k>K}s(\nu_k(D_n))$ and $\sum_{k>K}s(\nu_k(D))$ are at most $\frac23\eta$. Therefore
\[
|\Ent(D_n)-\Ent(D)|\leq\sum_{k\leq K}\big|s(\nu_k(D_n))-s(\nu_k(D))\big|+\tfrac43\eta .
\]
Each term of the sum on the right-hand side tends to $0$ as $n\to\infty$, by the continuity of $s$ on $[0,1]$. Hence $\limsup_n|\Ent(D_n)-\Ent(D)|\leq\frac43\eta$, and the thesis follows as $\eta$ is arbitrary.

\emph{Proof of \ref{it:ent-diag}.} Let $(e_k)_{k\geq1}$ be an orthonormal basis of $L^2(\Omega)$ of eigenvectors of $D$, with eigenvalues $d_k\in[0,1]$. The nonzero $d_k$ are the nonzero $\nu_k$, with multiplicity, so that $\sum_{k\geq1}s(d_k)=\Ent(D)$, as $s(0)=0$. Let $p_{ik}:=|\langle e_k,u_i\rangle|^2$, which is doubly stochastic. Then $\langle u_i,Du_i\rangle=\sum_{k\geq1}p_{ik}d_k$, and, since $(p_{ik})_{k\geq1}$ are probability weights and $s$ is concave and continuous on $[0,1]$, Jensen's inequality gives
\[
s\left(\langle u_i,Du_i\rangle\right)\geq\sum_{k\geq1}p_{ik}s(d_k)\qquad(i\geq1).
\]
Summing over $i$, exchanging the order of summation by Tonelli's theorem, and using $\sum_{i\geq1}p_{ik}=1$, the proof is complete.

\emph{Proof of \ref{it:ent-concave}.} Let $X:=(1-t)D+tD'$, so that $X\in\Hil_+$ and $0\leq X\leq1$. Let $(u_i)_{i\geq1}$ be an orthonormal basis of eigenvectors of $X$, with eigenvalues $\xi_i\in[0,1]$, so that $\Ent(X)=\sum_{i\geq1}s(\xi_i)$. Since $\xi_i=\langle u_i,Xu_i\rangle=(1-t)\langle u_i,Du_i\rangle+t\langle u_i,D'u_i\rangle$ and $s$ is concave, \ref{it:ent-diag} applied to $D$ and $D'$ gives
\[
\Ent(X)\geq(1-t)\sum_{i\geq1}s\left(\langle u_i,Du_i\rangle\right)+t\sum_{i\geq1}s\left(\langle u_i,D'u_i\rangle\right)\geq(1-t)\Ent(D)+t\,\Ent(D').
\]
\end{proof}

\subsection{Linear problem}\label{ssec:FD-linear}

We study the problem for a fixed linear, self-adjoint, bounded below operator $H$ on $L^2(\Omega)$ with compact resolvent. Let $(\chi_k)_{k\geq1}$ be an orthonormal basis of eigenvectors, $H\chi_k=\lambda_k\chi_k$ with $\lambda_k=\lambda_k(H)$, and assume that
\begin{equation}\label{eq:H-heat}
\sum_{k\geq1}e^{-\e\lambda_k}<\infty\qquad(\e>0).
\end{equation}
Fix $\mu_F\in\R$. For every $k\geq1$, define $x_k:=(\lambda_k-\mu_F)/T$ and
\[
D^{H}_{\mu_F}:=\fFD\left(\frac{H-\mu_F}{T}\right)=\sum_{k\geq1}\fFD(x_k)P_{\chi_k} .
\]
Since $\fFD(x_k)$ depends on $\lambda_k$ only, $D^H_{\mu_F}$ acts on each eigenspace $E_\lambda(H)$ as the scalar $\fFD((\lambda-\mu_F)/T)$; in particular the operator $D^H_{\mu_F}$ does not depend on the choice of the basis $(\chi_k)_{k\geq1}$.

For every $x\in\R$, $0<\fFD(x)\leq e^{-x}$, thus $\fFD(x_k)\leq e^{\mu_F/T}e^{-\lambda_k/T}$, and \eqref{eq:H-heat} with $\e=1/T$ gives $\sum_{k\geq1}\fFD(x_k)<\infty$. As a consequence, the series defining $D^H_{\mu_F}$ converges in $\sS_1$ (\cref{lem:A_rank-one-dec}), and $0<D^H_{\mu_F}<1$, in the sense that every $\chi_k$ is an eigenvector with eigenvalue $\fFD(x_k)\in(0,1)$. Moreover $q_H(\chi_k)=\lambda_k$, therefore by the comment after \cref{def:A_bounded-below} we have
\[
\tr\left(HD^H_{\mu_F}\right)=\sum_{k\geq1}\fFD(x_k)\lambda_k.
\]
The series on the right hand side converges absolutely. Indeed, $\lambda_k<0$ for finitely many $k$ only, while for $\lambda_k\geq0$, since $te^{-t/(2T)}\leq2T$ for $t\geq0$,
\[
\fFD(x_k)\lambda_k\leq e^{\mu_F/T}\lambda_ke^{-\lambda_k/T}\leq2Te^{\mu_F/T}e^{-\lambda_k/(2T)},
\]
which is summable by \eqref{eq:H-heat} with $\e=1/(2T)$.

\begin{lemma}[Fermi level]\label{lem:FD-mu}
The function $\mathcal N_H(\mu_F):=\tr D^H_{\mu_F}=\sum_{k\geq1}\fFD\left((\lambda_k-\mu_F)/T\right)$ is well defined, continuous and strictly increasing on $\R$; $\mathcal N_H(\mu_F)\to0$ as $\mu_F\to-\infty$ and $\mathcal N_H(\mu_F)\to+\infty$ as $\mu_F\to+\infty$. As a consequence, for every $N>0$ there exists a unique $\mu_F\in\R$ such that $\tr D^H_{\mu_F}=N$.
\end{lemma}

\begin{proof}
Each term in the series is continuous and strictly increasing in $\mu_F$, with values in $(0,1)$. For $\mu_F\leq M$, it is at most $e^{(M-\lambda_k)/T}$, which is summable by \eqref{eq:H-heat}. Therefore, for every $M>0$ the series converges uniformly on $(-\infty,M]$ and $\mathcal N_H$ is well-defined and continuous on $(-\infty,M]$. As $\mu_F\to -\infty$, every summand tends to $0$, hence $\mathcal N_H(\mu_F)\to0$. Moreover, $\mathcal N_H$ is a sum of strictly increasing functions, hence it is strictly increasing. As $\mu_F\to+\infty$, every term tends to $1$, so Fatou's lemma gives $\mathcal N_H(\mu_F)\to+\infty$. 

The last claim follows immediately.
\end{proof}

\begin{lemma}[Gibbs principle]\label{lem:FD-gibbs}
Fix $\mu_F\in\R$, and let $D\in\Hil_+$ with $D\leq1$ and $\tr(HD)<\infty$. Then $\Ent(D)<\infty$ and
\begin{equation}\label{eq:gibbs}
\tr\left((H-\mu_F)D\right)-T\,\Ent(D)\ \geq\ -T\sum_{k\geq1}\log\left(1+e^{-x_k}\right),
\end{equation}
with equality if and only if $D=D^H_{\mu_F}$.
\end{lemma}

Here $\tr(HD)$ is defined as in \cref{def:A_bounded-below}.

\begin{proof}
Let $(e_i)_{i\geq1}$ be an orthonormal basis of eigenvectors of $D$, with eigenvalues $d_i\in[0,1]$, so that $\Ent(D)=\sum_{i\geq1}s(d_i)$, and let $p_{ik}:=|\langle\chi_k,e_i\rangle|^2$, which is doubly stochastic. Since $\tr(HD)<\infty$, every $e_i$ with $d_i>0$ lies in $\fdom(H)$ by \cref{lem:form-trace}. Moreover, for every $i$ with $d_i>0$, \cref{lem:A_reducing} applied to the basis $(\chi_k)_{k\geq1}$, for which $\Pi=1$, gives $q_H(e_i)=\sum_{k\geq1}\lambda_kp_{ik}$ and the series converges absolutely. Since $\sum_{k\geq1}p_{ik}=1$, we obtain
\[
q_H(e_i)-\mu_F=\sum_{k\geq1}p_{ik}(\lambda_k-\mu_F)=T\sum_{k\geq1}p_{ik}x_k .
\]
Since $\tr((H-\mu_F)D)=\tr(HD)-\mu_F\tr D$, the comment after \cref{def:A_bounded-below}, applied to the spectral decomposition $D=\sum_{i\geq1}d_iP_{e_i}$, gives
\begin{equation}\label{eq:gibbs-proof}
  \tr\left((H-\mu_F)D\right)=\sum_{i\geq1}d_i\left(q_H(e_i)-\mu_F\right)=T\sum_{i\geq1}\sum_{k\geq1}p_{ik}\,d_ix_k,
\end{equation}
(with the usual convention $0\cdot\infty=0$ for $i$ such that $d_i=0$).
The negative part of the double series is summable, since $x_k<0$ for finitely many $k$ and $\sum_{i\geq1}p_{ik}d_i\leq\sum_{i\geq1}p_{ik}=1$ for every $k$.
Thus the sum of the double series does not depend on the order of summation, and since it equals $\tr((H-\mu_F)D)<\infty$, the series converges absolutely. By \eqref{eq:FD-young} with $t=d_i$ and $x=x_k$,
\begin{equation}\label{eq:gibbs-termwise}
p_{ik}\,s(d_i)\leq p_{ik}\left(d_ix_k+\log\left(1+e^{-x_k}\right)\right)\qquad(i,k\geq1).
\end{equation}
We sum over $i$ and $k$. On the left-hand side, $\sum_{k\geq1}p_{ik}=1$ gives $\sum_{i\geq1}s(d_i)=\Ent(D)$. On the right-hand side, \eqref{eq:gibbs-proof} gives $\frac1T\tr((H-\mu_F)D)$ for the first summand, while for the second summand $\sum_{i\geq1}p_{ik}=1$ and \eqref{eq:H-heat} give 
\[
\sum_{k\geq1}\log\left(1+e^{-x_k}\right)\leq\sum_{k\geq1}e^{-x_k}=e^{\mu_F/T}\sum_{k\geq1}e^{-\lambda_k/T}<\infty.
\]
Hence
\[
T\,\Ent(D)\leq\tr\left((H-\mu_F)D\right)+T\sum_{k\geq1}\log\left(1+e^{-x_k}\right)<\infty,
\]
which is \eqref{eq:gibbs}.

If equality holds in \eqref{eq:gibbs}, then all the series above are convergent, and the series of the nonnegative differences between the right-hand and the left-hand sides of \eqref{eq:gibbs-termwise} has sum $0$. Hence equality holds in \eqref{eq:gibbs-termwise} for all $i,k$, and by \cref{lem:FD-young}, $d_i=\fFD(x_k)$ whenever $p_{ik}>0$. 
Now fix $i$. Since $\sum_{k\geq1}p_{ik}=1$, there is at least one $k$ with $p_{ik}>0$, and since $\fFD$ is injective, all the $k$ with $p_{ik}>0$ have the same $x_k$ and hence correspond to the same eigenvalue $\lambda_k=:\lambda^{(i)}$. Hence $e_i$ lies in the closed span of the $\chi_k$ such that $\lambda_k=\lambda^{(i)}$, that is, $e_i\in E_{\lambda^{(i)}}(H)$, and
\[
De_i=d_ie_i=\fFD(x_k)e_i=\fFD\big((\lambda^{(i)}-\mu_F)/T\big)e_i=D^H_{\mu_F} e_i .
\]
Since $(e_i)_{i\geq1}$ is a basis and both operators are bounded, $D=D^H_{\mu_F}$. Conversely, for $D=D^H_{\mu_F}$ we may take $e_i=\chi_i$, so that $p_{ik}=\delta_{ik}$, and \eqref{eq:gibbs-termwise} is an equality for all $i,k$, by \cref{lem:FD-young}.
\end{proof}

We conclude this subsection by showing that the mean-field operators of this paper satisfy the assumptions of this subsection.

\begin{lemma}\label{lem:FD-hrho}
Let $D\in\Hil_+$, $\rho=\rho_D$ and $H=\hrho$ as in \cref{lem:hrho}. Then $H$ has compact resolvent, satisfies \eqref{eq:H-heat}, and $D^H_{\mu_F}\in\Hil_+$ for every $\mu_F\in\R$. In particular, if $\mu_F$ is the Fermi level given by \cref{lem:FD-mu}, that is, $\tr D^H_{\mu_F}=N$, then $D^H_{\mu_F}\in\Adm$.
\end{lemma}

\begin{proof}
By \cref{lem:hrho}\ref{it:hrho-bounded}, $H$ has compact resolvent. By \eqref{eq:hrho-eigen-bounds}, $\lambda_k\geq\frac12\mu_k-\Cr$, so that, for every $\e>0$,
\[
\sum_{k\geq1}e^{-\e\lambda_k}\leq e^{\e\Cr}\sum_{k\geq1}e^{-\e\mu_k/2}=e^{\e\Cr}Z_{\e/2}<\infty,
\]
by \eqref{eq:heat-trace}, which is \eqref{eq:H-heat}. 

Fix $\mu_F\in\R$. Since $\chi_k\in\dom(\hrho)\subset\fdz$, \cref{lem:form-trace} gives $\tr(\Hz D^H_{\mu_F})=\sum_{k\geq1}\fFD(x_k)\qz(\chi_k)$. By \eqref{eq:hrho-two-sided}, $\qz(\chi_k)\leq2\big(q_\rho(\chi_k)+\Cr\big)=2(\lambda_k+\Cr)$, hence by the discussion at the beginning of this subsection
\[
\tr(\Hz D^H_{\mu_F})\leq2\sum_{k\geq1}\fFD(x_k)(\lambda_k+\Cr)=2\tr\left(HD^H_{\mu_F}\right)+2\Cr\tr D^H_{\mu_F}<\infty.
\]
Therefore $D^H_{\mu_F}\in\Hil_+$ by \cref{lem:H+char}. If moreover $\tr D^H_{\mu_F}=N$, then $D^H_{\mu_F}\in\Adm$, since $D^H_{\mu_F}\leq1$.
\end{proof}

\subsection{Proof: Fermi-Dirac states}\label{ssec:FD-proof}

Finally, we give the proof of \cref{thm:FD}.

\emph{Proof of \ref{it:FD-exist}.} The set $\Adm$ is nonempty: if $(e_k)_{k\geq1}$ is an orthonormal basis of eigenvectors of $\Hz$, then $\sum_{k\geq1}\gamma^N_kP_{e_k}\in\Adm$. By \cref{lem:FD-entropy}\ref{it:ent-bound} with $\e:=1/(4T)$, $\Ent$ is finite on $\Adm$, and
\[
T\,\Ent(D)\leq\tfrac14\tr(\Hz D)+T\,Z_{1/(4T)}\qquad(D\in\Adm).
\]
Together with \eqref{eq:E-coercive}, this gives
\begin{equation}\label{eq:FT-coercive}
\FT(D)\geq\tfrac14\tr(\Hz D)-C_\EE(N)-T\,Z_{1/(4T)}
\end{equation}
for every $D\in\Adm$. Hence $F_T(N)$ is finite, and by \eqref{eq:normH+}, every minimizing sequence $(D_n)_{n\geq1}$ is bounded in $\Hil$. By \cref{lem:Hil-wstar}, up to a subsequence, $D_n\wsto D$ in $\Hil$ for some $D\in\Hil_+$, and $D_n\to D$ in $\sS_1$ by \cref{lem:rellich}. In particular $\tr D=N$, and $D\leq1$ by \cref{lem:FD-entropy}\ref{it:ent-cont}, hence $D\in\Adm$. By \cref{lem:energy-basic}\ref{it:wlsc}, $\EE(D)\leq\liminf_n\EE(D_n)$, while by \cref{lem:FD-entropy}\ref{it:ent-cont} $\Ent(D_n)\to\Ent(D)$. Therefore
\[
\FT(D)\leq\liminf_{n\to\infty}\FT(D_n)=F_T(N),
\]
and $D$ is a minimizer. Moreover, $\EE(D_n)=\FT(D_n)+T\,\Ent(D_n)\to F_T(N)+T\,\Ent(D)=\EE(D)$, and Step 3 of the proof of \cref{thm:bounded} shows that $D_n\to D$ in $\Hil$.

\emph{Proof of \ref{it:FD-EL}.} Let $D$ be a minimizer and write $\rho=\rho_D$ and $H=\hrho$. Let $\mu_F$ be given by \cref{lem:FD-mu}, and define $D_*:=D^H_{\mu_F}$, which belongs to $\Adm$ by \cref{lem:FD-hrho}. Since $\Adm$ is convex, $D_t:=D+t(D_*-D)\in\Adm$ for every $t\in[0,1]$. By \cref{lem:first-variation}, with $B=D_*-D$,
\[
\EE(D_t)=\EE(D)+t\left(\tr(HD_*)-\tr(HD)\right)+o(t)\qquad(t\to0^+),
\]
where $\tr(H\,\cdot\,)$ is the linear functional of \cref{lem:hrho}\ref{it:hrho-trace}. By \eqref{eq:tr-hrho-dec}, it is equal to $\sum_{j\geq1}\nu_j\,q_\rho(\psi_j)$ for every $X\in\Hil_+$ and every spectral decomposition $X=\sum_{j\geq1}\nu_jP_{\psi_j}$.  This coincides with the expression of $\tr(HX)$ in \cref{def:A_bounded-below} used in \cref{lem:FD-gibbs}.

By \cref{lem:FD-entropy}\ref{it:ent-concave}, $\Ent(D_t)\geq(1-t)\Ent(D)+t\,\Ent(D_*)$. 

For $X\in\Adm$, define $\mathcal G(X):=\tr\left((H-\mu_F)X\right)-T\Ent(X)$.
Putting everything together and using the minimality of $D$ and the fact that $\mu_F\tr D_*=\mu_F N=\mu_F\tr D$, we obtain
\[
0\leq\FT(D_t)-\FT(D)\leq t\Big(\tr(HD_*)-T\,\Ent(D_*)-\tr(HD)+T\,\Ent(D)\Big)+o(t)=t\left(\mathcal G(D_*)-\mathcal G(D)\right)+o(t).
\]
Dividing by $t$ and letting $t\to0^+$ gives $\mathcal G(D)\leq\mathcal G(D_*)$. 

On the other hand, \cref{lem:FD-gibbs} applied to $D$ and to $D_*$ gives $\mathcal G(D)\geq-T\sum_{k\geq1}\log(1+e^{-x_k})=\mathcal G(D_*)$. Hence $\mathcal G(D)=\mathcal G(D_*)$, and the equality case of \cref{lem:FD-gibbs} gives $D=D_*=\fFD((H-\mu_F)/T)$, which is \eqref{eq:FD}. The Fermi level is unique, since any $\mu_F'$ with $D=\fFD((H-\mu_F')/T)$ satisfies $\tr D^H_{\mu_F'}=N$, and \cref{lem:FD-mu} applies. 

The expansion of $D$ is the definition of $D^H_{\mu_F}$, which does not depend on the choice of the basis $(\chi_k)_{k\geq1}$, and the expansion of $\rho$ follows from \cref{lem:density}\ref{it:density-dec}. 

Finally, by construction every $\chi_k$ is an eigenvector of $D$ with eigenvalue in $(0,1)$, so that $0<D<1$ and $D$ has infinite rank.

\emph{Proof of \ref{it:FD-ground}.} Let $D$, $\rho$, $H$, $\mu_F$ and $(\chi_k)_{k\geq1}$ be as in \ref{it:FD-EL}, and define $\gamma^T_k:=\fFD((\lambda_k(H)-\mu_F)/T)$. Since $\lambda_k(H)$ is nondecreasing in $k$ and $\fFD$ is decreasing, $\gamma^T$ is nonincreasing, and since all the $\gamma^T_k$ are positive, $\gamma^T=\spec D$. Recalling that $\mu_k=\lambda_k(\Hz)$, \eqref{eq:hrho-eigen-bounds} and the fact that $\fFD(x)\leq e^{-x}$ give
\[
\gamma^T_k\leq e^{(\mu_F-\lambda_k(H))/T}\leq e^{(\mu_F+\Cr)/T}e^{-\mu_k/(2T)} .
\]
Since $te^{-t/(2T)}\leq4Te^{-t/(4T)}$ for $t\geq0$ and $\mu_k\geq0$, \eqref{eq:heat-trace} gives
\[
\sum_{k\geq1}\gamma^T_k\mu_k\leq4Te^{(\mu_F+\Cr)/T}Z_{1/(4T)}<\infty,
\]
which is \eqref{eq:weyl-assumption}.

Next, $(\chi_k)_{k\geq1}$ is a state with occupation sequence $\gamma^T$, since $\chi_k\in\dom(H)\subset\fdz$ and, by \cref{lem:form-trace},
\[
\sum_{k\geq1}\gamma^T_k\qz(\chi_k)=\tr(\Hz D)<\infty ,
\]
and its density matrix is $D$. Hence $D\in\orb_{\gamma^T}$. 

Let $D'\in\orb_{\gamma^T}$. Then $D'\in\Adm$. Indeed, $\spec D'=\gamma^T$ and $\gamma^T_1<1$, therefore $D'\leq1$, and $\tr D'=N$. Moreover $\Ent(D')=\Ent(D)$, since the entropy only depends on the spectrum. Thus, by the minimality of $D$ for $\FT$ we have $\EE(D')\geq\EE(D)$, so $D$ is a ground state for $\gamma^T$.

Finally, $\hrho\chi_k=\lambda_k(\hrho)\chi_k$ and $\rho=\sum_{k\geq1}\gamma^T_k|\chi_k|^2$ by \ref{it:FD-EL}, which is \eqref{eq:sKS} with $\kappa_k=\lambda_k(\hrho)$.

\emph{Proof of \ref{it:FD-unique}.} Let $D_1,D_2$ be minimizers, with densities $\rho_1,\rho_2$, and for $t\in(0,1)$ define $D_t:=(1-t)D_1+tD_2\in\Adm$, whose density is $\rho_t=(1-t)\rho_1+t\rho_2$, by \cref{lem:density}\ref{it:density-lin}. The kinetic and external potential energies are affine in $t$. Since $\Dc$ is a symmetric bilinear form,
\[
\tfrac12\Dc(\rho_t,\rho_t)=(1-t)\tfrac12\Dc(\rho_1,\rho_1)+t\,\tfrac12\Dc(\rho_2,\rho_2)-\tfrac12t(1-t)\,\Dc(\rho_1-\rho_2,\rho_1-\rho_2).
\]
By convexity of $\Gxc$ and \cref{lem:FD-entropy}\ref{it:ent-concave},
\[
\int_\Omega\Gxc(\rho_t)\leq(1-t)\int_\Omega\Gxc(\rho_1)+t\int_\Omega\Gxc(\rho_2),\qquad-T\,\Ent(D_t)\leq-(1-t)T\,\Ent(D_1)-tT\,\Ent(D_2).
\]
Adding up, we obtain
\begin{align*}
  F_T(N)\leq\FT(D_t)&\leq(1-t)\FT(D_1)+t\,\FT(D_2)-\tfrac12t(1-t)\,\Dc(\rho_1-\rho_2,\rho_1-\rho_2)\\
  &=F_T(N)-\tfrac12t(1-t)\,\Dc(\rho_1-\rho_2,\rho_1-\rho_2),
\end{align*}
where the last equality uses the fact that $\FT(D_1)=\FT(D_2)=F_T(N)$.
Hence $\Dc(\rho_1-\rho_2,\rho_1-\rho_2)\leq0$, and $\rho_1=\rho_2$, since $\rho_1-\rho_2\in L^1\cap L^r$ is real valued and $w$ is of strictly positive type. Thus $D_1$ and $D_2$ have the same mean-field operator $H:=h_{\rho_1}=h_{\rho_2}$. By \ref{it:FD-EL}, for both $i=1,2$, $D_i=D^H_{\mu_{F,i}}$ with $\tr D^H_{\mu_{F,i}}=N$. Therefore, $\mu_{F,1}=\mu_{F,2}$ by \cref{lem:FD-mu}, and $D_1=D_2$.

\emph{Proof of \ref{it:FD-zero}.} Recall that $\Adm=\hull^=_{\gamma^N}$. Since $\gamma^N$ has finite rank, \eqref{eq:weyl-assumption} holds, and $\Ihulleq(\gamma^N)$ is attained at some $D_0\in\Adm$, by \cref{thm:bounded}\ref{it:bounded-hull}. Since $\Ent\geq0$,
\[
F_T(N)\leq\FT(D_0)\leq\EE(D_0)=\Ihulleq(\gamma^N)\qquad(T>0).
\]

Let $0<T\leq\frac14$, and let $D_T$ be a minimizer of $F_T(N)$. By \cref{lem:FD-entropy}\ref{it:ent-bound} with $\e=1$,
\begin{equation}\label{eq:FD-ent-T}
T\,\Ent(D)\leq T\tr(\Hz D)+T\,Z_1\leq\tfrac14\tr(\Hz D)+Z_1\qquad(D\in\Adm),
\end{equation}
so that, arguing as in \eqref{eq:FT-coercive}, $\FT(D_T)\geq\frac14\tr(\Hz D_T)-C_\EE(N)-Z_1$. Combining this with the fact that $\FT(D_T)=F_T(N)\leq\Ihulleq(\gamma^N)$, we have
\[
\tr(\Hz D_T)\leq M:=4\left(\Ihulleq(\gamma^N)+C_\EE(N)+Z_1\right),
\]
with $M$ independent of $T\in(0,\frac14]$. Hence, since $D_T\in\Adm=\hull^=_{\gamma^N}$, and by the first inequality in \eqref{eq:FD-ent-T},
\[
\Ihulleq(\gamma^N)\leq\EE(D_T)=F_T(N)+T\,\Ent(D_T)\leq F_T(N)+T(M+Z_1)\leq\Ihulleq(\gamma^N)+T(M+Z_1).
\]
Therefore $F_T(N)\to\Ihulleq(\gamma^N)$ and $\EE(D_T)\to\Ihulleq(\gamma^N)$ as $T\to0^+$. If $T_n\to0^+$ and $D_n$ is a minimizer of $F_{T_n}(N)$, then $(D_n)_{n\geq1}$ is a minimizing sequence for $\Ihulleq(\gamma^N)$, and, by \cref{thm:bounded}\ref{it:bounded-hull}, a subsequence converges in $\Hil$ to a minimizer of $\Ihulleq(\gamma^N)$.\qed

\begin{corollary}[Filling at zero temperature]\label{cor:FD-filling}
Let $\widetilde D$ be a minimizer of $\Ihulleq(\gamma^N)$, and write $\tilde\rho:=\rho_{\widetilde D}$, $\tilde h:=h_{\tilde\rho}$, and $\lambda_F:=\lambda_{\lceil N\rceil}(\tilde h)$. Then $\widetilde D$ commutes with all the spectral projections of $\tilde h$, $\widetilde D=1$ on every eigenspace of $\tilde h$ with eigenvalue smaller than $\lambda_F$, and $\widetilde D=0$ on every eigenspace with eigenvalue larger than $\lambda_F$.
\end{corollary}

\begin{proof}
We apply \cref{thm:hull-bounded} with $\gamma=\gamma^N$, and use its notation: for an eigenvalue $\mu$ of $\tilde h$, $\Pi_\mu$ is the orthogonal projection onto $\ker(\tilde h-\mu)$, and $J_\mu=\{j\geq1:\lambda_j(\tilde h)=\mu\}$, so that $\#J_\mu=\dim\ker(\tilde h-\mu)=\tr\Pi_\mu$.

We first note that, by the definition of $\gamma^N$,
\begin{equation}\label{eq:gammaN-filling}
\gamma^N_j=1\quad\text{if }j<\lceil N\rceil,\qquad\gamma^N_j=0\quad\text{if }j>\lceil N\rceil .
\end{equation}
Indeed, if $N\notin\N$ then $\lceil N\rceil=\lfloor N\rfloor+1$, and if $N\in\N$ then $\lceil N\rceil=N$ and $\gamma^N_{N+1}=N-\lfloor N\rfloor=0$.

By \cref{thm:hull-bounded}\ref{it:hb-commute}, $\widetilde D$ commutes with every $\Pi_\mu$. Since $\tilde h$ has compact resolvent, every spectral projection of $\tilde h$ is of the form $\mathbf 1_B(\tilde h)=\sum_{\mu\in B}\Pi_\mu$, the sum running over the eigenvalues $\mu\in B$ of $\tilde h$ and converging strongly. Hence $\widetilde D$ commutes with all the spectral projections of $\tilde h$. In particular $\widetilde D\Pi_\mu=\Pi_\mu\widetilde D\Pi_\mu$, so that $\widetilde D=1$ on $\ker(\tilde h-\mu)$ if and only if $\Pi_\mu\widetilde D\Pi_\mu=\Pi_\mu$, and $\widetilde D=0$ on $\ker(\tilde h-\mu)$ if and only if $\Pi_\mu\widetilde D\Pi_\mu=0$. Moreover, since $\Pi_\mu$ has finite rank, \eqref{eq:trace-cyclic} gives $\tr(\Pi_\mu\widetilde D\Pi_\mu)=\tr(\Pi_\mu\widetilde D)$.

Since $\lambda_j(\tilde h)$ is nondecreasing in $j$, if $\mu<\lambda_F=\lambda_{\lceil N\rceil}(\tilde h)$ then every $j\in J_\mu$ satisfies $j<\lceil N\rceil$, and if $\mu>\lambda_F$ then every $j\in J_\mu$ satisfies $j>\lceil N\rceil$.

Let $\mu<\lambda_F$ be an eigenvalue of $\tilde h$. By \eqref{eq:gammaN-filling}, $\gamma^N_j=1$ for every $j\in J_\mu$, so that \cref{thm:hull-bounded}\ref{it:hb-trace} gives
\[
\tr(\Pi_\mu\widetilde D\Pi_\mu)=\tr(\Pi_\mu\widetilde D)=\#J_\mu=\tr\Pi_\mu .
\]
Since $\widetilde D\leq1$, we have $\langle x,\Pi_\mu\widetilde D\Pi_\mu x\rangle\leq\|\Pi_\mu x\|_2^2=\langle x,\Pi_\mu x\rangle$ for every $x$, that is, $\Pi_\mu-\Pi_\mu\widetilde D\Pi_\mu\geq0$. This operator has trace $0$, hence it vanishes, and $\Pi_\mu\widetilde D\Pi_\mu=\Pi_\mu$.

Let $\mu>\lambda_F$ be an eigenvalue of $\tilde h$. By \eqref{eq:gammaN-filling}, $\gamma^N_j=0$ for every $j\in J_\mu$, so that \cref{thm:hull-bounded}\ref{it:hb-trace} gives $\tr(\Pi_\mu\widetilde D\Pi_\mu)=\tr(\Pi_\mu\widetilde D)=0$. Since $\Pi_\mu\widetilde D\Pi_\mu\geq0$, it vanishes.
\end{proof}

\begin{remark}[Fractional filling]\label{rem:FD-fractional}
\Cref{cor:FD-filling} says nothing about the eigenspace of $\lambda_F$. In order to describe it, let $k_0:=\min J_{\lambda_F}-1$ and $k_1:=\max J_{\lambda_F}$, so that $J_{\lambda_F}=\{k_0+1,\dots,k_1\}$. Then $k_0<\lceil N\rceil\leq k_1$ since $\lambda_{\lceil N\rceil}(\tilde h)=\lambda_F$. By \eqref{eq:gammaN-filling}, $\gamma^N_j=1$ for $j\leq k_0$ and $\gamma^N_j=0$ for $j>k_1$. Therefore
\[
N=\sum_{j\geq1}\gamma^N_j=k_0+\sum_{j\in J_{\lambda_F}}\gamma^N_j ,
\]
hence, by \cref{thm:hull-bounded}\ref{it:hb-trace},
\[
\tr\big(\Pi_{\lambda_F}\widetilde D\big)=N-k_0 .
\]
In other words, the eigenspace of $\lambda_F$ carries exactly the $N-k_0$ particles which do not fit in the $k_0$ eigenvectors below it. Since $k_0\leq\lceil N\rceil-1<N\leq\lceil N\rceil\leq k_1$, we have $0<N-k_0\leq k_1-k_0=\dim\ker(\tilde h-\lambda_F)$. Hence this eigenspace is completely filled if $N=k_1$, while it is \emph{fractionally filled} if $N<k_1$. We stress that, in the latter case, \cref{thm:hull-bounded} only determines the trace of the restriction of $\widetilde D$ to $\ker(\tilde h-\lambda_F)$, and not the restriction itself.
\end{remark}

\section*{Acknowledgements}
The author wishes to thank Prof.~I.M.~Sigal for introducing him to the Kohn-Sham problem with prescribed occupation numbers, and for his advice and discussions in the early stages of the project.

Special thanks go to the author's advisor, Prof.~R.L.~Jerrard, for his support while the author completed this project alongside his dissertation work.

This research was supported by an Ontario Graduate Scholarship, administered by the School of Graduate Studies of the University of Toronto.

\medskip

During the preparation of this manuscript the author used Claude (Anthropic), an AI language model, to proofread the text, to review it for clarity, consistency of notation and typographical errors, and to assist with typesetting. Conversations with Claude also helped the author locate, in the computational chemistry literature, the techniques underlying the calculus of the second variation on the orbit, and were useful in studying Ky Fan's minimum principle. 

All results and proofs, and their verification, are the author's own. The author takes full responsibility for the content of the paper.

\appendix
\section{Toolbox}\label{sec:appendix}
The main purpose of this appendix is to fix terminology and collect some classical tools used in the paper, with references. In particular, \cref{ssec:toolbox} contains classical inequalities, most of which are only used in the examples of \cref{sec:examples}, while \cref{ssec:trace_class_ops,ssec:A_forms,ssec:A_kyfan} recall some results on trace-class operators, quadratic forms and min-max values. On the other hand, \cref{ssec:useful-estimate} contains a useful interpolation inequality.

\subsection{Classical inequalities}\label{ssec:toolbox}

\begin{lemma}[Sobolev's inequality]\label{lem:A_sobolev}
For $u\in H^1(\R^3)$,
\begin{equation}\label{eq:sobolev}
\|\nabla u\|_2^2\geq S_3\|u\|_6^2,\qquad S_3=3\left(\frac\pi2\right)^{4/3}\approx 5.478,
\end{equation}
and the constant $S_3$ is sharp.
\end{lemma}

We refer to \cite[Thm.~8.3]{LiebLoss2001}. Extending functions of $H^1_0(\Omega)$ by zero, \eqref{eq:sobolev} holds on $H^1_0(\Omega)$ for every open $\Omega$.

\begin{lemma}[Hardy's inequality]\label{lem:A_hardy}
For $u\in H^1(\R^3)$ and $y\in\R^3$,
\begin{equation}\label{eq:hardy}
\int_{\R^3}\frac{|u(x)|^2}{|x-y|^2}\dd x\leq4\int_{\R^3}|\nabla u|^2\dd x.
\end{equation}
Consequently,
\begin{equation}\label{eq:hardy_consequences}
  \int_{\R^3}\frac{|u(x)|^2}{|x-y|}\dd x\leq2\|u\|_2\|\nabla u\|_2\leq\|u\|_2^2+\|\nabla u\|_2^2=\|u\|_{H^1}^2.
\end{equation}
\end{lemma}

Several inequalities are called \emph{Hardy's inequality} in the literature. For the specific form of \eqref{eq:hardy}, see \cite[\S 5.10, Problem 16]{Evans2010}.

\begin{lemma}[Sobolev's inequality for $(-\Delta)^{1/4}$]\label{lem:A_sobolev-half}
For $u\in H^{1/2}(\R^3)$,
\begin{equation}\label{eq:sobolev-half}
\|u\|_3^2\leq C_{1/2}\,\big\|(-\Delta)^{1/4}u\big\|_2^2,
\qquad C_{1/2}=(2\pi^2)^{-1/3},
\end{equation}
and the constant is sharp.
\end{lemma}

See \cite[Thm.~8.4]{LiebLoss2001}; the sharp constant is due to \cite{Lieb1983a}.

\begin{lemma}[Kato's inequality]\label{lem:A_kato}
For $u\in H^{1/2}(\R^3)$ and $y\in\R^3$,
\begin{equation}\label{eq:kato}
\int_{\R^3}\frac{|u(x)|^2}{|x-y|}\dd x\leq\frac\pi2\big\|(-\Delta)^{1/4}u\big\|_2^2 ,
\end{equation}
and the constant $\frac\pi2$ is sharp.
\end{lemma}

This inequality is due to Kato \cite[Ch.~V, \S5.4]{Kato1995}. The sharpness of the constant $\frac\pi2$ follows from \cite{Herbst1977}; equality is not attained.

\begin{lemma}[Hardy-Littlewood-Sobolev]\label{lem:HLS}
Let $0<\lambda<3$ and $p_\lambda:=\frac{6}{6-\lambda}\in(1,2)$. There is a constant $C_\lambda$ such that
\begin{equation}\label{eq:HLS-lambda}
\int_{\R^3}\int_{\R^3}\frac{|f(x)||g(y)|}{|x-y|^\lambda}\dd x\dd y\leq C_\lambda\|f\|_{p_\lambda}\|g\|_{p_\lambda}\qquad\text{for all }f,g\in L^{p_\lambda}(\R^3).
\end{equation}
Moreover, for $f\in L^{p_\lambda}(\R^3)$,
\[
\int_{\R^3}\int_{\R^3}\frac{\overline{f(x)}f(y)}{|x-y|^\lambda}\dd x\dd y=c_\lambda\int_{\R^3}|\hat f(\xi)|^2|\xi|^{\lambda-3}\dd\xi
\]
for some $c_\lambda>0$; in particular the left side is nonnegative, and vanishes only if $f=0$.
\end{lemma}

See \cite[Thm.~4.3]{LiebLoss2001} for \eqref{eq:HLS-lambda} and \cite[Thm.~5.9, Cor.~5.10]{LiebLoss2001} for the Fourier representation.

\begin{lemma}[Hoffmann-Ostenhof inequality]\label{lem:A_HO}
Let $(\phi_j)_{j\geq1}\subset H^1(\Omega)$ and $(\gamma_j)_{j\geq 1}\subset[0,+\infty)$ be such that $\allowbreak \sum_{j\geq1}\gamma_j\|\phi_j\|_{H^1}^2<\infty$, and $\rho=\sum_{j\geq1}\gamma_j|\phi_j|^2$. Then $\sqrt\rho\in H^1(\Omega)$ and
\begin{equation}\label{eq:A_HO}
\int_\Omega\left|\nabla\sqrt{\rho}\right|^2\leq\sum_{j\geq1}\gamma_j\|\nabla\phi_j\|_2^2 .
\end{equation}
If moreover $\phi_j\in H^1_0(\Omega)$ for every $j$ with $\gamma_j>0$, then $\sqrt\rho\in H^1_0(\Omega)$.
\end{lemma}

This inequality is due to M.~and T.~Hoffmann-Ostenhof \cite{HoffmannOstenhof1977}; see \cite{Lieb1983b} for a mathematically rigorous discussion.

\subsection{An interpolation inequality}\label{ssec:useful-estimate}

\begin{lemma}\label{lem:tail-interp}
Let $\Hz$ satisfy \ref{H:sob}, let $0<\beta<1-\frac1{\ps}$, and let $\theta_\beta:=\frac{\beta\ps}{\ps-1}\in(0,1)$. Define
\begin{equation}\label{eq:Kbeta}
K_\beta:=(1-\theta_\beta)\left(2\theta_\beta\Cz\right)^{\frac{\theta_\beta}{1-\theta_\beta}}.
\end{equation}
Then for every measurable set $\Omega'\subset\Omega$, every $\rho\in L^1(\Omega')$ with $\rho\geq0$, every $u\in\fdz$ and every $c\in\R$,
\begin{equation}\label{eq:tail-interp}
|c|\int_{\Omega'}\rho^\beta|u|^2\leq\frac12\left(\qz(u)+\|u\|_2^2\right)+K_\beta\,|c|^{\frac{1}{1-\theta_\beta}}\,\|\rho\|_{L^1(\Omega')}^{\frac{\beta}{1-\theta_\beta}}\|u\|_2^2 .
\end{equation}
\end{lemma}

\begin{proof}
Write $m:=\|\rho\|_{L^1(\Omega')}$ and $\theta:=\theta_\beta$. H\"older's inequality with exponents $\beta^{-1}$ and $(1-\beta)^{-1}$ gives $\int_{\Omega'}\rho^\beta|u|^2\leq m^\beta\|u\|_{2/(1-\beta)}^2$. Since $2<\frac{2}{1-\beta}<2\ps$, and $\frac{1-\beta}{2}=\frac{1-\theta}{2}+\frac{\theta}{2\ps}$, the interpolation inequality for $L^p$ norms and \eqref{eq:H-sobolev} give
\[
|c|\int_{\Omega'}\rho^\beta|u|^2\leq|c|m^\beta\|u\|_2^{2(1-\theta)}\|u\|_{2\ps}^{2\theta}\leq|c|m^\beta\Cz^\theta\|u\|_2^{2(1-\theta)}X^\theta,\qquad X:=\qz(u)+\|u\|_2^2 .
\]
Young's inequality $ab\leq\theta a^{1/\theta}+(1-\theta)b^{1/(1-\theta)}$, applied to $a=(\e X)^{\theta}$ and $b=\e^{-\theta}y$ with $y:=|c|m^\beta\Cz^\theta\|u\|_2^{2(1-\theta)}$ and $\theta\e=\frac12$, gives
\[
X^\theta y\leq\frac12X+(1-\theta)(2\theta)^{\frac{\theta}{1-\theta}}y^{\frac{1}{1-\theta}}=\frac12X+K_\beta|c|^{\frac{1}{1-\theta}}m^{\frac{\beta}{1-\theta}}\|u\|_2^2 ,
\]
which is \eqref{eq:tail-interp}.
\end{proof}

For $\Hz=-\Delta$, $\ps=3$ and $\Cz=S_3^{-1}$, one gets
$K_\beta=\frac{2-3\beta}{2}\left(\frac{3\beta}{S_3}\right)^{\frac{3\beta}{2-3\beta}}$,
where $S_3$ is the Sobolev constant of \eqref{eq:sobolev}. In particular, $\beta=\frac13$
corresponds to $\theta=\frac12$, Young's inequality reduces to $xy\leq\frac12x^2+\frac12y^2$,
and $K_{1/3}=\frac1{2S_3}\approx0.0913$.

Actually, for $\Hz=-\Delta$ one may use the homogeneous inequality \eqref{eq:sobolev}
instead of \eqref{eq:H-sobolev}, removing the term $\frac12\|u\|_2^2$ on the right-hand
side of \eqref{eq:tail-interp}.

\subsection{Trace-class operators}\label{ssec:trace_class_ops}

In this subsection $\Omega\subset\R^3$ is any open set, all operators act on $L^2(\Omega)$, ``bounded'' means bounded on $L^2(\Omega)$, and $\|B\|$ is the operator norm of the bounded linear operator $B:L^2(\Omega)\to L^2(\Omega)$. General references are \cite[Sect.~VI.6]{ReedSimon1} and \cite[Chs.~1-3]{SimonTrace2005}.

\begin{definition}[Trace class]\label{def:A_trace-class}
Let $(\phi_k)_{k\geq 1}$ be an orthonormal basis of $L^2(\Omega)$. For a bounded operator $A$ let $|A|:=(A^*A)^{1/2}$. We say that $A$ is \emph{trace class}, and write $A\in\sS_1$, if
\[
\|A\|_{\sS_1}:=\tr|A|=\sum_{k\geq1}\langle\phi_k,|A|\phi_k\rangle<\infty.
\]
For $A\in\sS_1$, the \emph{trace} of $A$ is $\tr A:=\sum_{k\geq1}\langle\phi_k,A\phi_k\rangle$.
\end{definition}

\begin{proposition}[Basic properties]\label{prop:A_trace-basic}
$(\sS_1,\|\cdot\|_{\sS_1})$ is a Banach space, and every $A\in\sS_1$ is compact with $\|A\|\leq\|A\|_{\sS_1}$. For $A\in\sS_1$, the series defining $\tr A$ converges absolutely, neither the series defining $\tr A$ nor the series defining $\|A\|_{\sS_1}$ depend on the choice of the basis, and
\begin{equation}\label{eq:trace-basic}
|\tr A|\leq\|A\|_{\sS_1},\qquad\tr(A^*)=\overline{\tr A}.
\end{equation}
Moreover, $\sS_1$ is a two-sided ideal: for every $A\in\sS_1$ and every bounded $B$,
\begin{equation}\label{eq:S1-ideal}
\|AB\|_{\sS_1}\leq\|A\|_{\sS_1}\|B\|,\qquad\|BA\|_{\sS_1}\leq\|B\|\,\|A\|_{\sS_1},
\end{equation}
and the trace is linear and cyclic:
\begin{equation}\label{eq:trace-cyclic}
\tr(AB)=\tr(BA)\qquad\text{for every }A\in\sS_1\text{ and every bounded }B.
\end{equation}
In particular, for every bounded $B$ the linear functional $A\mapsto\tr(BA)$ is continuous on $\sS_1$, with $|\tr(BA)|\leq\|B\|\,\|A\|_{\sS_1}$.
\end{proposition}

We write $A\geq0$ if $\langle u,Au\rangle\geq0$ for all $u\in L^2(\Omega)$. Since $L^2(\Omega)$ is a complex Hilbert space, the polarization identity shows that a bounded operator $A$ is self-adjoint if and only if $\langle u,Au\rangle\in\R$ for every $u$; in particular, every $A\geq0$ is self-adjoint.

\begin{definition}[Rank-one operators]\label{def:A_rank-one}
For $\varphi,\chi\in L^2(\Omega)$ we write $|\varphi\rangle\langle\chi|$ for the rank-one operator $u\mapsto\langle\chi,u\rangle\varphi$, and
\[
P_\varphi:=|\varphi\rangle\langle\varphi|,\qquad\text{i.e.}\qquad P_\varphi u=\langle \varphi,u\rangle \varphi\qquad(u\in L^2(\Omega)).
\]
\end{definition}

The following lemma follows from the previous definition by direct computations.

\begin{lemma}[Rank-one identities]\label{lem:A_rank-one}
Let $\varphi,\chi\in L^2(\Omega)$.
\begin{enumerate}[(i)]
  \item $P_\varphi\geq0$, since $\langle u,P_\varphi u\rangle=|\langle \varphi,u\rangle|^2$, and $\|P_\varphi\|_{\sS_1}=\tr P_\varphi=\|\varphi\|_2^2$. If $\|\varphi\|_2=1$, then $P_\varphi$ is the orthogonal projection onto $\operatorname{span}\{\varphi\}$.
  \item For every bounded operator $B$,
  \begin{equation}\label{eq:BPB}
  \tr(BP_\varphi)=\langle\varphi,B\varphi\rangle,\qquad BP_\varphi B^*=P_{B\varphi}.
  \end{equation}
  \item $\left(|\varphi\rangle\langle\chi|\right)^*=|\chi\rangle\langle\varphi|$, and $B|\varphi\rangle\langle\chi|=|B\varphi\rangle\langle\chi|$ and $|\varphi\rangle\langle\chi|B=|\varphi\rangle\langle B^*\chi|$ for every bounded $B$.
  \item The following polarization identity holds:
  \begin{equation}\label{eq:polarization-op}
  |\varphi\rangle\langle\chi|=\frac14\sum_{k=0}^{3}i^k\,P_{\varphi+i^k\chi} .
  \end{equation}
\end{enumerate}
\end{lemma}

\begin{lemma}[Rank-one decompositions]\label{lem:A_rank-one-dec}
Let $\tau_i\in\R$ and $f_i\in L^2(\Omega)$, $i\geq1$, with $\sum_{i\geq1}|\tau_i|\|f_i\|_2^2<\infty$. Then the series $A=\sum_{i\geq1}\tau_iP_{f_i}$ converges absolutely in $\sS_1$ to a self-adjoint operator, and
\begin{equation}\label{eq:rank-one-sum}
\tr(BA)=\sum_{i\geq1}\tau_i\langle f_i,Bf_i\rangle\qquad\text{for every bounded }B .
\end{equation}
If all $\tau_i\geq0$, then $A\geq0$ and $\tr A=\sum_{i\geq1}\tau_i\|f_i\|_2^2$.
\end{lemma}

The series converges absolutely since $\|P_{f_i}\|_{\sS_1}=\|f_i\|_2^2$, and \eqref{eq:rank-one-sum} follows from the continuity of $A\mapsto\tr(BA)$ and \eqref{eq:BPB}. We call such a series a \emph{rank-one decomposition} of $A$. We note that the $f_i$ need not be orthogonal.

\begin{proposition}[Spectral decomposition]\label{prop:A_spectral-dec}
Let $A\in\sS_1$ be self-adjoint. Then
\begin{equation}\label{eq:spectral-dec}
A=\sum_{j\geq1}a_jP_{\psi_j},\qquad\|A\|_{\sS_1}=\sum_{j\geq1}|a_j|,\qquad\tr A=\sum_{j\geq1}a_j ,
\end{equation}
where the series converges absolutely in $\sS_1$, hence also in operator norm, and $(\psi_j)_{j\geq1}$ is an orthonormal family of eigenvectors of $A$ with eigenvalues $a_j\in\R$, containing every nonzero eigenvalue with its multiplicity; if $A$ has finite rank, the remaining $\psi_j$ are chosen in $\ker A$ and $a_j=0$.
\end{proposition}

This is the spectral theorem for compact self-adjoint operators, see e.g.\ \cite[Thm.~6.11]{Brezis2011}; the formula for $\|A\|_{\sS_1}$ follows since $|A|=\sum_{j\geq1}|a_j|P_{\psi_j}$. We make the following comments.
\begin{itemize}
  \item \eqref{eq:spectral-dec} is a rank-one decomposition which we call a \emph{spectral decomposition} of $A$.
    \item Each nonzero eigenvalue has a finite-dimensional eigenspace, so the $\psi_j$ with $a_j\neq0$ are determined up to relabeling and a unitary change of basis in each eigenspace.
  \item If $A\geq0$, then $a_j\geq0$ and $\|A\|_{\sS_1}=\tr A$.
\end{itemize}

\begin{proposition}[Density]\label{lem:density}
Let $A\in\sS_1$ be self-adjoint. There is a unique real-valued $\rho_A\in L^1(\Omega)$, the \emph{density} of $A$, such that
\begin{equation}\label{eq:rhoA-dual}
\int_\Omega V\rho_A=\tr(VA)\qquad\text{for every }V\in L^\infty(\Omega),
\end{equation}
where $V$ acts by multiplication. Moreover:
\begin{enumerate}[(i)]
\item\label{it:density-dec} for every rank-one decomposition $A=\sum_{i\geq1}\tau_iP_{f_i}$, we have $\rho_A=\sum_{i\geq1}\tau_i|f_i|^2$, the series converging absolutely in $L^1(\Omega)$; in particular $\rho_A=\sum_{j\geq1}a_j|\psi_j|^2$ for the spectral decomposition \eqref{eq:spectral-dec};
\item\label{it:density-lin} $A\mapsto\rho_A$ is $\R$-linear, and $\|\rho_A\|_1\leq\|A\|_{\sS_1}$; in particular $\|\rho_A-\rho_B\|_1\leq\|A-B\|_{\sS_1}$;
\item\label{it:density-pos} if $A\geq0$, then $\rho_A\geq0$ and $\|\rho_A\|_1=\tr A$.
\end{enumerate}
\end{proposition}

\begin{proof}
Uniqueness: if $f\in L^1(\Omega)$ satisfies $\int_\Omega Vf=0$ for every $V\in L^\infty(\Omega)$, then choosing $V=\overline{f}/|f|$ on $\{f\neq0\}$ and $V=0$ elsewhere gives $\|f\|_1=0$.

Existence and \ref{it:density-dec}: let $A=\sum_{i\geq1}\tau_iP_{f_i}$ be a rank-one decomposition. Since $\||f_i|^2\|_1=\|f_i\|_2^2$, the series $g:=\sum_{i\geq1}\tau_i|f_i|^2$ converges absolutely in $L^1(\Omega)$. For $V\in L^\infty(\Omega)$, \eqref{eq:rank-one-sum} gives
\[
\tr(VA)=\sum_{i\geq1}\tau_i\langle f_i,Vf_i\rangle=\sum_{i\geq1}\tau_i\int_\Omega V|f_i|^2=\int_\Omega Vg ,
\]
the last equality by $L^1$ convergence. Hence $g$ satisfies \eqref{eq:rhoA-dual}, and by uniqueness it does not depend on the decomposition. Since a spectral decomposition always exists, this proves existence and \ref{it:density-dec}.

\ref{it:density-lin} Linearity follows from uniqueness, since the right-hand side of \eqref{eq:rhoA-dual} is linear in $A$. By \ref{it:density-dec} for the spectral decomposition, $\|\rho_A\|_1\leq\sum_{j\geq1}|a_j|=\|A\|_{\sS_1}$. The last claim follows from the fact that $\rho_A-\rho_B=\rho_{A-B}$ by linearity.

\ref{it:density-pos} If $A\geq0$, then expanding $A$ as in \eqref{eq:spectral-dec}, we have $a_j\geq0$ for every $j$, so $\rho_A\geq0$ by \ref{it:density-dec}, and $V=1$ in \eqref{eq:rhoA-dual} gives $\|\rho_A\|_1=\tr A$.
\end{proof}

\begin{remark}\label{rem:A_density-kernel}
The notation $\rho_A(x)$ is motivated as follows. With the spectral decomposition \eqref{eq:spectral-dec}, $A$ is the integral operator with kernel
\[
A(x,y)=\sum_{j\geq1}a_j\,\psi_j(x)\overline{\psi_j(y)},\qquad|A(x,y)|\leq\sqrt{\rho_{|A|}(x)\rho_{|A|}(y)},
\]
the series converging absolutely in $L^2(\Omega\times\Omega)$ and, by the Cauchy-Schwarz inequality, absolutely for a.e.\ $(x,y)$. Thus $\rho_A$ is formally the value of the kernel on the diagonal, $\rho_A(x)=A(x,x)$, although the diagonal is a null set in $\Omega\times\Omega$.
\end{remark}

For a compact $A\geq0$ we enumerate its nonzero eigenvalues in nonincreasing order as $\nu_1(A)\geq\nu_2(A)\geq\dots$, repeated with multiplicity and padded with zeros if there are only finitely many of them; thus $\spec A=(\nu_k(A))_{k\geq1}$.

\begin{theorem}[Courant-Fischer max-min principle]\label{thm:A_maxmin}
Let $D\geq0$ be a compact operator on $L^2(\Omega)$. Then, for every $k\geq1$,
\begin{equation}\label{eq:maxmin}
\nu_k(D)=\max_{\substack{V\subset L^2(\Omega)\\ \dim V=k}}\ \min_{\substack{v\in V\\ \|v\|_2=1}}\langle v,Dv\rangle .
\end{equation}
\end{theorem}
See e.g.\ \cite[Ch.~28]{Lax2002}.

\begin{proposition}[Ky Fan's maximum principle]\label{lem:A_kyfan-max}
Let $D\geq0$ be a compact operator on $L^2(\Omega)$. Then, for every $k\geq1$,
\begin{equation}\label{eq:A_kyfan}
\sum_{i=1}^k\nu_i(D)=\max\left\{\tr(PD):\ P\ \text{an orthogonal projection of rank }k\right\}.
\end{equation}
\end{proposition}

This is due to Ky Fan \cite{KyFan1949}; see also \cite[Ch.~III]{Bhatia1997}. Both references treat matrices, so we include a short proof for compact operators.

\begin{proof}
The operator $D\geq0$ is compact and self-adjoint, so by the spectral theorem, there is an orthonormal family $(\psi_l)_{l\geq1}$ with $D\psi_l=\nu_l(D)\psi_l$ and $D=\sum_{l\geq1}\nu_l(D)P_{\psi_l}$. If $D$ has finite rank $r$, the $\psi_l$ with $l>r$ are chosen in $\ker D$, which is infinite-dimensional because $L^2(\Omega)$ is. If $\operatorname{Ran}P=\operatorname{span}\{\psi_1,\dots,\psi_k\}$, then $\tr(PD)=\sum_{i=1}^ k\nu_i(D)$. Hence the right-hand side of \eqref{eq:A_kyfan} is at least the left-hand side.

Conversely, let $P$ be an orthogonal projection of rank $k$. Since $P$ has finite rank, $P\in\sS_1$ and so \eqref{eq:trace-cyclic} gives $\tr(PD)=\tr(P\cdot PD)=\tr(PDP)$. The operator $PDP$ is nonnegative, has rank at most $k$, and satisfies $\langle x,PDPx\rangle=\langle x,Dx\rangle$ for $x\in\operatorname{Ran}P$. Its eigenvectors for nonzero eigenvalues lie in $\operatorname{Ran}P$. We claim that $\nu_i(PDP)\leq\nu_i(D)$ for every $i$. This is trivial if $\nu_i(PDP)=0$. Otherwise, the maximum in \eqref{eq:maxmin} for $PDP$ is attained on the span $V\subset\operatorname{Ran}P$ of its first $i$ eigenvectors, and since $PDP$ and $D$ have the same quadratic form on $V$, \eqref{eq:maxmin} for $D$ gives $\nu_i(PDP)=\min_{v\in V,\,\|v\|_2=1}\langle v,Dv\rangle\leq\nu_i(D)$. Summing over $i\leq k$ gives $\tr(PD)\leq\sum_{i=1}^k\nu_i(D)$.
\end{proof}

\begin{proposition}[Weak-$\star$ convergence and continuity of the spectrum]\label{prop:A_weakstar}\hfil
\begin{enumerate}[(a)]
\item\label{it:S1-dual}
$\sS_1$ is the dual of the Banach space $\mathcal K$ of compact operators, with the pairing $(A,K)\mapsto\tr(AK)$. Thus $A_n\wsto A$ in $\sS_1$ means that $\tr(A_nK)\to\tr(AK)$ for every compact $K$. Bounded sequences in $\sS_1$ have weakly-$\star$ convergent subsequences. Conversely, weakly-$\star$ convergent sequences are bounded, and if $A_n\wsto A$ then $\|A\|_{\sS_1}\leq\liminf_n\|A_n\|_{\sS_1}$.
\item\label{it:S1-closed}
An operator $A\in\sS_1$ is determined by the numbers $\tr(AP_f)=\langle f,Af\rangle$, $f\in L^2(\Omega)$. If $A_n\wsto A$ in $\sS_1$ and every $A_n$ is self-adjoint (resp.\ nonnegative), then so is $A$.
\item\label{it:S1-scheffe}
If $A_n\geq0$, $A_n\wsto A$ in $\sS_1$ and $\tr A_n\to\tr A$, then $\|A_n-A\|_{\sS_1}\to0$.
\item\label{it:lidskii}
If $A,B\geq0$ are compact, then
\[
|\nu_k(A)-\nu_k(B)|\leq\|A-B\|\qquad\text{for every }k\geq1,
\]
and if moreover $A-B\in\sS_1$, then
\[
\sum_{k\geq1}|\nu_k(A)-\nu_k(B)|\leq\|A-B\|_{\sS_1} .
\]
Consequently, $A\mapsto\spec A=(\nu_k(A))_{k\geq1}$ is $1$-Lipschitz from the positive cone of $\sS_1$ to $\ell^1$.
\end{enumerate}
\end{proposition}

We give references and comments for each item.
\begin{itemize}
  \item[(a)] The duality is \cite[Thm.~VI.26]{ReedSimon1}. Since $\mathcal K$ is separable, the sequential compactness follows from \cite[Cor.~3.30]{Brezis2011}, and the boundedness and lower semicontinuity of the norm from \cite[Prop.~3.13]{Brezis2011}.
  \item[(b)] The first claim follows from polarization. Since rank-one operators are compact, $\langle f,Af\rangle=\lim_n\langle f,A_nf\rangle$ is real (resp.\ nonnegative) for every $f$.
  \item[(c)] This follows from \cite[Thm.~2.20]{SimonTrace2005}: weak-$\star$ convergence implies weak operator convergence (test against the compact operators $|g\rangle\langle f|$), and $\|A_n\|_{\sS_1}=\tr A_n\to\tr A=\|A\|_{\sS_1}$ since $A\geq0$ by \ref{it:S1-closed}. It is a non-abelian analogue of Scheff\'e's lemma~\cite{Scheffe1947} (i.e.\ $f_n\geq0$, $f_n\to f$ a.e.\ and $\int f_n\to\int f$ imply $f_n\to f$ in $L^1$).
  \item[(d)] The first inequality is Weyl's inequality, which follows from \eqref{eq:maxmin}. The second is the Lidskii-Mirsky inequality (see \cite{Kato1987}). Kato states it for suitable extended enumerations of the eigenvalues, which here consist of the nonzero eigenvalues together with possibly some zeros; since the decreasing ordering minimizes $\sum_{k\geq1}|\alpha_k-\beta_k|$ among all pairings of two nonnegative sequences $(\alpha_k)_{k\geq 1}$, $(\beta_k)_{k\geq 1}$ tending to zero, it holds in particular for the ordering above. In words, the spectrum, counted with multiplicity, depends continuously on the operator in $\sS_1$.
\end{itemize}

\subsection{Semibounded operators and quadratic forms}\label{ssec:A_forms}

In this subsection we collect some results concerning the correspondence between self-adjoint operators that are bounded below and their quadratic forms. This is used to define the operator $\hrho$ in \cref{sec:EL}. The general reference is \cite[Sect.~VIII.6]{ReedSimon1}.

Let $B$ be a nonnegative self-adjoint operator on $L^2(\Omega)$, possibly unbounded, with domain $\dom(B)$. By the spectral theorem \cite[Sect.~VIII.3]{ReedSimon1}, $B$ has a nonnegative self-adjoint square root $B^{1/2}$, with $\dom(B)\subset \dom (B^{1/2})$ and $\langle f,Bf\rangle=\|B^{1/2}f\|_2^2$ for $f\in \dom(B)$.

\begin{definition}[Form domain and quadratic form of a nonnegative operator]\label{def:A_form}
Let $B\geq0$ be self-adjoint. The \emph{form domain} of $B$ is $\fdom(B):=\dom(B^{1/2})$, and for every $f\in L^2(\Omega)$ we set
\begin{equation}\label{eq:qB}
q_B(f):=\langle f,Bf\rangle:=\begin{cases}\|B^{1/2}f\|_2^2&\text{if }f\in \fdom(B),\\+\infty&\text{otherwise}.\end{cases}
\end{equation}
\end{definition}

The form domain consists of the $f\in L^2(\Omega)$ whose \say{energy} $\langle f,Bf\rangle$ is finite, even when $Bf$ is not defined as an element of $L^2(\Omega)$. The model case is the Dirichlet Laplacian, defined as the operator associated with the form $\|\nabla f\|_2^2$ on $H^1_0(\Omega)$ (see \cref{lem:A_forms}): thus $\fdom(-\Delta)=H^1_0(\Omega)$ and $q_{-\Delta}(f)=\|\nabla f\|_2^2$, while $\dom(-\Delta)$ is strictly smaller (for instance, $\dom(-\Delta)=H^2(\R^3)$ if $\Omega=\R^3$).

\begin{lemma}[Approximation from below]\label{lem:A_BM}
Let $B\geq0$ be self-adjoint and, for $M>0$, let $B_M:=B\left(1+\tfrac{B}{M}\right)^{-1}$, i.e.\ $B_M=\varphi_M(B)$ with $\varphi_M(s)=\frac{Ms}{M+s}$. Then $0\leq B_M\leq M$, and for every $f\in L^2(\Omega)$
\begin{equation}\label{eq:BM}
\langle f,B_Mf\rangle\ \text{is nondecreasing in }M,\qquad\lim_{M\to\infty}\langle f,B_Mf\rangle=q_B(f)\in[0,+\infty].
\end{equation}
In particular, $q_B$ is lower semicontinuous on $L^2(\Omega)$.
\end{lemma}

\begin{proof}
Since $0\leq\varphi_M\leq M$ on $[0,\infty)$, we have $0\leq B_M\leq M$. If $\mu^B_f$ is the spectral measure of $B$ associated with $f$, then $\langle f,B_Mf\rangle=\int_{[0,\infty)}\varphi_M(s)\dd \mu^B_f(s)$. Since $\varphi_M(s)$ increases to $s$ as $M\to\infty$, monotone convergence gives $\lim_{M\to\infty}\langle f,B_Mf\rangle = \int_{[0,\infty)}s\dd \mu^B_f(s)$, which is $\|B^{1/2}f\|_2^2$ if $f\in\fdom(B)$ and $+\infty$ otherwise. Finally, $q_B$ is the supremum of the continuous functions $f\mapsto\langle f,B_Mf\rangle$, hence lower semicontinuous.
\end{proof}

\begin{lemma}\label{lem:form-trace}
Let $B$ be a nonnegative self-adjoint operator, and let $D\in\sS_1$ with $D\geq0$. For every rank-one decomposition $D=\sum_{i\geq1}\tau_iP_{f_i}$ with $\tau_i\geq0$,
\begin{equation}\label{eq:form-trace}
\sum_{i\geq1}\tau_i\,q_B(f_i)=\lim_{M\to\infty}\tr(B_MD)\in[0,+\infty],
\end{equation}
with the convention $0\cdot\infty=0$. In particular, the left-hand side depends only on $D$, and we denote it by $\tr(BD)$; this is a definition, since $BD$ need not be a trace-class operator, or even everywhere defined. If $D=\sum_{j\geq1}\lambda_jP_{\psi_j}$ is a spectral decomposition, then $\tr(BD)=\sum_{j\geq1}\lambda_jq_B(\psi_j)$; hence, if $\tr(BD)<\infty$, every eigenvector of $D$ with nonzero eigenvalue lies in $\fdom(B)$. If $B$ is bounded, $\tr(BD)$ is the usual trace.
\end{lemma}

\begin{proof}
Since $B_M$ is bounded, \eqref{eq:rank-one-sum} gives $\tr(B_MD)=\sum_{i\geq1}\tau_i\langle f_i,B_Mf_i\rangle$. By \eqref{eq:BM}, each term is nonnegative and nondecreasing in $M$, and converges to $\tau_iq_B(f_i)$. The monotone convergence theorem for series gives \eqref{eq:form-trace}. The formula for $\tr(BD)$ in terms of a spectral decomposition is the special case $\tau_j=\lambda_j$, $f_j=\psi_j$. If $\tr(BD)<\infty$, it gives $\psi_j\in\fdom(B)$ whenever $\lambda_j>0$. Since each eigenspace of $D$ for a nonzero eigenvalue is finite-dimensional and spanned by the $\psi_j$ it contains, and $\fdom(B)$ is a subspace, every eigenvector of $D$ with nonzero eigenvalue lies in $\fdom(B)$. If $B$ is bounded, then $q_B(f)=\langle f,Bf\rangle$ for all $f$, and the left-hand side of \eqref{eq:form-trace} is $\tr(BD)$ by \eqref{eq:rank-one-sum}.
\end{proof}

For example, if $B=1-\Delta$, then $q_{1-\Delta}(f)=\|f\|_2^2+q_{-\Delta}(f)$ for every $f$, so $\tr((1-\Delta)D)=\tr D+\tr(-\Delta D)$.

\begin{definition}[Operators bounded below]\label{def:A_bounded-below}
Let $H$ be a self-adjoint operator on $L^2(\Omega)$ which is bounded below, i.e.\ $H\geq-C_H$ for some constant $C_H\geq0$.
\begin{enumerate}[(i)]
  \item The form domain of $H$ is $\fdom(H):=\fdom(H+C_H)$, and its quadratic form is
  \[
  q_H(f):=q_{H+C_H}(f)-C_H\|f\|_2^2\in(-\infty,+\infty]\qquad(f\in L^2(\Omega)).
  \]
  On $\fdom(H)$ we denote by $q_H(f,g)$ the associated Hermitian sesquilinear form, antilinear in $f$, obtained by polarization, so that $q_H(f,f)=q_H(f)$.
  \item For $D\in\sS_1$ with $D\geq0$ we set $\tr(HD):=\tr\big((H+C_H)D\big)-C_H\tr D\in(-\infty,+\infty]$, with $\tr\big((H+C_H)D\big)$ as in \cref{lem:form-trace}.
\end{enumerate}
\end{definition}

We make the following comments.
\begin{itemize}
  \item By the spectral theorem, $\fdom(H)$ and $q_H$ do not depend on the choice of $C_H$; $q_H$ is finite exactly on $\fdom(H)$, and coincides with \eqref{eq:qB} when $H\geq0$. By \cref{lem:A_BM}, $q_H$ is lower semicontinuous on $L^2(\Omega)$.
  \item $\fdom(H)$ is a Hilbert space for the inner product $q_H(f,g)+(C_H+1)\langle f,g\rangle$, whose norm dominates the $L^2$ norm; different choices of $C_H$ give equivalent norms \cite[Sect.~VIII.6]{ReedSimon1}. We call it the \emph{form norm}.
  \item By \cref{lem:form-trace}, $\tr(HD)$ does not depend on $C_H$, and
  \[
  \tr(HD)=\sum_{i\geq1}\tau_i\,q_H(f_i)
  \]
  for every rank-one decomposition $D=\sum_{i\geq1}\tau_iP_{f_i}$ with $\tau_i\geq0$. The series has a well-defined sum in $(-\infty,+\infty]$ because $\tau_iq_H(f_i)\geq-C_H\tau_i\|f_i\|_2^2$ and $\sum_{i\geq1}\tau_i\|f_i\|_2^2=\tr D<\infty$ (with the convention $0\cdot\infty=0$).
\end{itemize}

On the other hand, forms define operators.

\begin{definition}[Closed forms]\label{def:A_closed-form}
A Hermitian sesquilinear form $q$ defined on a dense subspace $\fdom\subset L^2(\Omega)$, antilinear in its first argument, is \emph{closed and bounded below} if there is $C\geq0$ such that $q(f,f)\geq-C\|f\|_2^2$ for all $f\in \fdom$, and $\fdom$ is a Hilbert space for the inner product $q(f,g)+(C+1)\langle f,g\rangle$.
\end{definition}

By the second comment after \cref{def:A_bounded-below}, for every self-adjoint $H$ bounded below, $q_H$ is closed and bounded below on $\fdom(H)$.

\begin{proposition}[Forms and operators]\label{lem:A_forms}\hfil
\begin{enumerate}[(i)]
\item\label{it:forms-rep} Let $q$ be a closed Hermitian sesquilinear form defined on a dense subspace $\fdom\subset L^2(\Omega)$, bounded below by $-C$. There is a unique self-adjoint operator $H$, bounded below by $-C$, with $\fdom(H)=\fdom$ and $q_H(f,g)=q(f,g)$ for all $f,g\in\fdom$; we call it the operator \emph{associated with} $q$. Its domain is
\[
\dom(H)=\left\{f\in \fdom:\ \exists\,u\in L^2(\Omega)\text{ such that }q(g,f)=\langle g,u\rangle\text{ for all }g\in \fdom\right\},
\]
and $Hf=u$ for such $f$. In particular, $q(g,f)=\langle g,Hf\rangle$ for all $g\in \fdom$ and $f\in\dom(H)$.
\item\label{it:forms-klmn} \emph{(KLMN Theorem)} Let $A\geq0$ be self-adjoint, and let $\beta$ be a Hermitian sesquilinear form on $\fdom(A)$ such that $|\beta(f,f)|\leq a\,q_A(f)+b\|f\|_2^2$ for all $f\in \fdom(A)$, for some $a<1$ and $b\geq0$. Then $q_A+\beta$ is a closed Hermitian sesquilinear form on $\fdom(A)$, bounded below by $-b$.
\end{enumerate}
\end{proposition}

\begin{proof}
The existence and uniqueness of $H$ in \cref{it:forms-rep} is \cite[Thm.~VIII.15]{ReedSimon1}, and \cref{it:forms-klmn} follows from \cite[Thm.~X.17]{ReedSimon2}, which gives a self-adjoint operator bounded below whose form is $q_A+\beta$ on $\fdom(A)$; this form is therefore closed, by the comment preceding \cref{lem:A_forms}, and it is bounded below by $-b$ since $q_A(f)+\beta(f,f)\geq(1-a)\,q_A(f)-b\|f\|_2^2\geq-b\|f\|_2^2$. It remains to identify $\dom(H)$. Recall that $\fdom=\fdom(H)=\dom\big((H+C)^{1/2}\big)$ (by the first comment after \cref{def:A_bounded-below}, any $C$ with $H\geq-C$ can be used here) and $q_H(f)=\|(H+C)^{1/2}f\|_2^2-C\|f\|_2^2$ for $f\in\fdom$. Since $q=q_H$, polarization gives
\[
q(g,f)=\big\langle(H+C)^{1/2}g,(H+C)^{1/2}f\big\rangle-C\langle g,f\rangle
\]
for all $f,g\in\fdom$. Let $f\in\dom(H)$ and $g\in\fdom$. Since $(H+C)^{1/2}f\in\dom\big((H+C)^{1/2}\big)$ and $(H+C)^{1/2}$ is self-adjoint,
\[
q(g,f)=\big\langle g,(H+C)f\big\rangle-C\langle g,f\rangle=\langle g,Hf\rangle,
\]
so $u:=Hf$ has the required property. Conversely, let $f\in \fdom$ and $u\in L^2(\Omega)$ be such that $q(g,f)=\langle g,u\rangle$ for every $g\in \fdom$. For $g\in\dom(H)$, what we have just proved and the Hermitian symmetry of $q$ give
\[
\langle Hg,f\rangle=\overline{\langle f,Hg\rangle}=\overline{q(f,g)}=q(g,f)=\langle g,u\rangle ,
\]
so that $f\in\dom(H^*)=\dom(H)$ and $Hf=u$.
\end{proof}

\begin{lemma}[Reducing subspaces]\label{lem:A_reducing}
Let $H$ be a self-adjoint operator bounded below, let $(\varphi_k)_{k\geq1}$ be an orthonormal family, with $\varphi_k\in\dom(H)$ and $H\varphi_k=\lambda_k\varphi_k$, and let $\Pi$ be the orthogonal projection onto the closed span of $(\varphi_k)_{k\geq1}$. Then $\Pi$ maps $\fdom(H)$ into itself, and for all $f,g\in \fdom(H)$
\begin{equation}\label{eq:reducing}
q_H(f,g)=\sum_{k\geq1}\lambda_k\,\overline{\langle\varphi_k,f\rangle}\,\langle\varphi_k,g\rangle+q_H(f-\Pi f,g-\Pi g),
\end{equation}
and the above series converges absolutely.
\end{lemma}

\begin{proof}
Let $C:=C_H+1$ and $\langle f,g\rangle_{\fdom}:=q_H(f,g)+C\langle f,g\rangle$, the inner product of the Hilbert space $\fdom(H)$. For $k\geq1$ and $g\in \fdom(H)$, \cref{lem:A_forms} and the fact that $\lambda_k\in\R$ give $q_H(\varphi_k,g)=\overline{q_H(g,\varphi_k)}=\overline{\langle g,H\varphi_k\rangle}=\lambda_k\langle\varphi_k,g\rangle$; hence $\langle\varphi_k,g\rangle_{\fdom}=(\lambda_k+C)\langle\varphi_k,g\rangle$, where $\lambda_k+C\geq1$. In particular the vectors $\tilde\varphi_k:=(\lambda_k+C)^{-1/2}\varphi_k$ are orthonormal in $\fdom(H)$, and $\langle\tilde\varphi_k,g\rangle_{\fdom}=(\lambda_k+C)^{1/2}\langle\varphi_k,g\rangle$. By Bessel's inequality in $\fdom(H)$,
\[
\sum_{k\geq1}(\lambda_k+C)|\langle\varphi_k,g\rangle|^2=\sum_{k\geq1}|\langle\tilde\varphi_k,g\rangle_{\fdom}|^2\leq\|g\|_{\fdom}^2 .
\]
Let $V$ be the closed span of $(\tilde\varphi_k)_{k\geq1}$ in $\fdom(H)$. The series $\sum_{k\geq1}\langle\tilde\varphi_k,g\rangle_{\fdom}\,\tilde\varphi_k$ converges in $\fdom(H)$ to the orthogonal projection of $g$ onto $V$ in $\fdom(H)$. Its terms are $\langle\varphi_k,g\rangle\varphi_k=\langle\tilde\varphi_k,g\rangle_{\fdom}\,\tilde\varphi_k$, and the norm of $\fdom(H)$ dominates the $L^2$ norm, so it also converges in $L^2(\Omega)$, where its sum is $\Pi g$. Hence $\Pi g\in V\subset\fdom(H)$, and $\Pi g$ is the orthogonal projection of $g$ onto $V$ in $\fdom(H)$. Since $\Pi f,\Pi g\in V$ while $f-\Pi f$ and $g-\Pi g$ are orthogonal to $V$ in $\fdom(H)$, writing $f=\Pi f+(f-\Pi f)$ and $g=\Pi g+(g-\Pi g)$ and using Parseval's identity in $V$ gives
\[
\langle f,g\rangle_{\fdom}=\langle\Pi f,\Pi g\rangle_{\fdom}+\langle f-\Pi f,g-\Pi g\rangle_{\fdom}=\sum_{k\geq1}(\lambda_k+C)\,\overline{\langle\varphi_k,f\rangle}\,\langle\varphi_k,g\rangle+\langle f-\Pi f,g-\Pi g\rangle_{\fdom} .
\]
The same argument in $L^2(\Omega)$ gives $\langle f,g\rangle=\sum_{k\geq1}\overline{\langle\varphi_k,f\rangle}\langle\varphi_k,g\rangle+\langle f-\Pi f,g-\Pi g\rangle$, and subtracting $C$ times this identity from the previous one yields \eqref{eq:reducing}. Finally, $\lambda_k\geq-C_H>-C$ and $\lambda_k+C\geq1$ give $|\lambda_k|\leq C(\lambda_k+C)$, so by the Cauchy-Schwarz inequality and the Bessel inequality above
\[
\sum_{k\geq1}|\lambda_k|\,|\langle\varphi_k,f\rangle|\,|\langle\varphi_k,g\rangle|\leq C\,\|f\|_{\fdom}\|g\|_{\fdom}<\infty .
\]
\end{proof}

\subsection{Min-max values and Ky Fan's minimum principle}\label{ssec:A_kyfan}

Throughout this subsection $H$ is a self-adjoint operator on $L^2(\Omega)$ bounded below by $-C_H$.

\begin{definition}[Min-max values]\label{def:A_minmax}
The \emph{min-max values} of $H$ are
\begin{equation}\label{eq:minmax-values}
\lambda_k(H):=\sup_{\substack{V\subset L^2(\Omega)\\ \dim V=k-1}}\ \inf\left\{q_H(\psi):\ \psi\in \fdom(H)\cap V^\perp,\ \|\psi\|_2=1\right\}\qquad(k\geq1),
\end{equation}
where for $k=1$ the supremum is over $V=\{0\}$ only. We denote $\sigma_{\mathrm{ess}}(H)$ the essential spectrum of $H$ and define $\Sigma(H):=\inf\sigma_{\mathrm{ess}}(H)\in(-\infty,+\infty]$, with the convention that $\Sigma(H)=+\infty$ if the essential spectrum is empty.
\end{definition}

\begin{lemma}[Elementary properties]\label{lem:A_minmax-basic}Let $H,H_1,H_2$ be self-adjoint and bounded below.
\begin{enumerate}[(i)]
  \item $(\lambda_k(H))_{k\geq1}$ is nondecreasing, and $\lambda_k(H)\geq-C_H$ for every $k$.
  \item $\lambda_k(H+c)=\lambda_k(H)+c$ for every $c\in\R$ and $k\geq1$.
  \item $\lambda_k(cH)=c\lambda_k(H)$ for every $c>0$ and $k\geq1$.
  \item If $\fdom(H_1)=\fdom(H_2)$ and $q_{H_1}\leq q_{H_2}$ on this space, then $\lambda_k(H_1)\leq\lambda_k(H_2)$ for every $k\geq1$.
\end{enumerate}
\end{lemma}

\begin{proof}
(i) Let $V$ have dimension $k-1$, and let $V'\supset V$ have dimension $k$. Since $V'^\perp\subset V^\perp$, the infimum in \eqref{eq:minmax-values} over $V'^\perp$ is at least the one over $V^\perp$; taking suprema gives $\lambda_{k+1}(H)\geq\lambda_k(H)$. Moreover $q_H(\psi)\geq-C_H$ for every $\psi\in\fdom(H)$ with $\|\psi\|_2=1$.

(ii) and (iii) By the spectral theorem, $\fdom(H+c)=\fdom(cH)=\fdom(H)$, and $q_{H+c}(\psi)=q_H(\psi)+c\|\psi\|_2^2$ and $q_{cH}(\psi)=c\,q_H(\psi)$ for $\psi\in\fdom(H)$. Inserting this in \eqref{eq:minmax-values} gives the claims, since $c>0$ in (iii).

(iv) The infimum in \eqref{eq:minmax-values} is taken over the same set for $H_1$ and $H_2$, and $q_{H_1}\leq q_{H_2}$ on it.
\end{proof}

\begin{theorem}[Min-max principle]\label{thm:A_minmax}
For every $k\geq1$, either $\lambda_k(H)$ is the $k$-th eigenvalue of $H$ below $\Sigma(H)$, counted with multiplicity, or $\lambda_k(H)=\Sigma(H)$, and in the latter case $H$ has at most $k-1$ eigenvalues below $\Sigma(H)$, counted with multiplicity.
\end{theorem}

This is \cite[Thms.~XIII.1 and XIII.2]{ReedSimon4}; there the supremum is over subspaces of dimension at most $k-1$, which gives the same value since enlarging $V$ means shrinking $V^\perp$ and this can only increase the infimum.

\begin{theorem}[Compact resolvent]\label{thm:A_compact-resolvent}
The following are equivalent:
\begin{enumerate}[(i)]
  \item\label{it:cr-some} $(H-\mu)^{-1}$ is compact for some $\mu$ in the resolvent set of $H$;
  \item\label{it:cr-all} $(H-\mu)^{-1}$ is compact for every $\mu$ in the resolvent set of $H$;
  \item\label{it:cr-sets} for every $b\in\R$, the set $\{\psi\in\fdom(H):\ \|\psi\|_2\leq1,\ q_H(\psi)\leq b\}$ is compact in $L^2(\Omega)$;
  \item\label{it:cr-embed} the embedding of $\fdom(H)$, endowed with the form norm, into $L^2(\Omega)$ is compact;
  \item\label{it:cr-basis} there is an orthonormal basis $(\varphi_n)_{n\geq1}$ of $L^2(\Omega)$ with $\varphi_n\in\dom(H)$ and $H\varphi_n=\mu_n\varphi_n$, where $\mu_1\leq\mu_2\leq\dots$ and $\mu_n\to+\infty$;
  \item\label{it:cr-minmax} $\lambda_k(H)\to+\infty$ as $k\to\infty$.
\end{enumerate}
In this case $\Sigma(H)=+\infty$, and $\mu_k=\lambda_k(H)$ for every $k$: the min-max values of $H$ are its eigenvalues, counted with multiplicity.
\end{theorem}

\begin{proof}
The equivalence of \ref{it:cr-some}, \ref{it:cr-all}, \ref{it:cr-sets}, \ref{it:cr-basis} and \ref{it:cr-minmax} is \cite[Thm.~XIII.64]{ReedSimon4}. Let $C:=C_H+1$ and define $S_b:=\{\psi\in\fdom(H):\ \|\psi\|_2\leq1,\ q_H(\psi)\leq b\}$.

\ref{it:cr-embed}$\Rightarrow$\ref{it:cr-sets}. The set $S_b$ is bounded for the form norm, since $q_H(\psi)+C\|\psi\|_2^2\leq b+C$ on it, so it is relatively compact in $L^2(\Omega)$. It is also closed in $L^2(\Omega)$, because $q_H$ is lower semicontinuous on $L^2(\Omega)$ (\cref{lem:A_BM}). Hence $S_b$ is compact.

\ref{it:cr-sets}$\Rightarrow$\ref{it:cr-embed}. Let $\mathcal B\subset\fdom(H)$ be bounded for the form norm, say $q_H(\psi)+C\|\psi\|_2^2\leq R^2$ for $\psi\in\mathcal B$, with $R>0$. Then $\|\psi\|_2^2\leq q_H(\psi)+C\|\psi\|_2^2\leq R^2$, since $q_H(\psi)\geq-C_H\|\psi\|_2^2$ and $C=C_H+1$; moreover $q_H(\psi)\leq R^2$. Hence $\|\psi/R\|_2\leq1$ and $q_H(\psi/R)\leq1$, so $\mathcal B\subset R\,S_1$, which is compact in $L^2(\Omega)$.

Finally, under \ref{it:cr-basis} the spectrum of $H$ is precisely $\{\mu_n:n\geq1\}$, and every eigenvalue of $H$ is isolated and of finite multiplicity, so $\Sigma(H)=+\infty$, and \cref{thm:A_minmax} gives $\lambda_k(H)=\mu_k$.
\end{proof}

For $\lambda\in\R$ we denote by $E_\lambda(H):=\ker(H-\lambda)$ the eigenspace of $\lambda$, and by $E_{<\lambda}(H)$ and $E_{\leq\lambda}(H)$ the closed spans of the eigenvectors of $H$ with eigenvalue $<\lambda$ and $\leq\lambda$, respectively. If $\lambda<\Sigma(H)$, then, since the eigenvalues of $H$ below $\Sigma(H)$ are of finite multiplicity and can only accumulate at $\Sigma(H)$, the spectrum of $H$ in $(-\infty,\lambda]$ consists of finitely many eigenvalues of finite multiplicity; hence $E_{\leq\lambda}(H)$ is finite-dimensional, and it is the range of the spectral projection $\mathbf 1_{(-\infty,\lambda]}(H)$. In particular, if $\lambda_k(H)<\Sigma(H)$, then $\dim E_{<\lambda_k(H)}(H)=\#\{j:\lambda_j(H)<\lambda_k(H)\}$ and $\dim E_{\lambda_k(H)}(H)=\#\{j:\lambda_j(H)=\lambda_k(H)\}$.

\begin{theorem}[Ky Fan's minimum principle]\label{lem:A_kyfan-min}
Write $\lambda_k=\lambda_k(H)$ and $\Sigma=\Sigma(H)$.
\begin{enumerate}[(i)]
\item\label{it:kfmin-ineq} For every $k\geq1$ and every orthonormal family $\psi_1,\dots,\psi_k$ in $\fdom(H)$,
\begin{equation}\label{eq:kyfan-classical}
\sum_{i=1}^kq_H(\psi_i)\geq\sum_{i=1}^k\lambda_i .
\end{equation}
\item\label{it:kfmin-eq} If moreover $\lambda_k<\Sigma$, equality holds in \eqref{eq:kyfan-classical} if and only if $V:=\operatorname{span}\{\psi_1,\dots,\psi_k\}$ satisfies
\begin{equation}\label{eq:kyfan-equality}
E_{<\lambda_k}(H)\subset V\subset E_{\leq\lambda_k}(H).
\end{equation}
\item\label{it:kfmin-weighted} Let $\nu_1\geq\nu_2\geq\dots\geq0$ with $\sum_{j\geq1}\nu_j<\infty$, and let $(\psi_j)_{j\geq1}$ be orthonormal, with $\psi_j\in \fdom(H)$ whenever $\nu_j>0$. Then
\begin{equation}\label{eq:kyfan-min-general}
\sum_{j\geq1}\nu_j\,q_H(\psi_j)\geq\sum_{j\geq1}\nu_j\lambda_j ,
\end{equation}
where both series have sums in $(-\infty,+\infty]$ (the terms with $\nu_j=0$ being zero). In particular $\tr(HD)\geq\sum_{j\geq1}\nu_j(D)\lambda_j$ for every $D\in\sS_1$ with $D\geq0$.
\end{enumerate}
\end{theorem}

Part~\ref{it:kfmin-ineq} is due to Ky Fan \cite{KyFan1949} for matrices; see also \cite{FrankLaptevWeidl2023} for semibounded operators. We include a proof, since we also need the equality case~\ref{it:kfmin-eq} and the weighted version~\ref{it:kfmin-weighted}.

\begin{proof}
\ref{it:kfmin-ineq} Let $s_1\leq\dots\leq s_k$ be the eigenvalues of the Hermitian form $q_H$ restricted to the $k$-dimensional space $V$, with respect to the $L^2$ inner product, and let $v_1,\dots,v_k$ be corresponding eigenvectors, orthonormal in $L^2(\Omega)$. Since $\sum_{i=1}^kq_H(\psi_i)$ is the trace of this form in the orthonormal basis $(\psi_i)$, it equals $\sum_{i=1}^ks_i$. Fix $i\leq k$ and a subspace $V'\subset L^2(\Omega)$ of dimension $i-1$. The space $\operatorname{span}\{v_1,\dots,v_i\}$ has dimension $i$, so it contains a unit vector $\psi\perp V'$, and $q_H(\psi)\leq s_i$. Hence the infimum in \eqref{eq:minmax-values} with $V=V'$ is at most $s_i$, and taking the supremum over $V'$ gives $\lambda_i\leq s_i$. Summing over $i\leq k$ gives \eqref{eq:kyfan-classical}.

\ref{it:kfmin-eq} Set $\Lambda:=\lambda_k$ and $k':=\#\{l:\lambda_l<\Lambda\}$, so that $k'<k$ and $\lambda_l=\Lambda$ for $k'<l\leq k$. Since $\Lambda<\Sigma$, the eigenvalues of $H$ below $\Lambda$ are $\lambda_1,\dots,\lambda_{k'}$; let $\varphi_1,\dots,\varphi_{k'}$ be corresponding orthonormal eigenvectors, which span $E_{<\Lambda}(H)$, and let $\Pi$ be the orthogonal projection onto this space. Since $\Pi=\mathbf 1_{(-\infty,\Lambda)}(H)$, the spectral measure of every $\chi\in \fdom(H)$ with $\Pi\chi=0$ is supported in $[\Lambda,\infty)$, so that
\[
q_H(\chi)-\Lambda\|\chi\|_2^2=\int_{[\Lambda,\infty)}(t-\Lambda)\dd\mu_\chi(t)\geq0 ,
\]
with equality if and only if $\mu_\chi$ is concentrated at $\Lambda$, that is, $\chi\in E_\Lambda(H)$. By \cref{lem:A_reducing}, for $\psi\in \fdom(H)$,
\[
q_H(\psi)-\Lambda\|\psi\|_2^2=\sum_{l\leq k'}(\lambda_l-\Lambda)|\langle \varphi_l,\psi\rangle|^2+q_H(\psi-\Pi\psi)-\Lambda\|\psi-\Pi\psi\|_2^2 .
\]
We apply this to $\psi_1,\dots,\psi_k$ and sum. Let $P_V$ be the orthogonal projection onto $V$, so that $\sum_{i=1}^k|\langle \varphi_l,\psi_i\rangle|^2=\|P_V\varphi_l\|_2^2\leq1$, with equality if and only if $\varphi_l\in V$. Since $\lambda_l-\Lambda<0$ for $l\leq k'$,
\[
\sum_{i=1}^kq_H(\psi_i)-k\Lambda\geq\sum_{l\leq k'}(\lambda_l-\Lambda)\|P_V\varphi_l\|_2^2\geq\sum_{l\leq k'}(\lambda_l-\Lambda)=\sum_{l\leq k}(\lambda_l-\Lambda),
\]
which is \eqref{eq:kyfan-classical} again, and equality holds if and only if $\varphi_l\in V$ for every $l\leq k'$ and $\psi_i-\Pi\psi_i\in E_\Lambda(H)$ for every $i\leq k$. If these two conditions hold, then $E_{<\Lambda}(H)\subset V$, and every $\psi_i=\Pi\psi_i+(\psi_i-\Pi\psi_i)$ lies in $E_{<\Lambda}(H)\oplus E_\Lambda(H)=E_{\leq\Lambda}(H)$, which gives \eqref{eq:kyfan-equality}. Conversely, if \eqref{eq:kyfan-equality} holds, then $\varphi_l\in V$ for all $l\leq k'$, and, since $\psi_i\in V\subset E_{\leq\Lambda}(H)$ and $\Pi\psi_i\in E_{<\Lambda}(H)$, we have $\psi_i-\Pi\psi_i\in E_{\leq\Lambda}(H)\cap (E_{<\Lambda}(H))^\perp=E_\Lambda(H)$.

\ref{it:kfmin-weighted} If $\{j:\nu_j>0\}=\emptyset$, set $r=0$, otherwise let $r:=\sup\{j:\nu_j>0\}\in\N\cup\{+\infty\}$; the terms with $j>r$ vanish on both sides. For $1\leq K\leq r$ set $a_j:=q_H(\psi_j)$ for $j\leq K$. Summation by parts gives
\[
\sum_{j=1}^K\nu_j(a_j-\lambda_j)=\sum_{k=1}^{K-1}(\nu_k-\nu_{k+1})\sum_{j=1}^k(a_j-\lambda_j)+\nu_K\sum_{j=1}^K(a_j-\lambda_j)\geq0 ,
\]
since $\nu_k-\nu_{k+1}\geq0$, $\nu_K\geq0$, and every inner sum is nonnegative by \ref{it:kfmin-ineq}. Since $a_j\geq-C_H$, $\lambda_j\geq-C_H$ and $\sum_{j\geq1}\nu_j<\infty$, both series in \eqref{eq:kyfan-min-general} have sums in $(-\infty,+\infty]$, which are the limits of their partial sums, and letting $K\to r$ gives \eqref{eq:kyfan-min-general}. For the last claim, let $D=\sum_{j\geq1}\nu_j(D)P_{\psi_j}$ be a spectral decomposition, ordered so that its eigenvalues are $\nu_j(D)$; if $\tr(HD)<\infty$, then $\psi_j\in \fdom(H)$ whenever $\nu_j(D)>0$, and $\tr(HD)=\sum_{j\geq1}\nu_j(D)q_H(\psi_j)$, so the claim is \eqref{eq:kyfan-min-general} with $\nu=\spec D$.
\end{proof}

\bibliographystyle{alpha}
\raggedbottom
\bibliography{refs}

\end{document}